\documentclass[pdflatex,sn-mathphys-num]{sn-jnl}

\usepackage{comment}

    \usepackage{microtype}
    \usepackage[T1]{fontenc}
    \usepackage{lmodern}
    \usepackage{amssymb,amsfonts}
    \usepackage{microtype}

\usepackage{graphicx}% 
\usepackage{multirow}%
\usepackage{amsmath}%
\usepackage{amsthm}%
\usepackage{mathrsfs}%
\usepackage[title]{appendix}%
\usepackage{xcolor}
\definecolor{darkgreen}{RGB}{0,100,0}
    
\usepackage{textcomp}%
\usepackage{manyfoot}%
\usepackage{booktabs}%
\usepackage{algorithm}%
\usepackage{algorithmicx}%
\usepackage{algpseudocode}%
\usepackage{listings}%
\usepackage{subcaption}
\usepackage{enumitem}
\theoremstyle{thmstyleone}%
\newtheorem{theorem}{Theorem}%  meant for continuous numbers
\newtheorem{corollary}[theorem]{Corollary}% 
\newtheorem{proposition}[theorem]{Proposition}% 
\newtheorem{lemma}[theorem]{Lemma}% 
\newtheorem{assumption}[theorem]{Assumption}% 

\theoremstyle{thmstyletwo}%
\newtheorem{example}{Example}%
\newtheorem{remark}{Remark}%

\theoremstyle{thmstylethree}%
\newtheorem{definition}{Definition}%

\makeatletter
\newcommand{\labeltext}[3][]{%
	\@bsphack%
	\csname phantomsection\endcsname% in case hyperref is used
	\def\tst{#1}%
	\def\labelmarkup{\emph}% How to markup the label itself
	\def\refmarkup{}%
	\ifx\tst\empty\def\@currentlabel{\refmarkup{#2}}{\label{#3}}%
	\else\def\@currentlabel{\refmarkup{#1}}{\label{#3}}\fi%
	\@esphack%
	\labelmarkup{#2}% visible printed text.
}
\makeatother

\NewDocumentCommand{\Htwo}{ O{\mathbb{R}^d} }{%
	\overline{\mathcal{H}}^2_T(#1)%
}
\newcommand{\ip}[2]{\left\langle #1, #2\right\rangle}
\newcommand{\norm}[1]{\left\lVert #1\right\rVert}
\newcommand{\Frob}{\mathrm{F}}

\newcommand{\M}{\mathbf{M}}
\newcommand{\bbM}{\mathbb{M}}

\newcommand{\N}{\mathbb{N}}

\newcommand{\R}{\mathbb{R}}
\newcommand{\T}{\mathbb{T}}

\newcommand{\ud}{\mathrm{d}}
\newcommand{\uR}{\mathrm{R}}
\def \cC{\mathcal{C}}

\def \cL{\mathcal{L}}
\def \cM{\mathcal{M}}

\def \T{\mathcal{T}}

\def \PP{\mathbb{P}}

\def \EE{\mathbb{E}}
\def \N{\mathbb{N}}
\def \R{\mathbb{R}}

\def \ud{\mathrm{d}}

\def \bx{\mathbf{x}}
\def \so{\mathfrak{so}}
\def \sig{\mathrm{Sig}}
\def \TT{\mathrm{T}}

\DeclareMathOperator*{\dom}{dom}

\DeclareMathOperator*{\argmin}{arg\,min}

\DeclareMathOperator*{\esssup}{ess\,sup}

\DeclareMathOperator{\prox}{prox}

\begin{document}

\title[Stochastic control without DPP]{\textbf{Stochastic control without dynamic programming: direct optimization over combinations of path features}}

%%=============================================================%%
%% GivenName	-> \fnm{Joergen W.}
%% Particle	-> \spfx{van der} -> surname prefix
%% FamilyName	-> \sur{Ploeg}
%% Suffix	-> \sfx{IV}
%% \author*[1,2]{\fnm{Joergen W.} \spfx{van der} \sur{Ploeg} 
%%  \sfx{IV}}\email{iauthor@gmail.com}
%%=============================================================%%

\author[1,2]{\fnm{Anastasis} \sur{Kratsios}}\email{kratsioa@mcmaster.ca}
\equalcont{These authors contributed equally to this work.}

\author[3]{\fnm{Chong} \sur{Liu}}\email{liuchong@shanghaitech.edu.cn}
\equalcont{These authors contributed equally to this work.}

\author[4]{\fnm{Giulia} \sur{Livieri}}\email{g.livieri@lse.ac.uk}
\equalcont{These authors contributed equally to this work.}

\author[5]{\fnm{Philipp} \sur{Schmocker}}\email{philipp.schmocker@math.ethz.ch}
\equalcont{These authors contributed equally to this work.}

\affil*[1]{\orgdiv{Department of Mathematics}, \orgname{McMaster University}, \orgaddress{\city{Hamilton}, \country{Canada}}}

\affil*[2]{\orgname{Vector Institute}, \orgaddress{\city{Toronto}, \country{Canada}}}

\affil[3]{\orgdiv{Institute of Mathematical Sciences}, \orgname{ShanghaiTech University}, \orgaddress{\city{Shanghai}, \country{China}}}

\affil[4]{\orgdiv{Department of Statistics}, \orgname{London School of Economics and Political Science}, \orgaddress{\city{London}, \country{United Kingdom}}}

\affil[5]{\orgdiv{Department of Mathematics}, \orgname{ETH Zurich}, \orgaddress{\city{Zurich}, \country{Switzerland}}}

%%==================================%%
%% Sample for unstructured abstract %%
%%==================================%%

\abstract{Many control and reinforcement learning problems aim to steer a state $X$ along an optimal trajectory, and requiring $X$ to follow a Markovian stochastic differential equation is only one way to do so. Instead, we parameterize the state $X$ via a bounded linear operator acting on controls that weight exogenous, possibly non-Markovian features chosen offline. This formulation covers Volterra integral and signature features. When the nested operator ranges are dense in a prescribed closed subspace of $\overline{\mathcal{H}}_T^2(\mathbb{R}^{d})$ -- the space of $\mathbb{R}^{d}$-valued square-integrable progressively measurable processes on $[0,T]$ (including the full space) -- our formulation asymptotically achieves the minimal expected running and terminal cost for convex, coercive losses on that subspace. By contrast, for quadratic tracking starting away from an attainable constant target, a controlled diffusion in a family sharing a common drift-diffusion domination condition suffer a strict gap even when optimizing the drift and diffusion coefficients over the family. For smooth convex running and terminal costs, our formulation makes the state linear in the control and the objective convex; at fixed resolution, exact forward-backward splitting achieves $\varepsilon>0$ objective accuracy in $\mathcal{O}(\varepsilon^{-1})$ iterations (and geometric convergence under a strongly convex penalty) without dynamic programming. We numerically evaluate our framework on a flat linear-quadratic problem which admits a closed-form solution, and on a signal-adaptive liquidation problem in mathematical finance, comparing against an approximate dynamic programming benchmark.}

\keywords{Stochastic optimal control, path signatures, feature-based policies, forward-backward splitting, flat control, optimal execution}

\pacs[JEL Classification]{C61, C63, G11, G12}

\pacs[MSC Classification]{93E20, 49J45, 90C25, 60L10, 65K10, 91G80}

\maketitle

\section{Introduction}
Stochastic optimal control originates from control engineering~\cite{krylov1980controlled,kushner2014history}, where one seeks to guide the state $X$ of a system in the presence of random disturbances by controlling its drift $b$~\cite[eq.~(1.1)]{wonham1967stationary} and, possibly, its diffusion coefficient $\sigma$~\cite{kleinman1969stationary,haussmann1971stationary}. A classical formulation is
\begin{equation}\label{eq:vectorfieldcontrol}
    \ud X_t = b(t,\alpha_t,X_t)\,\ud t + \sigma(t,\alpha_t,X_t)\,\ud W_t,\qquad X_0=x_0,
\end{equation}
where $W$ is a Brownian motion, $x_0$ is the system's initial state, $T>0$ is a finite time horizon, and the \textit{control} $\alpha:=(\alpha_t)_{t\in[0,T]}$ is a progressively measurable stream of decisions chosen so as to minimize a cost (or energy) functional of the form
\begin{equation}\label{eq:ENDGOAL}
    \mathcal{J}(X)=\mathbb{E}\left[\int_{0}^{T}f(X_t,Y_t)\,\ud t + g(X_T,Y_T)\right],
\end{equation}
for an exogenous square-integrable process $Y$ (e.g.\ the target in a tracking problem~\cite{bellman1958stochastic,florentin1961optimal}) and running and terminal costs $f$ and $g$, respectively. One may also add a regularizing penalty on the control $\alpha$ alone, either for mathematical reasons (e.g.\ to ensure coercivity) or for practical ones (e.g.\ to discourage large controls).

In many applications, the dynamics in~\eqref{eq:vectorfieldcontrol} are prescribed by the underlying system. Other applications permit a more direct parameterization of the quantities entering the objective functional. Examples arise in online learning~\cite{sahoo2018online}, federated learning~\cite{yang2025online,yang2026memoa} and reservoir computing~\cite{jaeger2004harnessing,lukosevicius2009reservoir}. When the controlled quantity is the output of a linear readout, the state takes the form
\begin{equation}\label{eq:state_focused}
    X_t = \alpha_t \Phi_t,
\end{equation}
where the features $\Phi_t$ are computed from the observations available at time $t$ by a rule designed offline, and the linear readout $\alpha_t$ may be updated online.

Similarly, direct reinforcement learning can be used to optimize a trading policy from observed market data~\cite{moody2001learning}. On the stochastic control side, the linear signature policies of Bank et al.~\cite{BankBayerHagerRiedelNauen2025} express the \textit{control} in the form~\eqref{eq:state_focused}, with $\alpha$ \textit{static} (constant over time) and $\Phi:=(\Phi_t)_{t\in[0,T]}$ path-dependent. This motivates the question of how linear state parameterizations based on path-dependent features can be exploited for expressivity, convex optimization and quantitative approximation of optimal states.

\subsection{Why parameterize the state directly?}
There are several benefits of directly parameterizing the state $X$ as in~\eqref{eq:state_focused}, whenever the system permits it.

\paragraph{Efficient convex optimization} The first observation is that whenever $f$ and $g$ are convex in their first argument, the energy $\mathcal{J}$ is \textit{convex in the state} $X$. Under the controlled dynamics~\eqref{eq:vectorfieldcontrol}, the map $\alpha\mapsto X$ can be nonlinear, so convexity in the state need not imply convexity in the control. In~\eqref{eq:state_focused}, the features are exogenous to the choice of $\alpha$. Thus, $X$ depends linearly on $\alpha$ and the objective is \textit{convex in the control}.

This gives us access to first-order optimality conditions (Proposition~\ref{prop:optimality-criterion}) and efficient convex optimization algorithms such as forward-backward splitting~\cite{combettes2005signal} (Theorem~\ref{thm:relaxed-forward-backward}). In particular, for the linear combinations in~\eqref{eq:state_focused}, computing the gradient requires no conditional expectations. With stochastic controls, the marginal cost and the features at time $t$ are already known at that time. For static and deterministic controls, ordinary expectations suffice.

\paragraph{Non-Markovianity via path features} The state $X$ in~\eqref{eq:state_focused} can be non-Markovian even when $\alpha$ is static. For instance, the signature of the time-augmented path $(t,W_t)$ contains the coordinate $\int_0^t W_s\,\ud s$. Selecting this coordinate gives integrated Brownian motion, whose past reveals its current slope $W_t$ even though its current value alone does not.

More generally, one can replace the linear combination in~\eqref{eq:state_focused} by a bounded linear operator acting on the controls. This allows us to incorporate memory directly into the state through \textit{Volterra-type} integrals. For example, for a suitable matrix-valued kernel $K$, we consider
\begin{equation}\label{eq:control}
    u_t=\alpha_t\Phi_t,\qquad X_t=\bigl(u_t,(\mathcal K u)_t\bigr),\qquad (\mathcal K u)_t=\int_0^t K(t-s)u_s\,\ud s.
\end{equation}
Here conditional expectations reappear for a different reason. An action at time $t$ can affect future running costs as well as the terminal cost. For stochastic controls, the adjoint of the operator in~\eqref{eq:control} therefore takes the conditional expectation of these future marginal effects given the information available at time $t$. For static and deterministic controls, ordinary expectations still suffice. In all three cases, we avoid a dynamic programming recursion (Section~\ref{s:pr_imp}).

One particularly relevant property of the features is their \textit{universality}, in the sense of universal approximation~\cite{cybenko89,hornik1989multilayer}. Under suitable assumptions on the filtration and the feature dictionary, the linear combinations in~\eqref{eq:state_focused} approximate every square-integrable progressively measurable state $X$, including its terminal value, even with static controls. Examples include time-augmented signatures~\cite{LyonsCaruanaLevy2007} and the augmented chaoslet dictionary inspired by~\cite{kratsios2026neuralchaos} (Section~\ref{s:feature_universality} and Proposition~\ref{prop: BAP for sig feature}).

\paragraph{Globally optimal cost} How do structural restrictions on the dynamics affect the attainable energy level? For quadratic tracking starting away from an attainable constant target, Example~\ref{prop:flat_fixed_sde_gap} exhibits a strict gap between the zero cost of the target and the optimal value of one under prescribed drift-diffusion dynamics. Theorem~\ref{thrm:EnergyGap} extends this comparison by establishing an explicit positive lower bound uniformly over admissible controls and all models in a family satisfying a common drift-diffusion domination condition. The corresponding infimum is zero under unrestricted pure drift control (Remark~\ref{remdue}).

\paragraph{Optimal liquidation} To see how the parameterization in~\eqref{eq:control} arises in practice, consider a trader liquidating a position in an electronic limit order book. The trading rate may respond nonlinearly to past returns and order flow. Once the rate has been chosen, cumulative sales are its time integral and transient price impact is a convolution of past trades with an impact kernel. In~\eqref{eq:control}, taking $K(r)=(1,\kappa e^{-\rho r})^\top$ with parameters $\kappa,\rho>0$ gives precisely these two quantities. Thus, the trader can respond to the entire observed history while the map from the trading rate to the quantities entering the objective remains linear.

\paragraph{The structural benchmark} The pointwise model~\eqref{eq:state_focused} and the Volterra model~\eqref{eq:control} fit a common operator formulation. At resolution $n$, we let $\Phi_t^n$ be an $m_n$-dimensional vector of observed features and write $u_t^{n,\alpha}=\alpha_t\Phi_t^n$. We consider \textit{static}, \textit{deterministic}, and \textit{stochastic} controls. More generally, the admissible controls form a closed linear subspace $\mathcal A_n$ of the space $\Htwo[H_n]$ of square-integrable progressively measurable processes taking values in a finite-dimensional Hilbert space $H_n$, and a bounded linear \textit{synthesis map} $\Xi_n:\mathcal A_n\to\Htwo$ gives $X^{n,\alpha}=\Xi_n(\alpha)$. The state dimension $d$ is fixed, while the control dimension may increase with $n$. Thus, increasing the feature resolution enriches the attainable controlled states while preserving the structural relations between the quantities entering the objective functional.

We identify the relevant benchmark through the set of attainable joint states. More precisely, suppose that the spaces $\mathfrak X^{(n)}:=\Xi_n(\mathcal A_n)$ are nested and let $\mathfrak X$ be the closure of their union in the norm of $\Htwo$, which accounts for both running and terminal values. In the liquidation example, if the trading rates are dense in $U=\Htwo[\mathbb R]$, then $\mathfrak X=\{(u,\mathcal K u):u\in U\}$, so richer feature dictionaries allow richer responses to information while preserving the relations between the trading rate, cumulative sales and price impact.

Under suitable regularity and coercivity assumptions, we prove by Mosco convergence~\cite{Mosco1969} that
\[
    \inf_{X\in\mathfrak X^{(n)}}\mathcal J(X)\ \downarrow\ V_{\mathfrak X}:=\min_{X\in\mathfrak X}\mathcal J(X).
\]
Moreover, each minimizer on $\mathfrak X$ is the strong limit of a sequence of attainable near-minimizing states. Every sequence of attainable near-minimizers admits a weakly convergent subsequence, and every weak subsequential limit is optimal (Theorem~\ref{thrm:GammaLimit}).

\paragraph{Computing an optimal control} For a convex penalty $c_n$, we solve
\begin{equation}\label{eq::minimizer}
    \inf_{\alpha\in\mathcal A_n}
    \,
    \mathcal J(\Xi_n\alpha)+\mathbb E\!\left[\int_0^T c_n(\alpha_t)\,\ud t+c_n(\alpha_T)\right].
\end{equation}
Proposition~\ref{prop:existence} gives conditions for attainment. At fixed $n$, for smooth state costs, Theorems~\ref{thm:relaxed-forward-backward} and~\ref{thm:geometric-convergence} establish an $\mathcal{O}(I^{-1})$ objective error after $I$ exact forward-backward iterations and geometric convergence for strongly convex penalties.

How many iterations suffice as the dictionary grows? Theorem~\ref{thm:fb-comparison} bounds the excess cost over $V_{\mathfrak X}$ even if~\eqref{eq::minimizer} has no minimizer, and Corollary~\ref{cor:fb-budget} gives iteration budgets for vanishing or zero quadratic regularization. Under the recovery condition of Theorem~\ref{thm:regularized_asymptotic_optimality}, vanishing optimization error yields convergence of costs to $V_{\mathfrak X}$. Strong convexity of $\mathcal J$ on $\mathfrak X$ further yields strong convergence of the computed states.

For static controls and nested orthonormal features, suppose $u\mapsto\mathcal J((u,\mathcal K u))$ is strongly convex. With zero penalty, Theorem~\ref{thm:fb-two-sided} shows that the minimum excess cost is comparable to the squared projection error $R_n$ of the optimal action. The optimization error decays geometrically at a rate independent of $m_n$. Thus, if $R_n=\mathcal{O}(m_n^{-2s})$ for some $s>0$, $\mathcal{O}(\log m_n)$ exact iterations suffice for $\mathcal{O}(m_n^{-2s})$ excess cost.

\paragraph{Numerical examples} In Section~\ref{sec:examples}, we illustrate the method on a flat linear-quadratic problem with an explicit solution (Proposition~\ref{prop:flat_LQR}) and on signal-adaptive liquidation with temporary and transient price impact, where we compare the three control classes against a common approximate dynamic programming benchmark.

\subsection{Related literature}
Classical stochastic control relies on dynamic programming~\cite{Bellman1957,YongZhou1999,FlemingSoner2006} or the stochastic maximum principle~\cite{Peng1990}, solved numerically via Markov chains~\cite{KushnerDupuis2001}, regression Monte Carlo~\cite{GobetLemorWarin2005}, or deep learning~\cite{HanE2016,EHanJentzen2017,BachouchHureLangrenePham2022}. Rather than solving non-convex problems or coupled backward equations for prescribed dynamics, our linear synthesis preserves convexity in control space and replaces adjoint dynamics with the operator adjoint $\Xi_n^*$, without requiring Markovianity.

Linear readouts over fixed features also underlie reservoir computing~\cite{jaeger2004harnessing,lukosevicius2009reservoir} and affine control for linear systems~\cite{skaf2010design}, while policy gradient convergence for controlled diffusions is analyzed in~\cite{reisinger2023linear}. We extend convex policy optimization to infinite-dimensional, history-dependent spaces via relaxed forward-backward splitting~\cite{combettes2005signal,BauschkeCombettes2017}, coupling feature resolution, vanishing regularization, and iteration budgets.

Closest to our work, signature control~\cite{BankBayerHagerRiedelNauen2025} approximates controls in  rough/stochastic differential equation \eqref{eq:vectorfieldcontrol} by linear signature functionals~\cite{Lyons1998} using dynamic stability; related dictionaries include orthogonalized~\cite{ChevyrevFerrucciLeeLyonsOberhauserTapia2026} and robust~\cite{ChevyrevOberhauser2022} signatures as well as chaoslets~\cite{AlvarezEkrenKratsiosYang2025,kratsios2026neuralchaos}. Our framework incorporates universal path features into bounded linear control-to-state maps, thereby preserving convexity and permitting a joint analysis of approximation and optimization errors.

Finally, linear-quadratic Volterra control uses infinite-dimensional Riccati equations~\cite{AbiJaberMillerPham2021}, while optimal liquidation with temporary and transient or Volterra impact is studied analytically~\cite{AlmgrenChriss2001,GatheralSchiedSlynko2012,ObizhaevaWang2013,NeumanVoss2022,AbiJaberNeuman2025} and via signature trading rates~\cite{KalsiLyonsPerezArribas2020,CarteaPerezArribasSanchezBetancourt2022}. Our Volterra synthesis accommodates general convex losses while preserving inventory and impact constraints across static, deterministic, and stochastic controls.

\subsection*{Organization of the Paper}
Section~\ref{s:Setting} identifies which state processes a feature
dictionary can generate. Section~\ref{s:Structural} uses the closure of the union of these ranges to define the target value. Section~\ref{sec:existence}
characterizes the finite-level optimizer, and Section~\ref{sec:algorithms}
turns that characterization into an iteration with a quantitative stopping
condition. Section~\ref{sec:examples} applies the adjoint formulas to tracking
and liquidation.

\textit{Notation.} We let $\mathbb{N}$ be the set of positive integers and $\mathbb{N}_0:=\mathbb{N} \cup \{0\}$. For $(d,n) \in \mathbb{N} \times \mathbb{N}$, $\mathbb{R}^{d \times n}$ denotes the set of $d \times n$ matrices with real entries. For a square matrix $A \in \mathbb{R}^{n \times n}$, we denote by $\operatorname{tr}(A)$ its trace, and for a generic matrix $A \in \mathbb{R}^{n \times m}$, we denote by $\|A\|_{F}:=\sqrt{\operatorname{tr}(A^{\top}A)}$ its Frobenius norm.  For a topological space $O$, we denote by $\mathcal{B}(O)$ the Borel $\sigma$-algebra on $O$. The symbol ``$\cong$'' stands for ``isometrically isomorphic'', ``$\oplus$'' denotes the direct sum, and $\otimes$
is the Kronecker product for matrices.
\section{Controls, synthesis maps, and controlled processes.}\label{s:Setting}
This section covers the key concepts -- i.e., controls, synthesis maps, and controlled processes -- and the background required to formulate and prove our results. In addition, we present an important example of our framework.   

Let $(\Omega,\mathscr{F},\mathbb{F},\mathbb{P})$ be a filtered probability space satisfying the usual conditions, let $T>0$ be a finite time horizon and let $\mathcal{P}$ be the $\mathbb{F}$-progressive $\sigma$-algebra on $\Omega\times[0,T]$. We write $\mathbb{F}=(\mathcal{F}_t)_{t\in[0,T]}$. Denoting by $\lambda$ Lebesgue measure on $[0,T]$ and by $\delta_T$ the Dirac mass at $T$, we set $\mu:=\mathbb{P}\otimes(\lambda+\delta_T)$ and use its restriction to the indicated $\sigma$-algebra. For every finite-dimensional real Hilbert space $H$, we write $\Htwo[H]:=L^2(\Omega\times[0,T],\mathcal{P},\mu;H)$ for the Hilbert space of equivalence classes of square-integrable progressively measurable processes $\alpha:\Omega\times[0,T]\rightarrow H$, with norm
\begin{equation*}
	\Vert \alpha \Vert_{\Htwo[H]} := \mathbb{E}\left[ \int_0^T \Vert \alpha_t \Vert_H^2 \, \ud t + \Vert \alpha_T \Vert_H^2 \right]^\frac{1}{2}
\end{equation*}
and inner product   
\begin{equation*}
\langle \alpha, \beta \rangle_{\Htwo[H]} := \mathbb{E}\left[ \int_0^T \langle \alpha_t, \beta_t \rangle_H \, \ud t + \langle \alpha_T, \beta_T \rangle_H \right].
\end{equation*} 
The following isometric identification will be useful when computing the terminal derivative:
\begin{equation}
	\label{eq:isomorph}
	\Htwo[H] \cong L^2(\Omega \times [0,T],\mathcal{P},\mathbb{P} \otimes \lambda;H) \oplus L^2(\Omega,\mathcal{F}_T,\mathbb{P};H).
\end{equation}

\paragraph{Controls.} For every $n \in \mathbb{N}$, we assume that admissible controls (or admissible strategies) $\alpha$ belong to an appropriate Hilbert space $\mathcal{A}_n$ satisfying the following condition.
\begin{assumption}\label{ass:controls}
For every $n \in \mathbb{N}$, let $H_n$ be a finite-dimensional Hilbert space. We assume that $\mathcal{A}_n$ is a closed vector subspace of $\Htwo[H_n]$ equipped with the inherited norm and inner product of $\Htwo[H_n]$; cf. above.   
\end{assumption}

Admissible strategies are constructed by using a particular information structure, described by a sub-$\sigma$-algebra $\mathcal{G}$ of $\mathcal{P}$, i.e., $\mathcal{G} \subseteq \mathcal{P}$. We denote by $\mathcal{A}_n^{\mathcal{G}}$ the set of information-constrained admissible strategies. More precisely, we have:
\begin{equation}\label{eq::admissible_controls}
\mathcal{A}_n^\mathcal{G} := L^2(\Omega \times [0,T],\mathcal{G},\mu;H_n) \subseteq \Htwo[H_n].
\end{equation}
This construction encompasses \textit{static} controls, in which case $\mathcal{G}:=\mathcal{G}^\mathrm{sta}:=\{\emptyset, \Omega \times [0,T]\}$; \textit{deterministic} controls, in which case $\mathcal{G}:=\mathcal{G}^\mathrm{det}:=\{\Omega \times B: B \in \mathcal{B}([0,T])\}$; as well as \textit{stochastic} controls, in which case $\mathcal{G}:=\mathcal{G}^\mathrm{sto}:=\mathcal{P}$. In particular, with a slight abuse of notation, the corresponding (closed) spaces of information-constrained admissible controls $\mathcal{A}_n^\mathrm{sta} \subseteq \mathcal{A}_n^\mathrm{det} \subseteq \mathcal{A}_n^\mathrm{sto}$ are defined as in \eqref{eq::admissible_controls} with the respective $\sigma$-algebras instead of $\mathcal{G}$. Finally, we note that $\mathcal{A}_n^\mathrm{sta}$ and $\mathcal{A}_n^\mathrm{det}$ can be identified with $H_n$ and $L^2([0,T],\mathcal{B}([0,T]),\lambda+\delta_T;H_n)$, respectively. Under the static identification, $\langle a,b\rangle_{\mathcal{A}_n^{\mathrm{sta}}}=(T+1)\langle a,b\rangle_{H_n}$.

\paragraph{Synthesis maps and controlled processes.} For every $n \in \mathbb{N}$, we denote our controlled process by $X^{n,\alpha}$ and assume that it depends \textit{linearly} on the control $\alpha \in \mathcal{A}_n$, with $\mathcal{A}_n$ as in Assumption \ref{ass:controls}. More precisely, we assume the following.

\begin{assumption}
    \label{ass:contr_proc}
    For every $n \in \mathbb{N}$, let $\mathcal{A}_n$ be as in Assumption \ref{ass:controls}. Then, $X^{n,\alpha}:=\Xi_n(\alpha)$, where $\Xi_n: \mathcal{A}_n \rightarrow \Htwo$ is linear and bounded with a strictly positive operator norm $\|\Xi_n\|_{L(\mathcal{A}_n;\Htwo)}$. When clear from the context, we may also denote, for the sake of notation, the previous operator norm by $\|\Xi_n\|_{\rm op}$.     
\end{assumption}
\noindent In particular, we call the map $\Xi_n$ from Assumption~\ref{ass:contr_proc} the \textit{synthesis map}.

\subsection{Feature-based flat controls}
\label{s:flat}

Let $n \in \mathbb{N}$ and $H_n := \mathbb{R}^{d \times m_n}$ be equipped with the inner product $\langle A,B \rangle_{\mathbb{R}^{d \times m_n}} :=\operatorname{tr}(A^\top B)$ and the Frobenius norm $\|A\|_{\Frob}:=\sqrt{\operatorname{tr}(A^\top A)}$. We \textit{assume} the existence of a $\mathcal{P}$-measurable $\mathbb{R}^{m_n}$-valued process $\Phi^n := (\Phi^n_t)_{t \in [0,T]}$ that is not $\mu$-a.e.~zero. Depending on the information structure characterizing the admissible controls, we \textit{assume} the control classes and corresponding integrability assumptions as in Table \ref{tab:ex:flat_ass}.

\begin{table}[h!]
    \centering
    \caption{%
        Admissible spaces and integrability constants of $\Phi^n$ for the
        three control classes. For each class, the corresponding
        integrability constant is assumed to be finite. The essential suprema in the stochastic and deterministic cases are formed with respect to $\mu$ and $\lambda+\delta_T$, respectively.
    }
    \label{tab:ex:flat_ass}
    \begin{tabular}{@{} l l l @{}}
        \toprule
        Control class & Admissible space & Integrability constant
        \\
        \midrule
        \addlinespace
        Stochastic
        &
        $\mathcal{A}_n^{\mathrm{sto}} = \Htwo[H_n]$
        &
        $\displaystyle
            C_{\Phi^n}^{\mathrm{sto}}
            :=
            \esssup_{(\omega,t) \in \Omega \times [0,T]}
            \Vert \Phi^n_t(\omega) \Vert
        $
        \\
        \addlinespace
        Deterministic
        &
        $\mathcal{A}_n^{\mathrm{det}}$
        &
        $\displaystyle
            C_{\Phi^n}^{\mathrm{det}}
            :=
            \esssup_{t \in [0,T]}
            \mathbb{E}
            \left[
                \Vert \Phi^n_t \Vert^2
            \right]^{1/2}
        $
        \\
        \addlinespace
        Static
        &
        $\mathcal{A}_n^{\mathrm{sta}}$
        &
        $\displaystyle
            C_{\Phi^n}^{\mathrm{sta}}
            :=
            \frac{1}{\sqrt{T+1}}
            \Vert \Phi^n \Vert_{\Htwo[\mathbb{R}^{m_n}]}
        $
        \\
        \addlinespace
        \bottomrule
    \end{tabular}
\end{table}

At this point, for $\diamond \in \lbrace \mathrm{sto}, \mathrm{det}, \mathrm{sta} \rbrace$, we define the synthesis map in the following way:
\begin{equation}
    \label{eq:flat_synthesis}
    \mathcal{A}_n^\diamond \ni \alpha \quad \mapsto \quad X^{n,\alpha} :=
        \Xi_n^\diamond(\alpha) := (\alpha_t \Phi^n_t)_{t \in [0,T]} \in \Htwo.
\end{equation}
Then, for any of the three introduced classes $\diamond\in\{\mathrm{sto},\mathrm{det},\mathrm{sta}\}$, we have that $0<\|\Xi_n^\diamond\|_{\rm op}\le C_{\Phi^n}^\diamond$. Indeed, for stochastic controls we can integrate $\|\alpha_t\Phi_t^n\|^2\le\|\alpha_t\|_{\Frob}^2\|\Phi_t^n\|^2$
and use the $\mu$-essential bound. For deterministic controls we can take $\|\alpha_t\|_{\Frob}^2$ outside the expectation at each time and use
the $(\lambda+\delta_T)$-essential bound on the second moment. For a constant matrix
$A \in H_n$ inducing (by a slight abuse of notation) the static control $\alpha \equiv A$, we have $\|\Xi_n^{\rm sta}A\|_{\Htwo}^2\le\|A\|_{\Frob}^2\|\Phi^n\|_{\Htwo[\R^{m_n}]}^2 = \frac{1}{T+1} \|A\|_{\Htwo[H_n]}^2 \|\Phi^n\|_{\Htwo[\R^{m_n}]}^2 $, which gives the static constant in Table~\ref{tab:ex:flat_ass}. In every class a constant matrix selecting a nonzero feature proves strict positivity. In particular, the synthesis maps in \eqref{eq:flat_synthesis} satisfy Assumption \ref{ass:contr_proc}.

Before proceeding, we now make the following two remarks. 

\begin{remark}\label{rem:feat_red}
We note that stochastic features $\Phi^n$ may already capture the randomness of controlled processes with deterministic controls. However, allowing stochastic controls can make the feature-based representation redundant. Indeed, if $\Vert \Phi^n_t \Vert \geq c > 0$, $\mu$-a.e. (e.g., if a coordinate of $\Phi^n$ is equal to one), then every $u \in \Htwo[\mathbb{R}^{d}]$ can be represented as $u_t = \alpha_t \Phi^n_t$ by selecting
    \begin{equation*}
        \alpha_t := \frac{u_t(\Phi^n_t)^\top}{\Vert \Phi^n_t \Vert^2}, \qquad \mu\text{-a.e.}
    \end{equation*}
In particular, $\alpha \in \mathcal{A}_n^{\mathrm{sto}}$ since $\Vert \alpha_t \Vert_\Frob \leq c^{-1}\Vert u_t \Vert$. Nevertheless, we allow stochastic controls for the sake of generality and to illustrate the flexibility of the framework.
\end{remark}

\begin{remark}\label{rem:feat_red_det_sta}
A similar reduction from deterministic to static controls is possible if the time dependence of the deterministic controls is itself finite-dimensional. Consider a restricted class $\mathcal{A}_n \subseteq \mathcal A_n^{\mathrm{det}}$ and suppose that there exist $\psi_n^1,\ldots,\psi_n^{K_n} \in L^2([0,T],\lambda+\delta_T)$ with $\mathcal{A}_n \subseteq \operatorname{span}\lbrace \psi_n^1,\ldots,\psi_n^{K_n} \rbrace \otimes \mathbb{R}^{d \times m_n}$, i.e., for every $\alpha \in \mathcal{A}_n$ there exist $a_1^\alpha,\ldots,a_{K_n}^\alpha \in \mathbb{R}^{d \times m_n}$ such that
\begin{equation*}
	\alpha_t = \sum_{k=1}^{K_n} a_k^\alpha \psi_n^k(t), \qquad \text{for }(\lambda+\delta_T)\text{-a.e. } t \in [0,T].
\end{equation*}
Writing $\psi^n_t:=(\psi_n^1(t),\ldots,\psi_n^{K_n}(t))^\top$ and defining $\widetilde{\Phi}^n_t := \psi^n_t \otimes \Phi^n_t$ and $a^\alpha := (a_1^\alpha,\ldots,a_{K_n}^\alpha)$, we obtain
\begin{equation*}
	\alpha_t \Phi^n_t = a^\alpha \widetilde{\Phi}^n_t.
\end{equation*}
Thus, finite-dimensional time dependence can be absorbed into the feature process. The possible static matrices are the concatenations associated with controls in $\mathcal A_n$. Moreover, $\widetilde{\Phi}^n$ is square-integrable by the deterministic moment bound on $\Phi^n$ and square integrability of the $\psi_n^k$.
\end{remark}
\subsection{Feature representation}
\label{s:feature_universality}

The approximation properties of our control formulation are determined by the synthesis map $\Xi_n: \mathcal{A}_n \rightarrow \Htwo$ in Assumption \ref{ass:contr_proc}. Therefore, for every $n \in \mathbb{N}$, we define the corresponding \emph{control-generated space}
\begin{equation}
    \label{eq:agentic_space_n}
    \mathfrak{X}^{(n)} := \operatorname{ran}(\Xi_n) = \lbrace \Xi_n(\alpha): \alpha \in \mathcal{A}_n \rbrace \subseteq \Htwo.
\end{equation}
For the asymptotic expressivity results of Section~\ref{s:Structural}, the relevant requirement is that the spaces in \eqref{eq:agentic_space_n} are nested and that their union is dense in the structural subspace $\mathfrak{X} \subseteq \Htwo$ we will introduce in Section~\ref{s:Structural}. In particular, such a requirement can be satisfied once there exists a \textit{universal} feature sequence $(\Phi^n)_{n \in \N}$ in the following sense; we recall that $\Phi^n := (\Phi^n_t)_{t \in [0,T]}$. For the flat synthesis maps, this leads to the following definition.

\begin{definition}[Universal feature sequence]\label{def: universal feature}
    For $\diamond \in \lbrace \mathrm{sto}, \mathrm{det}, \mathrm{sta} \rbrace$ and a closed vector subspace $\mathfrak{X} \subseteq \Htwo$, a feature sequence $(\Phi^n)_{n \in \mathbb{N}}$ of progressively measurable $\mathbb{R}^{m_n}$-valued processes is called a \emph{universal feature sequence (for $\mathfrak{X}$)} if the following three conditions are satisfied:
    \begin{enumerate}[align=left]
        \item[\labeltext{(E1)}{E1}] it is nested, i.e., $\Phi^n$ consists of the first $m_n$ coordinates of $\Phi^{n+1}$, for all $n \in \mathbb{N}$;
        \item[\labeltext{(E2)}{E2}] the corresponding constant $C_{\Phi^n}^\diamond$ specified in Table \ref{tab:ex:flat_ass} is finite;
        \item[\labeltext{(E3)}{E3}] $\bigcup_{n \in \mathbb{N}} \big\lbrace (\alpha_t \Phi^n_t)_{t \in [0,T]}: \alpha \in \mathcal{A}_n^\diamond \big\rbrace$ is a dense subset of $\mathfrak{X}$, where $\mathcal{A}_n^\diamond$ was introduced in \eqref{eq::admissible_controls}. 
    \end{enumerate}
\end{definition}

In the following examples, the structural space for flat synthesis is $\mathfrak{X}=\Htwo[\mathbb R^d]$. We prove scalar density and apply it componentwise. For a proper structural subspace, one must additionally ensure that every synthesized process belongs to that subspace.

\subsubsection{Bounded simple predictable processes}
First, we recall that the progressive $\sigma$-algebra $\mathcal{P}$ on $\Omega \times [0,T]$ consists of all sets $B$ such that $B \cap (\Omega \times [0,t]) \in \mathcal{F}_t \otimes \mathcal{B}([0,t])$ for every $t \in [0,T]$; $\mathbb{F}=(\mathcal{F}_t)_{t \in [0,T]}$. Instead, the predictable $\sigma$-algebra, denoted by $\mathcal{P}^{\mathrm{pr}}$, is generated by sets of the form $A \times \lbrace 0 \rbrace$ and $A_s \times (s,u]$, where $A \in \mathcal{F}_0$, $A_s \in \mathcal{F}_s$, and $0 \leq s < u \leq T$. In particular, $\mathcal{P}^{\mathrm{pr}} \subseteq \mathcal{P}$.

Since every square-integrable progressively measurable process is equal to a predictable process modulo $\mathbb{P} \otimes \ud t$-null sets, we may canonically identify
\begin{equation}
	\label{eq:progressive_predictable_L2}
	L^2(\Omega \times [0,T],\mathcal{P},\mathbb{P}\otimes \ud t)
	=
	L^2(\Omega \times [0,T],\mathcal{P}^{\mathrm{pr}},\mathbb{P}\otimes \ud t).
\end{equation}
Hence, for the construction of a dense feature dictionary in the progressively measurable $L^2$-space, it is sufficient to consider elementary predictable processes of the form
\begin{equation}
	\label{eq:simple_predictable_feature}
	\phi_t^{s,u,A}
	:=
	1_{A_s}1_{(s,u]}(t),
	\qquad
	A_s \in \mathcal{F}_s,
	\quad
	0 \leq s < u \leq T.
\end{equation}
The generators supported on $\lbrace 0 \rbrace$ may be omitted, since they vanish in $L^2(\mathbb{P}\otimes \ud t)$.

Suppose now that the filtration is countably generated modulo $\mathbb{P}$-null sets. For every $s \in \mathbb{Q} \cap [0,T)$, we choose a countable algebra $\mathcal{G}_s \subseteq \mathcal{F}_s$ that generates $\mathcal{F}_s$ modulo $\mathbb{P}$-null sets. Choosing rational left endpoints $s$, right endpoints $u \in (\mathbb{Q}\cap[0,T])\cup\lbrace T\rbrace$, and $A_s \in \mathcal{G}_s$, the resulting processes in \eqref{eq:simple_predictable_feature} form a countable family and can therefore be enumerated as $\phi^1,\phi^2,\ldots$, with $\phi^1=1_{(0,T]}$. For $m_n \uparrow \infty$, we consider the feature process
\begin{equation*}
	\Phi^n_t := (\phi^1_t,\ldots,\phi^{m_n}_t).
\end{equation*}
Then, $(\Phi^n)_{n \in \mathbb{N}}$ is nested with $C_{\Phi^n}^{\mathrm{sto}}, C_{\Phi^n}^{\mathrm{det}}, C_{\Phi^n}^{\mathrm{sta}} < \infty$ for all $n \in \mathbb{N}$, as $\vert \phi^j \vert \leq 1$.

The filtration generated by the feature dictionary satisfies
\begin{equation*}
	\sigma\left(
		\phi^j_s:
		j \in \mathbb{N},
		\ 0 \leq s \leq t
	\right)
	=
	\mathcal{F}_{t-},
	\qquad
	t \in (0,T],
\end{equation*}
modulo $\mathbb{P}$-null sets, where $\mathcal{F}_{t-} := \sigma(\bigcup_{s<t}\mathcal{F}_s)$. For the terminal component in $\Htwo$, it is therefore sufficient to assume that $\mathcal{F}_{T-} = \mathcal{F}_T$ modulo $\mathbb{P}$-null sets. In particular, this condition holds for the natural filtration of a continuous process with values in a separable metric space, as well as for its usual augmentation.

The linear span of these indicators is dense in the running component of~\eqref{eq:isomorph}. Indeed, one may approximate each left endpoint $s$ from above by rationals $q$, approximate $A_s\in\mathcal F_s\subseteq\mathcal F_q$ in probability by elements of $\mathcal G_q$ and approximate the right endpoint by rationals strictly below $T$. These approximants vanish at $T$. For the terminal component, if $A\in\mathcal F_s$ with $s<T$, then $1_A1_{(q,T]}\to 1_A1_{\{T\}}$ in $L^2(\mu)$ as rational $q\uparrow T$ with $q>s$. Again one may approximate $A$ by elements of $\mathcal G_q$. Since $\mathcal F_{T-}=\mathcal F_T$ modulo null sets, these limits span a dense subspace of the terminal component. Hence, the sequence is $\mathrm{sta}$-, $\mathrm{det}$- and $\mathrm{sto}$-universal for $\Htwo[\mathbb R^d]$.

\subsubsection{Chaoslets}

Inspired by the chaoslet construction in \cite{AlvarezEkrenKratsiosYang2025,kratsios2026neuralchaos}, we construct a universal feature sequence combining Haar wavelets and Hermite polynomials of Brownian increments. Let $W=(W^1,\ldots,W^D)$ be a $D$-dimensional Brownian motion and let $\mathbb F$ be its completed natural filtration. For $i\in\mathbb N_0$, set $\Delta_i:=T2^{-i}$ and $t_k^i:=k\Delta_i$, $k=0,\ldots,2^i$. For $0\leq k<2^i$, let $\psi_{i,k}$ denote the normalized Haar wavelet on $[t_k^i,t_{k+1}^i)$ and define $Z_{i,k}^r:=\int_0^T\psi_{i,k}(s)\,\ud W_s^r$, $r=1,\ldots,D$. Each $Z_{i,k}^r$ can be expressed in terms of three evaluations of $W^r$ at dyadic time points.

For $p\in\mathbb N_0$ and $0\leq q<2^p$, let $\mathcal I_{p,q}:=\{(i,k)\in\mathbb N_0^2:0\leq k<2^i,\ t_{k+1}^i\leq t_q^p\}$. Denoting by $(h_m)_{m\in\mathbb N_0}$ the normalized probabilists' Hermite polynomials, we define, for every finitely supported multi-index $\alpha\in\mathbb N_0^{\mathcal I_{p,q}\times\{1,\ldots,D\}}$, the corresponding chaoslet by
\begin{equation}
    \label{eq:chaoslet_feature}
    \mathfrak C_{p,q}^\alpha(t)
    :=\psi_{p,q}(t)\prod_{(i,k)\in\mathcal I_{p,q}}\prod_{r=1}^D h_{\alpha_{i,k}^r}(Z_{i,k}^r).
\end{equation}
Since the random factor in \eqref{eq:chaoslet_feature} is $\mathcal F_{t_q^p}$-measurable and the Brownian filtration is continuous, every chaoslet admits a predictable representative. Moreover, independence of the Gaussian Haar coordinates and orthonormality of the Hermite polynomials yield $\mathbb E[|\mathfrak C_{p,q}^\alpha(t)|^2]=|\psi_{p,q}(t)|^2$.

In order to construct a universal dictionary, we also include Hermite products of past Brownian increments. More precisely, for $m\in\mathbb N_0$, set $\xi_{m,j}^r:=(W_{t_{j+1}^m}^r-W_{t_j^m}^r)/\sqrt{\Delta_m}$ and consider the predictable processes
\[
    1_{(t_j^m,t_{j+1}^m]\cap[0,T)}(t)\prod_{\ell=0}^{j-1}\prod_{r=1}^D h_{\beta_{\ell,r}}(\xi_{m,\ell}^r),
    \qquad 0\leq j<2^m,\quad \beta\in\mathbb N_0^{j\times D}.
\]
For every dyadic time $s$, the $\sigma$-algebras generated by the grid increments up to $s$ increase to $\mathcal F_s$ modulo null sets as the grid is refined. Hence, martingale convergence and completeness of the Hermite products yield $L^2$-approximation of dyadic elementary predictable processes, whose linear span is dense in the running component of~\eqref{eq:isomorph}. For the terminal component, we additionally include $1_{\{T\}}\eta^k$ for a Wiener chaos basis $(\eta^k)_{k\in\mathbb N}$ of $L^2(\mathcal F_T)$. These features admit predictable versions since $\mathcal F_{T-}=\mathcal F_T$ modulo null sets.

Enumerating the resulting dictionary starting with $\phi^1=1/\sqrt{T+1}$, we set $\Phi_t^n:=(\phi_t^1,\ldots,\phi_t^{m_n})^\top$ for $m_n\uparrow\infty$. Since each feature has uniformly bounded second moments, $(\Phi^n)_n$ is $\mathrm{sta}$- and $\mathrm{det}$-universal for $\Htwo[\mathbb R^d]$. Applying Gram--Schmidt in $\Htwo[\mathbb R]$ and discarding zero residuals yields an orthonormal basis.

Finally, retaining the constant and enumerating all truncations $(-k)\vee(\phi^j\wedge k)$, $j,k\in\mathbb N$, preserves density by $L^2(\mu)$-convergence and yields a dictionary of bounded features that is also $\mathrm{sto}$-universal by Remark~\ref{rem:feat_red}.

\subsubsection{Signature components}\label{subsect:signature}

Let $\M=(M,\bbM^{(2)},\ldots,\bbM^{([p])})$ be a random continuous geometric $p$-rough path (starting from the origin) for some $p \geq 1$ in the sense of \cite[Definition~9.15]{FrizVictoir2010}, and let $\mathbb{F}$ be its completed natural filtration (i.e., the $\mathbb{P}$-augmented filtration generated by $\M$). If $M$ is a continuous semimartingale and $\M$ its Stratonovich rough path lift, or if $M$ is a continuous centred Gaussian process admitting a canonical rough path lift, then the completed natural filtrations generated by $\M$ and $M$ coincide, since the lift up to time $t$ is measurable with respect to $M|_{[0,t]}$, see \cite[Chapters~14,15]{FrizVictoir2010}.

Let $(\bar S(\M)_t)_{t \in [0,T]}$ denote the time-augmented signature process of $\M$, taking values in the completed tensor algebra $\TT((\R^{1+D})) := \prod_{k=0}^\infty (\R^{1+D})^{\otimes k}$. Writing $\bar S(\M)^k_t \in (\R^{1+D})^{\otimes k}$ for its $k$-th level, we define
\begin{equation}
	\label{eq:path_filter}
	\Phi^n_t
	:=
	\big(
		\bar S(\M)^0_t,\ldots,\bar S(\M)^n_t
	\big)
	\in
	\R^{m_n},
	\qquad
	m_n
	:=
	\sum_{k=0}^n
	(1+D)^k,
\end{equation}
where the tensor levels are identified with their coordinates in the canonical tensor basis. Since the signature process is continuous and adapted, $(\Phi^n)_{n \in \N}$ is a nested sequence of progressively measurable processes. We call it the \emph{signature feature sequence} of $\M$.

To guarantee the required integrability and approximation properties, we impose the following uniform $L^2$ infinite-radius condition.

\begin{assumption}\label{ass: infinite ROC}
	For every $R>0$, suppose that
	\begin{equation*}
		\sum_{k=1}^\infty
		\sup_{t \in [0,T]}
		\mathbb{E}
		\left[
			\Vert \bar S(\M)^k_t \Vert_{\pi_k}^2
		\right]^{\frac{1}{2}}
		R^k
		<
		\infty,
	\end{equation*}
	where $\Vert \cdot \Vert_{\pi_k}$ denotes the projective tensor norm on $(\R^{1+D})^{\otimes k}$.
\end{assumption}

Under Assumption~\ref{ass: infinite ROC}, one has $\sup_{t \in [0,T]} \mathbb{E}[\Vert \Phi^n_t \Vert^2]^{1/2} < \infty$ and therefore $C_{\Phi^n}^{\mathrm{det}}, C_{\Phi^n}^{\mathrm{sta}} < \infty$ for all $n \in \N$. Moreover, the expected signature of the stopped time-augmented rough path under the probability measure $\mu/(T+1)$ has infinite radius of convergence. By \cite[Proposition~4.3]{BankBayerHagerRiedelNauen2025}, every progressively measurable process admits a measurable representation in terms of the stopped rough path, $\mathbb{P}\otimes\lambda$-a.e. Since $\mathcal{F}_T$ is generated by $\M$ modulo $\mathbb{P}$-null sets and the duration of a stopped path is measurable, this representation extends to the terminal atom and thus holds $\mu$-a.e. Hence, the $L^2$-universality of linear signature coordinates established in \cite{ChevyrevFerrucciLeeLyonsOberhauserTapia2026} implies that $(\Phi^n)_{n \in \N}$ is a $\mathrm{sta}$-universal and, consequently, also a $\mathrm{det}$-universal feature sequence for $\Htwo$. We refer to Proposition~\ref{prop: BAP for sig feature} in Appendix~\ref{sect: sig features} for the corresponding approximation result.

The required infinite-radius estimates are available for several common classes of stochastic processes. These include canonical rough path lifts of fractional Brownian motions with Hurst parameter $H \in (\frac{1}{4},\frac{1}{2})$ \cite[Example~6.7]{ChevyrevLyons2016} or \cite[Sect. 3.2]{LiuLyuNi2026}, Stratonovich lifts of It\^o semimartingales under suitable boundedness conditions on their drift and volatility as well as Ornstein--Uhlenbeck processes with deterministic initial values \cite[Section~3.3.1]{LiuLyuNi2026}, and Markovian rough paths associated with suitable Dirichlet forms \cite[Example~6.8]{ChevyrevLyons2016} or \cite[Sect. 3.2]{LiuLyuNi2026}. These estimates remain valid after time augmentation, see \cite[Remarks~3.16, 3.25]{LiuLyuNi2026}.

In general, nontrivial stochastic signature coordinates need not be essentially bounded, so that $C_{\Phi^n}^{\mathrm{sto}}$ need not be finite. One may instead use the \emph{robust signature feature sequence} $(\widetilde{\Phi}^n)_{n \in \N}$ obtained by applying a tensor normalization to the full signature and subsequently truncating it. Then, $\sup_{n \in \N}\Vert \widetilde{\Phi}^n \Vert_{L^\infty(\mu)} \leq C_{\mathrm{rob}} < \infty$, while the robust signature retains the corresponding universality properties; see Remark~\ref{rem: robust sig}. Since tensor normalization preserves the zeroth signature level, $\widetilde{\Phi}^n$ contains the constant feature $1$. Hence, $(\widetilde{\Phi}^n)_{n \in \N}$ is automatically $\mathrm{sto}$-universal, as the constant coordinate alone allows stochastic controls to represent every element of $\Htwo$.

Finally, after enumerating their scalar coordinates, either signature dictionary may be orthonormalized by finite linear combinations without changing its closed linear span. In particular, whenever the corresponding span is dense in $\Htwo[\R]$, these linear combinations can be chosen to form an orthonormal basis of $\Htwo[\R]$. For the robust signature features, every resulting basis element remains essentially bounded. We refer readers to Appendix~\ref{sect: sig features} for more details on the above results.

\section{Expressivity and energy approximation}
\label{s:Structural}

For a non-empty closed vector subspace $\mathfrak{X} \subseteq \Htwo$, we consider the cost functional
\begin{equation}
	\label{eq:agent}
	\mathcal{J}(X) := \mathbb{E}\left[ \int_0^T f(X_t,Y_t) \, \ud t + g(X_T,Y_T) \right], \qquad X \in \Htwo,
\end{equation}
where $Y \in \Htwo[\mathbb{R}^e]$ is an exogenous process. The corresponding minimal energy level is
\begin{equation}
	\label{eq:energy_levels}
	V_\mathfrak{X}:= \inf_{X \in \mathfrak{X}} \mathcal{J}(X).
\end{equation}
For $\mathfrak{X}=\Htwo$, the quantity $V_{\Htwo}$ is the unrestricted infimum over all square-integrable progressively measurable processes.

We first quantify a constraint imposed by certain controlled diffusions and then study approximation within a fixed closed subspace by nested linear synthesis maps. To this end, we impose the following two assumptions ensuring continuity and coercivity.

\begin{assumption}[Regularity of the state cost]
	\label{ass:agent_energy}
	Let $f,g: \mathbb{R}^d \times \mathbb{R}^e \rightarrow \mathbb{R}$ be continuous such that $x \mapsto f(x,y)$ and $x \mapsto g(x,y)$ are convex, for all $y \in \mathbb{R}^e$. Moreover, there exists $C_{f,g} \geq 0$ such that
	\begin{equation*}
		\vert f(x,y) \vert + \vert g(x,y) \vert \leq C_{f,g} \left( 1 + \Vert x \Vert^2 + \Vert y \Vert^2 \right),
	\end{equation*}
	for all $(x,y) \in \mathbb{R}^d \times \mathbb{R}^e$.
\end{assumption}

\begin{assumption}[Coercivity of the state cost]
	\label{ass:agent_energy_coercivity}
	There exist $\kappa_{f,g} > 0$ and $c_{f,g} \geq 0$ such that
	\begin{equation*}
		\min\lbrace f(x,y),g(x,y) \rbrace \geq \kappa_{f,g}\Vert x \Vert^2 - c_{f,g}\left( 1+\Vert y \Vert^2 \right),
	\end{equation*}
	for all $(x,y) \in \mathbb{R}^d \times \mathbb{R}^e$.
\end{assumption}

Since $Y \in \Htwo[\mathbb{R}^e]$, Assumption~\ref{ass:agent_energy} implies $\mathcal{J}(X) < \infty$ for any $X \in \Htwo$. Moreover, Assumption~\ref{ass:agent_energy_coercivity} yields
\begin{equation}
	\label{eq:J_coerc}
	\mathcal{J}(X) \geq \kappa_{f,g}\Vert X \Vert_{\Htwo}^2 - c_{f,g}\left( T+1+\Vert Y \Vert_{\Htwo[\mathbb{R}^e]}^2 \right),
\end{equation}
for all $X \in \Htwo$. In particular, $\mathcal{J}: \Htwo \rightarrow \mathbb{R}$ is well-defined and $V_\mathfrak{X} > -\infty$.

\subsection{Energy gaps for restricted drift-diffusion families}

Fix a control dimension $d_a \in \mathbb{N}$. Let $\mathfrak{D}_{d,d_a}$ denote the set of pairs $(b,\sigma)$, where
\begin{equation*}
	b: [0,T] \times \mathbb{R}^{d_a} \times \mathbb{R}^d \rightarrow \mathbb{R}^d, \qquad \sigma: [0,T] \times \mathbb{R}^{d_a} \times \mathbb{R}^d \rightarrow \mathbb{R}^{d \times d},
\end{equation*}
are Borel measurable in $t$, Lipschitz continuous in $(a,x)$ uniformly in $t$, and of linear growth, i.e., for every $(b,\sigma) \in \mathfrak{D}_{d,d_a}$ there exists $L_{b,\sigma} < \infty$ such that
\begin{equation*}
	\Vert b(t,a,x) \Vert + \Vert \sigma(t,a,x) \Vert_{\Frob} \leq L_{b,\sigma}\left( 1+\Vert a \Vert+\Vert x \Vert \right),
\end{equation*}
for all $(t,a,x) \in [0,T] \times \mathbb{R}^{d_a} \times \mathbb{R}^d$.

Let $W$ be a $d$-dimensional $(\mathbb{F},\mathbb{P})$-Brownian motion. For $\alpha \in \Htwo[\mathbb{R}^{d_a}]$ and a prescribed deterministic initial state $x_0 \in \mathbb{R}^d$, we write $X^{\alpha,b,\sigma}$ for the unique controlled state satisfying
\begin{equation}
	\label{eq:flat_sde_comparison_dynamics}
	X_t^{\alpha,b,\sigma} = x_0 + \int_0^t b(s,\alpha_s,X_s^{\alpha,b,\sigma}) \, \ud s + \int_0^t \sigma(s,\alpha_s,X_s^{\alpha,b,\sigma}) \, \ud W_s, \qquad 0 \leq t \leq T.
\end{equation}
For fixed $(b,\sigma) \in \mathfrak{D}_{d,d_a}$, consider the best energy level achievable by the corresponding classical stochastic-control problem,
\begin{equation}
	\label{eq:energy_levels__SDE_fixed}
	V_{\operatorname{SDE}}(b,\sigma;x_0) := \inf_{\alpha \in \Htwo[\mathbb{R}^{d_a}]} \mathcal{J}(X^{\alpha,b,\sigma}).
\end{equation}
Thus, $V_{\operatorname{SDE}}(b,\sigma;x_0)$ quantifies the best energy that can be achieved by optimizing the control once the parametric forms of the drift $b$ and diffusion coefficient $\sigma$ in~\eqref{eq:flat_sde_comparison_dynamics} have been fixed.

\subsubsection{A prototypical example}

The next result exhibits a strict gap between the ideal energy and the energy of a particular controlled diffusion. The gap persists for arbitrarily high-dimensional controls because the additional control coordinates do not enter the prescribed drift and diffusion coefficients.

\begin{example}[A strict gap for a drift-diffusion family]
	\label{prop:flat_fixed_sde_gap}
	Let $d=1$, $x_0=0$, suppose that the constant process $(1)_{t \in [0,T]}$ belongs to $\mathfrak{X}$ and, for any $y \in \mathbb{R}^e$, set
	\begin{equation*}
		f(x,y)=g(x,y)=(x-1)^2.
	\end{equation*}
	For every $d_a \in \mathbb{N}$, define $b_\star(t,a,x)=a_1$ and $\sigma_\star(t,a,x)=\vert a_1 \vert$. Then, \eqref{eq:flat_sde_comparison_dynamics} becomes
	\begin{equation}
		\label{eq:flat_sde_comparison_dynamics_example}
		X_t^{\alpha,b_\star,\sigma_\star} = \int_0^t (\alpha_s)_1 \, \ud s + \int_0^t \vert (\alpha_s)_1 \vert \, \ud W_s, \qquad 0 \leq t \leq T.
	\end{equation}
	Then, $(b_\star,\sigma_\star) \in \mathfrak{D}_{1,d_a}$ and, for every fixed $Y \in \Htwo[\mathbb{R}^e]$, we have\footnote{The minimum defining $V_{\operatorname{SDE}}$ is attained by $A_t:=\exp(-3t/2-W_t)$, $\alpha_t^\star:=A_t\mathbf{e}_1$, and $X_t^\star:=1-A_t$, where $\mathbf{e}_1$ denotes the first coordinate vector in $\mathbb{R}^{d_a}$.}
	\begin{equation*}
		0 = V_\mathfrak{X} < V_{\operatorname{SDE}}(b_\star,\sigma_\star;0) = 1.
	\end{equation*}
\end{example}
\begin{proof}
	Since $(1)_{t \in [0,T]} \in \mathfrak{X}$, we have $V_{\mathfrak X}=0$. The remaining assertion follows from Appendix~\ref{s:Proofs__ss:Structural__sss:prop:flat_fixed_sde_gap}.
\end{proof}

\subsubsection{Energy gaps under offline optimization}

The next comparison allows joint optimization over a whole model family and its progressively measurable controls. The same objective is minimized in both steps, so the infima commute. For a non-empty family $\mathfrak{D} \subseteq \mathfrak{D}_{d,d_a}$, we define
\begin{equation}
	\label{eq:Stacky_optim}
	V_{\operatorname{fam}}(\mathfrak{D};x_0) := \inf_{(b,\sigma) \in \mathfrak{D}} V_{\operatorname{SDE}}(b,\sigma;x_0).
\end{equation}
All models in the family will share the following constants.

\begin{assumption}[Drift-diffusion domination and bounded perturbations]
	\label{ass:energy_gap_dynamics}
	Let $d_a \in \mathbb{N}$, fix $z \in \mathbb{R}^d$, and let $\varnothing \neq \mathfrak{D} \subseteq \mathfrak{D}_{d,d_a}$. There exist finite constants $\kappa,\ell,c_0,B_b,B_\sigma \geq 0$ such that every $(b,\sigma) \in \mathfrak{D}$ admits a decomposition
	\begin{equation}
		\label{eq:decompose}
		b=b_\star+\widetilde{b}, \qquad \sigma=\sigma_\star+\widetilde{\sigma},
	\end{equation}
	where $(b_\star,\sigma_\star) \in \mathfrak{D}_{d,d_a}$ and the following two bounds hold:
	\begin{enumerate}[label=(\roman*)]
		\item For every $(t,a,x) \in [0,T] \times \mathbb{R}^{d_a} \times \mathbb{R}^d$,
		\begin{equation}
			\label{eq:energy_gap_domination}
			\Vert b_\star(t,a,x) \Vert \leq \kappa\Vert \sigma_\star(t,a,x) \Vert_{\Frob} + \ell\Vert x-z \Vert + c_0.
		\end{equation}
		\item The perturbations are uniformly bounded,
		\begin{equation*}
			\sup_{(t,a,x)}\Vert \widetilde{b}(t,a,x) \Vert \leq B_b, \qquad \sup_{(t,a,x)}\Vert \widetilde{\sigma}(t,a,x) \Vert_{\Frob} \leq B_\sigma.
		\end{equation*}
	\end{enumerate}
\end{assumption}

\begin{theorem}[Uniform tracking gap over a diffusion family]
	\label{thrm:EnergyGap}
	Fix $x_0,z \in \mathbb{R}^d$ with $x_0 \neq z$, suppose that the constant process $(z)_{t \in [0,T]}$ belongs to $\mathfrak{X}$ and, for every $y \in \mathbb{R}^e$, let
	\begin{equation*}
		f(x,y)=g(x,y)=\Vert x-z \Vert^2.
	\end{equation*}
	Suppose that Assumption~\ref{ass:energy_gap_dynamics} holds. Then, for every fixed $Y \in \Htwo[\mathbb{R}^e]$, we have
	\begin{equation}
		\label{eq:energy_gap_lower_bound}
		0 = V_\mathfrak{X} < V_{\operatorname{fam}}(\mathfrak{D};x_0) < \infty.
	\end{equation}
	More precisely, if $\delta:=\Vert x_0-z \Vert$, $K_0:=c_0+B_b+\kappa B_\sigma$ and $C:=\max\lbrace 1,\kappa^2+2\ell \rbrace$, then
	\begin{equation}
		\label{eq:energy_gap_quantitative}
		\left( \frac{\sqrt{K_0^2T+C\delta^2}-K_0\sqrt{T}}{C} \right)^2 \leq V_{\operatorname{fam}}(\mathfrak{D};x_0).
	\end{equation}
\end{theorem}
\begin{proof}
	Since $(z)_{t \in [0,T]} \in \mathfrak{X}$, we have $V_{\mathfrak X}=0$. The remaining assertions follow from Appendix~\ref{s:Proofs__ss:Structural__sss:thrm:EnergyGap}.
\end{proof}

\begin{remark}[No energy gap for pure drift control]
	\label{remdue}
	Suppose that $(z)_{t \in [0,T]} \in \mathfrak{X}$. The energy gap in Theorem~\ref{thrm:EnergyGap} depends on Assumption~\ref{ass:energy_gap_dynamics}. Indeed, let $d_a=d$ and consider $b(t,a,x):=a$ and $\sigma(t,a,x):=0$. For $x_0 \neq z$ and $\varepsilon \in (0,T)$, define $\alpha_t^\varepsilon:=\varepsilon^{-1}(z-x_0)1_{[0,\varepsilon]}(t)$. Then,
	\begin{equation*}
		X_t^{\alpha^\varepsilon,b,\sigma} = x_0 + \varepsilon^{-1}(t \wedge \varepsilon)(z-x_0),
	\end{equation*}
	and, for $f(x,y)=g(x,y)=\Vert x-z \Vert^2$, we obtain
	\begin{equation*}
		\mathcal{J}(X^{\alpha^\varepsilon,b,\sigma}) = \int_0^\varepsilon (1-t/\varepsilon)^2\Vert x_0-z \Vert^2 \, \ud t = \frac{\varepsilon}{3}\Vert x_0-z \Vert^2 \longrightarrow 0.
	\end{equation*}
	Hence,
	\begin{equation*}
		V_{\operatorname{SDE}}(b,\sigma;x_0) = V_\mathfrak{X} = 0,
	\end{equation*}
	although the classical infimum is not attained when $x_0 \neq z$, since the state process has continuous paths and starts at $x_0$. This drift-diffusion pair does not satisfy Assumption~\ref{ass:energy_gap_dynamics}.
\end{remark}

The gap measures a restriction on the dynamics. In Example \ref{prop:flat_fixed_sde_gap}, the first control coordinate $1-X_t$ is itself a state-feedback rule. It attains the optimum even among progressively measurable controls. Both the pure-drift and noisy models start away from the target, but only the latter has a positive infimum in these examples.

\subsection{Asymptotic optimality within structural spaces}
\label{s:Structural__ss:NoAsymptoticEnergyGaps}

For the bounded linear synthesis maps $\Xi_n: \mathcal{A}_n \rightarrow \Htwo$ from Assumption~\ref{ass:contr_proc}, we write $\mathfrak{X}^{(n)} := \Xi_n(\mathcal{A}_n)$ as in \eqref{eq:agentic_space_n}.

\begin{assumption}[Universal synthesis maps]
	\label{ass:assumption__GoodFeatureProcesses}
	The synthesis maps $\Xi_n: \mathcal{A}_n \rightarrow \Htwo$, $n \in \mathbb{N}$, satisfy:
	\begin{enumerate}[label=(\roman*)]
		\item \textbf{Increasing structure:} For every $n \in \mathbb{N}$, we have
		\begin{equation*}
			\operatorname{ran}(\Xi_n) \subseteq \operatorname{ran}(\Xi_{n+1}) \subseteq \mathfrak{X}.
		\end{equation*}
		In particular, the first inclusion holds whenever there exists a bounded linear map $E_n: \mathcal{A}_n \rightarrow \mathcal{A}_{n+1}$ such that $\Xi_{n+1}E_n=\Xi_n$.

		\item \textbf{Universality within the structural space:} For every $X \in \mathfrak{X}$ and $\varepsilon > 0$, there exist $n \in \mathbb{N}$ and $\alpha \in \mathcal{A}_n$ such that
		\begin{equation*}
			\Vert X-\Xi_n(\alpha) \Vert_{\Htwo} < \varepsilon.
		\end{equation*}
		Equivalently, $\overline{\bigcup_{n \in \mathbb{N}}\operatorname{ran}(\Xi_n)} = \mathfrak{X}$, where the closure is taken in $\Htwo$.
	\end{enumerate}
\end{assumption}

Under Assumptions~\ref{ass:agent_energy} and~\ref{ass:agent_energy_coercivity}, the infimum defining $V_\mathfrak{X}$ is attained. Indeed, $\mathcal{J}$ is convex and weakly lower semicontinuous (see Appendix~\ref{s:Proofs__ss:Structural__sss:thrm:GammaLimit}), whence \eqref{eq:J_coerc} yields bounded minimizing sequences, and $\mathfrak{X}$ is weakly closed as a closed vector subspace of $\Htwo$.

We introduce the energy functionals associated with the synthesis maps by
\begin{equation}
	\label{eq:agentic_energy_n}
	\mathcal{J}^{(n)}:
	\begin{cases}
		\Htwo & \rightarrow (-\infty,\infty], \\
		X & \mapsto \mathcal{J}(X)+\iota_{\mathfrak{X}^{(n)}}(X),
	\end{cases}
\end{equation}
where $\iota_{\mathfrak{X}^{(n)}}$ equals zero on $\mathfrak{X}^{(n)}$ and $+\infty$ on its complement in $\Htwo$. The following theorem shows that the synthesis maps asymptotically attain the optimal energy level within $\mathfrak{X}$.

\begin{theorem}[Asymptotic optimality of synthesis maps]
	\label{thrm:GammaLimit}
	Suppose that Assumptions~\ref{ass:contr_proc}, \ref{ass:agent_energy}, \ref{ass:agent_energy_coercivity} and \ref{ass:assumption__GoodFeatureProcesses} hold. Then, the following holds:
	\begin{enumerate}[label=(\roman*)]
		\item\label{thrm:GammaLimit1} \textbf{Convergence of optimal values:}
		\begin{equation}
			\label{eq:asymptotic_minimization}
			\inf_{\alpha \in \mathcal{A}_n}\mathcal{J}(\Xi_n(\alpha)) = \inf_{X \in \Htwo}\mathcal{J}^{(n)}(X) \quad \overset{n \rightarrow \infty}{\longrightarrow} \quad \min_{X \in \mathfrak{X}}\mathcal{J}(X) = V_\mathfrak{X}.
		\end{equation}

		\item\label{thrm:GammaLimit2} \textbf{Asymptotic minimizers:} For every minimizer $X^\star \in \mathfrak{X}$ of $\mathcal{J}$ on $\mathfrak{X}$, there exist $\alpha^{(\star,n)} \in \mathcal{A}_n$ with $X^{(\star,n)}:=\Xi_n(\alpha^{(\star,n)}) \in \mathfrak{X}^{(n)}$ such that
		\begin{equation}
			\label{eq:agent_near_minimizers}
			\mathcal{J}(X^{(\star,n)})-\inf_{X \in \mathfrak{X}^{(n)}}\mathcal{J}(X) \quad \overset{n \rightarrow \infty}{\longrightarrow} \quad 0.
		\end{equation}

		\item\label{thrm:GammaLimit3} \textbf{Strong recovery of minimizers:} The sequence in~\ref{thrm:GammaLimit2} can be chosen so that
		\begin{equation}
			\label{eq:agent_strong_recovery}
			\Vert X^{(\star,n)}-X^\star \Vert_{\Htwo} \quad \overset{n \rightarrow \infty}{\longrightarrow} \quad 0.
		\end{equation}

		\item\label{thrm:GammaLimit4} \textbf{Relative weak compactness of asymptotic minimizers:} Let $X^{(n)} \in \mathfrak{X}^{(n)}$, $n \in \mathbb{N}$, satisfy
		\begin{equation*}
			\mathcal{J}(X^{(n)})-\inf_{X \in \mathfrak{X}^{(n)}}\mathcal{J}(X) \quad \overset{n \rightarrow \infty}{\longrightarrow} \quad 0.
		\end{equation*}
		Then, $(X^{(n)})_{n \geq 1}$ admits a weakly convergent subsequence in $\Htwo$, and every weak subsequential limit belongs to $\mathfrak{X}$ and minimizes $\mathcal{J}$ on $\mathfrak{X}$.
	\end{enumerate}
\end{theorem}
\begin{proof}
	See Appendix~\ref{s:Proofs__ss:Structural__sss:thrm:GammaLimit}.
\end{proof}

\section{Existence of minimizers and first-order analysis}
\label{sec:existence}

Although Theorem~\ref{thrm:GammaLimit} establishes the convergence of optimal values, the infimum in~\eqref{eq:asymptotic_minimization} need not be attained for fixed $n$, since the range of the synthesis map $\Xi_n: \mathcal{A}_n \rightarrow \Htwo$ need not be closed. Moreover, coercivity of $\mathcal{J}$ in the state does not generally imply coercivity of $\mathcal{J} \circ \Xi_n$ in the control. To address these issues, we first establish the existence of minimizers of the regularized objective functional $\mathcal{J}_n: \mathcal{A}_n \rightarrow (-\infty,\infty]$ defined by
\begin{equation}
	\label{eq:def:Jn}
	\mathcal{J}_n(\alpha) :=  \underbrace{\mathbb{E}\left[ \int_0^T f(X^{n,\alpha}_t,Y_t) \, \ud t + g(X^{n,\alpha}_T,Y_T) \right]}_{=:F_n(\alpha)} + \underbrace{\mathbb{E}\left[ \int_0^T c_n(\alpha_t) \, \ud t + c_n(\alpha_T) \right]}_{=:P_n(\alpha)},
\end{equation}
for $\alpha \in \mathcal{A}_n$, where $X^{n,\alpha} := \Xi_n(\alpha)$ is the controlled process induced by the linear synthesis map $\Xi_n: \mathcal{A}_n \rightarrow \Htwo$ and $c_n: H_n \rightarrow (-\infty,\infty]$ is a pointwise control penalty.

\begin{assumption}[Coercivity of the control]
	\label{ass:control_coerc}
	For every $n \in \mathbb{N}$, the function $c_n: H_n \rightarrow (-\infty,\infty]$ is proper, convex and lower semicontinuous. Moreover, there exist constants $\kappa_n > 0$ and $C_{c,n} \geq 0$ such that $c_n(a) \geq \kappa_n \Vert a \Vert_{H_n}^2 - C_{c,n}$ for all $a \in H_n$.
\end{assumption}

\begin{proposition}[Existence of minimizers]
	\label{prop:existence}
	Let Assumptions~\ref{ass:contr_proc}, \ref{ass:agent_energy} and \ref{ass:control_coerc} hold and suppose\footnote{This holds if, e.g., $\mathcal{A}_n$ contains a constant control $\alpha^0 := (a_0)_{t \in [0,T]}$, for some $a_0 \in \dom(c_n)$.} $\dom(P_n) \neq \emptyset$. Then, the functional $\mathcal{J}_n: \mathcal{A}_n \rightarrow (-\infty,\infty]$ defined in \eqref{eq:def:Jn} admits at least one minimizer on $\mathcal{A}_n$.
\end{proposition}
\begin{proof}
	First, we show that $\mathcal{J}_n: \mathcal{A}_n \rightarrow (-\infty,\infty]$ is proper. Since $c_n \geq -C_{c,n}$, the functional $P_n$ is well-defined with values in $(-\infty,\infty]$, and since $\operatorname{dom}(P_n) \neq \emptyset$ there exists some $\alpha^0 \in \mathcal{A}_n$ with $P_n(\alpha^0) < \infty$. By Assumption~\ref{ass:contr_proc}, we have $X^{n,\alpha^0}=\Xi_n(\alpha^0)\in\Htwo$, whence Assumption~\ref{ass:agent_energy} and $Y \in \Htwo[\mathbb{R}^e]$ imply $F_n(\alpha^0) \in \mathbb{R}$. Thus, $\mathcal{J}_n(\alpha^0) < \infty$ and $\mathcal{J}_n$ is proper.
	
	By convexity of $x\mapsto f(x,y)$ and $x\mapsto g(x,y)$ and linearity of $\Xi_n$, the functional $F_n$ is convex. Moreover, Assumption~\ref{ass:agent_energy} ensures that $F_n$ is finite and continuous on $\mathcal{A}_n$. Indeed, let $\alpha^k\rightarrow\alpha$ in $\mathcal{A}_n$. Boundedness of $\Xi_n$ gives $X^{n,\alpha^k}\rightarrow X^{n,\alpha}$ in $\Htwo$, and hence in $\mu$-measure. Continuity of $f$ and $g$ then yields convergence of the corresponding integrands in $\mu$-measure. Furthermore, the quadratic growth in Assumption~\ref{ass:agent_energy} and strong $\Htwo$-convergence ensure uniform integrability, since $\Vert X^{n,\alpha^k}\Vert^2\rightarrow\Vert X^{n,\alpha}\Vert^2$ in $L^1(\mu)$, while $\Vert Y\Vert^2\in L^1(\mu)$. Thus, Vitali's convergence theorem yields $F_n(\alpha^k)\rightarrow F_n(\alpha)$.
	
	The functional $P_n$ is convex by convexity of $c_n$. To prove strong lower semicontinuity, let $\alpha^k \rightarrow \alpha$ in $\mathcal{A}_n$ and choose a subsequence, still denoted by $(\alpha^k)_k$, such that $P_n(\alpha^k) \rightarrow \liminf_{j \rightarrow \infty} P_n(\alpha^j)$. Passing to a further subsequence, we may assume that $\alpha^k_t(\omega) \rightarrow \alpha_t(\omega)$ for $\mu$-a.e.\ $(\omega,t) \in \Omega \times [0,T]$. Since $c_n$ is lower semicontinuous and
	$c_n(a)+C_{c,n} \geq \kappa_n\Vert a\Vert_{H_n}^2 \geq 0$, Fatou's lemma gives $P_n(\alpha) \leq \liminf_{k \rightarrow \infty}P_n(\alpha^k)$. Thus, $\mathcal{J}_n=F_n+P_n$ is proper, convex and strongly lower semicontinuous, and therefore weakly lower semicontinuous on $\mathcal{A}_n$.
	
	It remains to establish coercivity. Since $F_n$ is finite, convex and continuous on $\mathcal{A}_n$, we have $\partial F_n(0)\neq\varnothing$. Fix $\xi_n \in \partial F_n(0)$. Then, for every $\alpha \in \mathcal{A}_n$, the subgradient inequality, Assumption~\ref{ass:control_coerc}, and Young's inequality yield
	\begin{equation*}
		\mathcal{J}_n(\alpha) \geq \frac{\kappa_n}{2} \Vert \alpha \Vert_{\mathcal{A}_n}^2 + F_n(0) - C_{c,n} (T+1) - \frac{\Vert \xi_n \Vert_{\mathcal{A}_n}^2}{2\kappa_n}.
	\end{equation*}
	Hence, $\mathcal{J}_n$ is coercive on $\mathcal{A}_n$.
	
	Finally, let $(\alpha^k)_{k \in \mathbb{N}} \subseteq \mathcal{A}_n$ be a minimizing sequence for $\mathcal{J}_n$. By coercivity, $(\alpha^k)_{k \in \mathbb{N}}$ is bounded in $\mathcal{A}_n$. Since $\mathcal{A}_n$ is a Hilbert space, after passing to a subsequence there exists $\alpha^\star \in \mathcal{A}_n$ such that $\alpha^k \rightharpoonup \alpha^\star$. By weak lower semicontinuity, it follows that
	\begin{equation*}
		\mathcal{J}_n(\alpha^\star) \leq \liminf_{k \rightarrow \infty} \mathcal{J}_n(\alpha^k) = \inf_{\alpha \in \mathcal{A}_n} \mathcal{J}_n(\alpha),
	\end{equation*}
	which completes the proof.
\end{proof}

\begin{remark}[Concentration of controls]
	\label{rem:quadratic-natural}
	Coercivity of $c_n$ on $H_n$ need not imply coercivity of the induced integral functional on $\mathcal{A}_n$ when $\mathcal{A}_n$ is the full deterministic space. For example, let $H_n = \mathbb{R}$, $c_n(a) = \vert a \vert^{3/2}$ and $\alpha_t^k := k^2 1_{[0,k^{-3}]}(t)$ for sufficiently large $k \in \mathbb{N}$. Then, $\int_0^T c_n(\alpha_t^k) \, \ud t = 1$, whereas $\int_0^T \vert \alpha_t^k \vert^2 \, \ud t = k \rightarrow \infty$. Thus, subquadratic growth does not control the $\mathcal{A}_n$-norm of concentrating controls, which motivates the quadratic lower bound in Assumption~\ref{ass:control_coerc}.
\end{remark}

Under Assumption~\ref{ass:agent_energy_smooth} below, we define for every $\alpha \in \mathcal{A}_n$ the ``gradient'' process
\begin{equation*}
	G^\alpha := \Xi_n^* D^\alpha \in \mathcal{A}_n,
\end{equation*}
where $\Xi_n^*: \Htwo \rightarrow \mathcal{A}_n$ denotes the adjoint of the synthesis map $\Xi_n: \mathcal{A}_n \rightarrow \Htwo$ and the process $D^\alpha := (D^\alpha_t)_{t \in [0,T]} \in \Htwo$ is the marginal state cost given for every $t \in [0,T]$ by
\begin{equation}
    \label{eq:def_grad_proc}
	D^\alpha_t :=
	\begin{cases}
		\nabla_x f(X^{n,\alpha}_t,Y_t) & \text{if } t < T, \\
		\nabla_x g(X^{n,\alpha}_T,Y_T) & \text{if } t = T.
	\end{cases}
\end{equation}

\begin{assumption}[Differentiability of the state cost]
	\label{ass:agent_energy_smooth}
	For every $y \in \mathbb{R}^e$, the maps $x \mapsto f(x,y)$ and $x \mapsto g(x,y)$ are continuously differentiable, and $\nabla_x f$ and $\nabla_x g$ are jointly Borel measurable. Moreover, there exists $C_{\nabla} \geq 0$ such that for every $(x,y) \in \mathbb{R}^d \times \mathbb{R}^e$ it holds that
	\[
	\Vert \nabla_x f(x,y) \Vert + \Vert \nabla_x g(x,y) \Vert \leq C_{\nabla} \left( 1 + \Vert x \Vert +\Vert y \Vert \right).
	\]
\end{assumption}

\begin{proposition}[First-order optimality]
	\label{prop:optimality-criterion}
	Let Assumptions~\ref{ass:contr_proc}, \ref{ass:agent_energy} and \ref{ass:agent_energy_smooth} hold, let $c_n: H_n \rightarrow (-\infty,\infty]$ be proper, convex and lower semicontinuous, and let $\alpha^\star \in \mathcal{A}_n$ satisfy $\mathcal{J}_n(\alpha^\star) < \infty$.
	\begin{enumerate}[label=(\roman*)]
		\item\label{prop:optimality-criterion1} If
		\begin{equation}
			\label{eq:prop:optimality-criterion}
			\alpha^\star_t(\omega) \in \argmin_{a \in H_n} \left\lbrace c_n(a) + \langle G^{\alpha^\star}_t(\omega), a \rangle_{H_n} \right\rbrace, \qquad \text{for } \mu\text{-a.e. } (\omega,t) \in \Omega \times [0,T],
		\end{equation}
		then $\alpha^\star$ minimizes $\mathcal{J}_n$ on $\mathcal{A}_n$.
		\item\label{prop:optimality-criterion2} Conversely, suppose that $\mathcal{A}_n = L^2(\Omega\times[0,T],\mathcal{G},\mu;H_n)$ for a sub-$\sigma$-algebra $\mathcal{G} \subseteq \mathcal{P}$. If $\alpha^\star$ minimizes $\mathcal{J}_n$ on $\mathcal{A}_n$, then~\eqref{eq:prop:optimality-criterion} holds.
	\end{enumerate}
    In \ref{prop:optimality-criterion2}, the condition \eqref{eq:prop:optimality-criterion} is equivalently understood $\mu|_{\mathcal{G}}$-a.e.
\end{proposition}
\begin{proof}
	For~\ref{prop:optimality-criterion1}, we define $F_n: \mathcal{A}_n \rightarrow \mathbb{R}$ as in \eqref{eq:def:Jn}. Since $x \mapsto f(x,y)$ and $x \mapsto g(x,y)$ are convex, for any $y \in \mathbb{R}^e$, and $\Xi_n: \mathcal{A}_n \rightarrow \Htwo$ is linear, $F_n: \mathcal{A}_n \rightarrow \mathbb{R}$ is convex. By Lemma~\ref{lem:grad}, we have $\nabla F_n(\alpha^\star) = G^{\alpha^\star} \in \mathcal{A}_n$, which implies for every $\alpha \in \mathcal{A}_n$ that
	\begin{equation*}
		F_n(\alpha) - F_n(\alpha^\star) \geq \langle G^{\alpha^\star}, \alpha - \alpha^\star \rangle_{\mathcal{A}_n}.
	\end{equation*}
	Moreover, \eqref{eq:prop:optimality-criterion} implies $c_n(\alpha_t) - c_n(\alpha^\star_t) + \langle G^{\alpha^\star}_t, \alpha_t - \alpha^\star_t \rangle_{H_n} \geq 0$, for $\mu$-a.e.~$(\omega,t) \in \Omega \times [0,T]$. Hence, for every $\alpha \in \mathcal{A}_n$ with $\mathcal{J}_n(\alpha)<\infty$, it holds that
	\begin{equation*}
		\mathcal{J}_n(\alpha) - \mathcal{J}_n(\alpha^\star) \geq \int_{\Omega \times [0,T]} \left( c_n(\alpha_t) - c_n(\alpha^\star_t) + \left\langle G^{\alpha^\star}_t, \alpha_t-\alpha^\star_t \right\rangle_{H_n} \right) \, \ud \mu(\omega,t) \geq 0,
	\end{equation*}
	which also holds trivially if $\mathcal{J}_n(\alpha)=\infty$. Thus, $\alpha^\star$ minimizes $\mathcal{J}_n: \mathcal{A}_n \rightarrow (-\infty,\infty]$ on $\mathcal{A}_n$.
	
	For~\ref{prop:optimality-criterion2}, let $G^{\alpha^\star} = \nabla F_n(\alpha^\star)$ (see Lemma~\ref{lem:grad}). Since $G^{\alpha^\star} \in \mathcal{A}_n$, it is $\mathcal{G}$-measurable. For $\alpha \in \mathcal{A}_n$ with $P_n(\alpha) < \infty$ and $\theta \in (0,1]$, minimality and convexity of $P_n$ imply that
	\begin{equation*}
		0 \leq F_n(\alpha^\star + \theta(\alpha-\alpha^\star)) - F_n(\alpha^\star) + \theta\big( P_n(\alpha) - P_n(\alpha^\star) \big).
	\end{equation*}
	Dividing by $\theta$ and letting $\theta \rightarrow 0$ yields $\langle G^{\alpha^\star}, \alpha-\alpha^\star \rangle_{\mathcal{A}_n} + P_n(\alpha) - P_n(\alpha^\star) \geq 0$. Now, we fix $a \in \operatorname{dom}(c_n)$ and $A \in \mathcal{G}$, and take $\alpha := a 1_A + \alpha^\star 1_{A^c} \in \mathcal{A}_n$. Hence, $\int_A h_a \,d\mu\ge0$ for the $\mathcal{G}$-measurable, integrable function
	\begin{equation*}
		h_a := c_n(a) + \langle G^{\alpha^\star}, a \rangle_{H_n} - c_n(\alpha^\star) - \langle G^{\alpha^\star},\alpha^\star \rangle_{H_n}.
	\end{equation*}
	Since $A \in \mathcal{G}$ is arbitrary, $h_a \geq 0$, $\mu$-a.e., for each fixed $a$. Let $D$ be a countable dense subset of the relative interior of $\dom(c_n)$. Outside a $\mu$-null set, $h_a \geq 0$ holds for all $a \in D$. For $a\in\dom(c_n)$, choose $b$ in the relative interior of $\dom(c_n)$. The points $(1-\varepsilon)a+\varepsilon b$ lie in the relative interior for $0<\varepsilon<1$, and their function values tend to $c_n(a)$ by convexity and lower semicontinuity. Relative continuity there and a diagonal choice give $a_k\in D$ with $a_k\to a$ and $c_n(a_k)\to c_n(a)$. Hence, $h_a\geq 0$ holds simultaneously for all $a\in\dom(c_n)$ outside the same null set, which proves~\eqref{eq:prop:optimality-criterion}.
\end{proof}

\begin{remark}
	\label{rem:optimality-criterion}
	In the flat control problem of Section~\ref{s:flat} with $\Xi_n(\alpha) = (\alpha_t \Phi^n_t)_{t \in [0,T]}$ and deterministic controls $\mathcal{A}_n^{\mathrm{det}}$, we observe that $(\Xi_n^* Z)_t = \mathbb{E}[Z_t (\Phi^n_t)^\top]$ for all $Z \in \Htwo$ and $(\lambda+\delta_T)$-a.e.~$t \in [0,T]$. Hence, \eqref{eq:prop:optimality-criterion} reduces to the pointwise optimality condition
	\begin{equation*}
		\alpha^\star_t \in \argmin_{a \in \mathbb{R}^{d \times m_n}} j(t,a) \qquad \text{for } (\lambda+\delta_T)\text{-a.e. } t \in [0,T],
	\end{equation*}
	where
	\begin{equation*}
		j(t,a) :=
		\begin{cases}
			\mathbb{E}\big[f(a\Phi^n_t,Y_t)\big] + c_n(a) & \text{if } t < T, \\
			\mathbb{E}\big[g(a\Phi^n_T,Y_T)\big] + c_n(a) & \text{if } t = T.
		\end{cases}
	\end{equation*}
	For a control with finite objective value, this condition is necessary and sufficient by Proposition~\ref{prop:optimality-criterion}, since $\mathcal A_n^{\mathrm{det}}=\mathcal A_n^{\mathcal G^{\mathrm{det}}}$.
\end{remark}

\begin{remark}
	\label{rem:optimality-criterion-static}
	In the flat control problem of Section~\ref{s:flat} with $\Xi_n(a) = (a \Phi^n_t)_{t \in [0,T]}$ and static controls $\mathcal{A}_n^{\mathrm{sta}}$, we identify $a \in \mathbb{R}^{d \times m_n}$ with the corresponding constant process. Then, for every $Z \in \Htwo$, the adjoint satisfies
	\begin{equation*}
		\Xi_n^* Z = \frac{1}{T+1} \left( \mathbb{E}\left[\int_0^T Z_t (\Phi^n_t)^\top \, \ud t\right] + \mathbb{E}\left[Z_T (\Phi^n_T)^\top\right] \right).
	\end{equation*}
	Hence, the static control problem reduces to the finite-dimensional convex minimization problem
	\begin{equation*}
		a^\star \in \argmin_{a \in \mathbb{R}^{d \times m_n}} j(a),
	\end{equation*}
	where
	\begin{equation*}
		j(a) := \mathbb{E}\left[\int_0^T f(a\Phi^n_t,Y_t) \, \ud t + g(a\Phi^n_T,Y_T)\right] + (T+1)c_n(a).
	\end{equation*}
	Equivalently, $a^\star$ satisfies the first-order optimality condition
	\begin{equation*}
		a^\star \in \argmin_{a \in \mathbb{R}^{d \times m_n}} \left\lbrace c_n(a) + \langle G^{a^\star},a \rangle_{\mathbb{R}^{d \times m_n}} \right\rbrace,
	\end{equation*}
	where $G^{a^\star} = \nabla F_n(a^\star) \in \mathcal{A}_n^{\mathrm{sta}}$ is identified with its constant value. The condition is necessary and sufficient by Proposition~\ref{prop:optimality-criterion} with the trivial $\sigma$-algebra $\mathcal G^{\mathrm{sta}}$.
\end{remark}

\section{Forward-backward splitting algorithms}
\label{sec:algorithms}

The first-order optimality condition in Proposition~\ref{prop:optimality-criterion} suggests an iterative approach to minimizing $\mathcal{J}_n$ by combining a gradient step for $F_n$ with a proximal step for $P_n$. To apply this proximal forward-backward (FB) splitting method \cite{combettes2005signal,BauschkeCombettes2017}, we impose standard smoothness assumptions on the running and terminal costs, while allowing for a non-smooth control penalty.

\begin{assumption}[Algorithmic assumptions]
	\label{ass:splitting}
	Let $f,g: \mathbb{R}^d \times \mathbb{R}^e \rightarrow \mathbb{R}$ be jointly Borel measurable and such that $x \mapsto f(x,y)$ and $x \mapsto g(x,y)$ are convex and continuously differentiable, for all $y \in \mathbb{R}^e$. Moreover, there exist constants $L_f,L_g > 0$ such that for every $x,x' \in \mathbb{R}^d$ and $y \in \mathbb{R}^e$ it holds that
	\[
	   \Vert \nabla_x f(x,y) - \nabla_x f(x',y) \Vert \leq L_f \Vert x-x' \Vert \quad \text{and} \quad \Vert \nabla_x g(x,y) - \nabla_x g(x',y) \Vert \leq L_g \Vert x-x' \Vert.
	\]
	The maps $\nabla_x f$ and $\nabla_x g$ are jointly Borel measurable and, for the fixed process $Y \in \Htwo[\mathbb{R}^e]$, we have
	\[
	   \mathbb{E}\left[ \int_0^T \left( \vert f(0,Y_t) \vert + \Vert \nabla_x f(0,Y_t) \Vert^2 \right) \ud t + \vert g(0,Y_T) \vert + \Vert \nabla_x g(0,Y_T) \Vert^2 \right] < \infty.
	\]
	Finally, for every $n \in \mathbb{N}$, the function $c_n: H_n \rightarrow (-\infty,\infty]$ is proper, convex and lower semicontinuous, and we define $L_n := \Vert \Xi_n \Vert_{\mathrm{op}}^2 \max\lbrace L_f,L_g\rbrace > 0$.
\end{assumption}

Under Assumption~\ref{ass:splitting}, the decomposition $\mathcal{J}_n=F_n+P_n$ in \eqref{eq:def:Jn} remains well defined. The smooth
part $F_n$ is convex and Fréchet differentiable with gradient
\begin{equation}
	\label{eq:grad_F}
	\nabla F_n(\alpha) := \Xi_n^* D^\alpha \in \mathcal{A}_n
\end{equation}
that is $L_n$-Lipschitz in $\alpha$ (see Lemma~\ref{lem:grad}), where $D^\alpha := (D^\alpha_t)_{t \in [0,T]} \in \Htwo$ is given by \eqref{eq:def_grad_proc}. Moreover, the non-smooth part $P_n$ is convex and lower semicontinuous, and is proper whenever $\dom(P_n) \neq \emptyset$. In that case, for $\gamma>0$, its proximal operator on $\mathcal{A}_n$ is given by
\begin{equation}
	\label{eq:prox_P}
	\prox_{\gamma P_n}(\alpha)
	:= \argmin_{\beta \in \mathcal{A}_n}
	\left\lbrace
	\frac{1}{2} \Vert \alpha-\beta \Vert_{\mathcal{A}_n}^2
	+ \gamma P_n(\beta)
	\right\rbrace.
\end{equation}
In particular, if $\mathcal{A}_n := \mathcal{A}_n^{\mathrm{sto}} = \Htwo[H_n]$ consists of stochastic controls, then
\begin{equation}
	\label{eq:prox_expr}
	\bigl(\prox_{\gamma P_n}(\alpha)\bigr)_t(\omega) = \prox_{\gamma c_n}(\alpha_t(\omega)) := \argmin_{b \in H_n}
	\left\lbrace
	\frac{1}{2} \Vert \alpha_t(\omega) - b\Vert_{H_n}^2
	+ \gamma c_n(b)
	\right\rbrace,
\end{equation}
for $\mu$-a.e.~$(\omega,t) \in \Omega \times [0,T]$ (see Lemma~\ref{lem:prox}). Moreover, \eqref{eq:prox_expr} remains valid on $\mathcal{A}_n^{\mathcal{G}}$, for a sub-$\sigma$-algebra $\mathcal{G} \subseteq \mathcal{P}$, since the pointwise proximal map preserves $\mathcal{G}$-measurability. In particular, for deterministic controls in $\mathcal{A}_n^{\mathrm{det}}$, the formula \eqref{eq:prox_expr} is independent of $\omega$.

\begin{theorem}[Forward-backward splitting]
	\label{thm:relaxed-forward-backward}
	Let Assumptions~\ref{ass:contr_proc} and \ref{ass:splitting} hold and suppose that $\mathcal{J}_n$ attains a finite minimum on $\mathcal{A}_n$. Fix an initial point $\alpha^{(0)} \in \dom(P_n)$, step sizes $(\gamma^{(i)})_{i \geq 0} \subset (0,1/L_n]$, and relaxation parameters $(\lambda^{(i)})_{i \geq 0} \subset (0,1]$. Define
	\begin{align}
		\widetilde{\alpha}^{(i+1)}
		&:= \prox_{\gamma^{(i)}P_n}\bigl(\alpha^{(i)}-\gamma^{(i)}\nabla F_n(\alpha^{(i)})\bigr),
		\label{eq:relaxed-pure-step}\\
		\alpha^{(i+1)}
		&:= (1-\lambda^{(i)})\alpha^{(i)}+\lambda^{(i)}\widetilde{\alpha}^{(i+1)},
		\qquad i \geq 0.
		\label{eq:relaxed-step}
	\end{align}
	Then, $(\mathcal{J}_n(\alpha^{(i)}))_{i \geq 0}$ is nonincreasing and, for every minimizer $\alpha^\star$ of $\mathcal{J}_n$,
	\begin{equation}
		\label{eq:relaxed-fejer}
		\Vert \alpha^{(i+1)}-\alpha^\star \Vert_{\Htwo[H_n]}
		\leq \Vert \alpha^{(i)}-\alpha^\star \Vert_{\Htwo[H_n]},
		\qquad i \geq 0.
	\end{equation}
	Moreover, if $a_i := \mathcal{J}_n(\alpha^{(i)})-\mathcal{J}_n(\alpha^\star)$ and $D_i := \Vert \alpha^{(i)}-\alpha^\star \Vert_{\Htwo[H_n]}^2$, then
	\begin{equation}
		\label{eq:relaxed-weighted-estimate}
		\sum_{i=0}^{I-1}\lambda^{(i)}a_i
		\leq a_0-a_I+\sum_{i=0}^{I-1}\frac{D_i-D_{i+1}}{2\gamma^{(i)}},
		\qquad I \geq 1.
	\end{equation}
	If, in addition, $\underline{\gamma} := \inf_{i \geq 0}\gamma^{(i)}>0$ and $\underline{\lambda} := \inf_{i \geq 0}\lambda^{(i)}>0$, then
	\begin{equation}
		\label{eq:relaxed-rate}
		\mathcal{J}_n(\alpha^{(I)})-\mathcal{J}_n(\alpha^\star)
		\leq \frac{\mathcal{J}_n(\alpha^{(0)})-\mathcal{J}_n(\alpha^\star)+\frac{1}{2\underline{\gamma}}\Vert \alpha^{(0)}-\alpha^\star \Vert_{\Htwo[H_n]}^2}{\underline{\lambda} I},
		\qquad I \geq 1.
	\end{equation}
	In particular,
	\[
		\mathcal{J}_n(\alpha^{(I)})-\inf_{\alpha \in \mathcal{A}_n}\mathcal{J}_n(\alpha)
		\in \mathcal{O}(I^{-1}).
	\]
\end{theorem}
\begin{proof}
	See Appendix~\ref{app:relaxed-proof}.
\end{proof}

\begin{theorem}[Geometric convergence under strong convexity]
	\label{thm:geometric-convergence}
	Let the assumptions of Theorem~\ref{thm:relaxed-forward-backward} hold and suppose, in addition, that $c_n: H_n \rightarrow (-\infty,\infty]$ is $p_n$-strongly convex for some $p_n>0$. Then, $\mathcal{J}_n$ has a unique minimizer $\alpha^\star$ and, with
	\[
		\rho^{(i)}_n := 1-\frac{\lambda^{(i)}\gamma^{(i)}p_n}{1+\gamma^{(i)}p_n}\in(0,1),
	\]
	the relaxed forward-backward iteration~\eqref{eq:relaxed-pure-step}--\eqref{eq:relaxed-step} satisfies
	\begin{align}
		\Vert \alpha^{(I)}-\alpha^\star \Vert_{\Htwo[H_n]}
		& \leq \prod_{i=0}^{I-1}\rho^{(i)}_n\Vert \alpha^{(0)}-\alpha^\star \Vert_{\Htwo[H_n]},
		\label{eq:geometric-control}\\
		\mathcal{J}_n(\alpha^{(I)})-\mathcal{J}_n(\alpha^\star)
		& \leq \prod_{i=0}^{I-1}\rho^{(i)}_n\bigl(\mathcal{J}_n(\alpha^{(0)})-\mathcal{J}_n(\alpha^\star)\bigr),
		\label{eq:geometric-objective}
	\end{align}
	for all $I \geq 1$. In particular, if $\underline{\gamma}>0$ and $\underline{\lambda}>0$, then both estimates hold with $\prod_{i=0}^{I-1}\rho^{(i)}_n$ replaced by $\rho_n^I$, where
	\begin{equation}
		\label{eq:geometric-factor}
		\rho_n := 1-\frac{\underline{\lambda}\,\underline{\gamma}\,p_n}{1+\underline{\gamma}\,p_n}\in(0,1).
	\end{equation}
\end{theorem}
\begin{proof}
	See Appendix~\ref{app:geometric-proof}.
\end{proof}

\begin{remark}
	\label{rem:prox_flat}
	In the flat control problem of Section~\ref{s:flat} with $\Xi_n(\alpha) = (\alpha_t \Phi^n_t)_{t \in [0,T]}$ and deterministic controls $\mathcal{A}_n^{\mathrm{det}}$, we have $(\Xi_n^* Z)_t = \mathbb{E}\big[ Z_t (\Phi^n_t)^\top \big]$ for all $Z \in \Htwo$ and ($\lambda+\delta_T$)-a.e.~$t \in [0,T]$. Hence, the relaxed forward-backward iteration~\eqref{eq:relaxed-pure-step}--\eqref{eq:relaxed-step} is given by
	\begin{equation*}
		\alpha^{(i+1)}_t = (1-\lambda^{(i)})\alpha^{(i)}_t + \lambda^{(i)}\prox_{\gamma^{(i)}c_n}\left( \alpha^{(i)}_t-\gamma^{(i)}\mathbb{E}\left[D_t^{\alpha^{(i)}}(\Phi^n_t)^\top\right]\right)
	\end{equation*}
	for ($\lambda+\delta_T$)-a.e.~$t \in [0,T]$ and $i \geq 0$, where $D^{\alpha^{(i)}}$ is defined by~\eqref{eq:def_grad_proc}.
\end{remark}

\begin{remark}
	\label{rem:prox_flat_sta}
	In the flat control problem of Section~\ref{s:flat} with $\Xi_n(a) = (a\Phi^n_t)_{t \in [0,T]}$ and static controls $\mathcal{A}_n^{\mathrm{sta}}$, we identify $a \in \mathbb{R}^{d \times m_n}$ with the corresponding constant process. Then, for every $Z \in \Htwo$, we have
	\begin{equation*}
		\Xi_n^* Z = \frac{1}{T+1} \left( \mathbb{E}\left[\int_0^T Z_t(\Phi^n_t)^\top \, \ud t\right] + \mathbb{E}\left[Z_T(\Phi^n_T)^\top\right] \right).
	\end{equation*}
	Hence, the relaxed forward-backward iteration~\eqref{eq:relaxed-pure-step}--\eqref{eq:relaxed-step} is given by
	\begin{equation*}
        a^{(i+1)} = (1-\lambda^{(i)})a^{(i)} + \lambda^{(i)}\prox_{\gamma^{(i)}c_n}\left( a^{(i)}-\frac{\gamma^{(i)}}{T+1}\left\lbrace \mathbb{E}\left[\int_0^T D_t^{a^{(i)}}(\Phi^n_t)^\top \, \ud t\right] + \mathbb{E}\left[D_T^{a^{(i)}}(\Phi^n_T)^\top\right] \right\rbrace \right)
	\end{equation*}
	for $i \geq 0$, where $D^{a^{(i)}}$ is defined by~\eqref{eq:def_grad_proc}.
\end{remark}

\subsection{A finite-iteration comparison on the structural space}
\label{sec:fb-comparison}

While the preceding results quantify convergence towards a minimizer of $\mathcal{J}_n$ at a fixed feature resolution, we now compare the computed iterates directly with the structural optimum $V_{\mathfrak{X}}$.

\subsubsection{General error bounds and iteration budgets}

We first derive a finite-iteration error bound based on arbitrary comparators in $\mathcal{A}_n$, without requiring attainment of the infimum of $\mathcal{J}_n$.

\begin{theorem}[Finite-iteration error]
    \label{thm:fb-comparison}
    Let Assumptions~\ref{ass:contr_proc} and~\ref{ass:splitting} hold, with $P_n\geq 0$, $P_n(0)=0$ and $\Xi_n(\mathcal{A}_n)\subseteq\mathfrak{X}$. Let $X^\star$ minimize $\mathcal{J}$ on the closed linear space $\mathfrak{X}$. Set $L=\max\{L_f,L_g\}$ and $B=\mathcal{J}(0)-V_{\mathfrak{X}}$. Start \eqref{eq:relaxed-pure-step}--\eqref{eq:relaxed-step} at zero with $\gamma_n^{(i)}=\gamma_n\in(0,1/L_n]$ and $0<\lambda_n^{(i)}\leq 1$. For $I\geq 1$ and $W_{n,I}=1+\sum_{i=1}^{I-1}\lambda_n^{(i)}$,
    \begin{equation}
        \label{eq:fb-comparison}
        0\leq\mathcal{J}_n(\alpha^{(I)})-V_{\mathfrak{X}} 
        \leq \frac{(1-\lambda_n^{(0)})B}{W_{n,I}}
            +\inf_{\beta\in\mathcal{A}_n}\left\{
            \frac{L}{2}\Vert\Xi_n\beta-X^\star\Vert^2
            +P_n(\beta)+\frac{\Vert\beta\Vert^2}{2\gamma_n W_{n,I}}\right\}.
    \end{equation}
    For unrelaxed steps with $\lambda^{(i)}_n=1$, we have $W_{n,I}=I$ and the first term vanishes.
\end{theorem}
\begin{proof}
    See Appendix~\ref{app:fb-comparison}.
\end{proof}

The infimum in \eqref{eq:fb-comparison} balances approximation, regularization and optimization errors. The following corollary establishes asymptotic optimality with vanishing or zero regularization.

\begin{corollary}[Vanishing or zero regularization]
    \label{cor:fb-budget}
    Suppose Theorem~\ref{thm:fb-comparison} applies at each level $n\in\mathbb{N}$, let Assumption~\ref{ass:assumption__GoodFeatureProcesses} hold and let $E_n:\mathcal{A}_n\to\mathcal{A}_{n+1}$ be linear maps satisfying $\Xi_{n+1}E_n=\Xi_n$ and $\Vert E_n\Vert_{\mathrm{op}}\leq C$, for some $C\geq1$. If $P_n(\cdot):=\varepsilon_n\Vert\cdot\Vert_{\mathcal{A}_n}^2$ with $\varepsilon_n\geq0$ and $(I_n)_{n\in\mathbb{N}}\subset\mathbb{N}$ satisfies
    \begin{equation}
        \label{eq:cor:fb-budget}
        W_{n,I_n} \quad \overset{n \rightarrow \infty}{\longrightarrow} \quad \infty \qquad \text{and} \qquad
        C^{2n}\left(\varepsilon_n+
        \tfrac{1}{2\gamma_n W_{n,I_n}}\right) \quad \overset{n \rightarrow \infty}{\longrightarrow} \quad 0,
    \end{equation}
    then $\mathcal{J}_n(\alpha_n^{(I_n)})\to V_{\mathfrak{X}}$.
\end{corollary}
\begin{proof}
    Fix $k\in\mathbb{N}$ and $\beta\in\mathcal{A}_k$. For $n>k$, set $\beta_n:=E_{n-1}\cdots E_k\beta$.
    By assumption, $\Xi_n\beta_n=\Xi_k\beta$ and $\Vert\beta_n\Vert_{\mathcal{A}_n}\leq C^{n-k}\Vert\beta\Vert_{\mathcal{A}_k}$. Applying \eqref{eq:fb-comparison} with comparator $\beta_n$ and passing to the upper limit yields
    \[
        0\leq\limsup_{n\to\infty}
        \bigl(\mathcal{J}_n(\alpha_n^{(I_n)})-V_{\mathfrak{X}}\bigr)
        \leq\frac{L}{2}\Vert\Xi_k\beta-X^\star\Vert_{\Htwo}^2.
    \]
    The claim follows from Assumption~\ref{ass:assumption__GoodFeatureProcesses} by denseness.
\end{proof}

For norm-preserving extensions $E_n$ (e.g., zero-padding embeddings), we take $C=1$. With unrelaxed steps and $\gamma_n=1/L_n$, the conditions \eqref{eq:cor:fb-budget} reduce to $\varepsilon_n\to0$ and $\frac{L_n}{I_n}\to0$. Thus, the iteration budget should grow sufficiently fast relative to the smoothness constant $L_n$.

\subsubsection{Error bounds for orthonormal features}
\label{sec:fb-two-sided}

We now specialize Theorem~\ref{thm:fb-comparison} to nested orthonormal features, which admit norm-preserving extensions and are relevant to the Volterra-extended numerical example in Section~\ref{s:pr_imp}. 

Under the hypotheses of Theorem~\ref{thm:fb-comparison}, let $U=\Htwo[\mathbb{R}^{d_0}]$ and define $\mathcal{G}u=(u,\mathcal{K}u)$ for a bounded linear memory operator $\mathcal{K}$, with $\mathfrak{X}=\mathcal{G}(U)$. Write $h:=\mathcal{J}\circ \mathcal{G}$ and $X^\star=\mathcal{G}u^\star$. For static control $\mathcal{A}_n=\mathcal{A}_n^{\mathrm{sta}}$, let $\Xi_n a=\mathcal{G}(a\Phi^n)$, where $\Phi^n$ consists of the first $m_n$ elements of an orthonormal sequence in $\Htwo[\mathbb{R}]$ with respect to $\mu$, including the terminal atom. Denoting by $\Pi_n$ the componentwise orthogonal projection onto the feature space, we set
\[
    R_n:=\Vert u^\star-\Pi_n u^\star\Vert_U^2,\qquad
    S_n:=\Vert\Pi_n u^\star\Vert_U^2,\qquad
    M\geq L\Vert \mathcal{G}\Vert_{\mathrm{op}}^2.
\]

\begin{corollary}[Orthonormal features]
    \label{cor:fb-orthonormal}
    Let $c_n(a):=\varepsilon_n\Vert a\Vert_{\Frob}^2$ with $\varepsilon_n\geq0$. For unrelaxed steps $\lambda^{(i)}=1$ with $\gamma_n=(T+1)/M$, we have
    \begin{equation}
        \label{eq:fb-orthonormal}
        \mathcal{J}_n(a^{(I)})-V_{\mathfrak{X}}
        \leq \frac{M}{2}R_n+\left((T+1)\varepsilon_n+\frac{M}{2I}\right)S_n.
    \end{equation}
\end{corollary}
\begin{proof}
    By orthonormality, $\Vert a\Phi^n\Vert_U^2=\Vert a\Vert_{\Frob}^2=\Vert a\Vert_{\mathcal{A}_n}^2/(T+1)$, so the prescribed step size is admissible. Taking the coefficient matrix of $\Pi_n u^\star$ as comparator in \eqref{eq:fb-comparison} yields the claim.
\end{proof}

While \eqref{eq:fb-orthonormal} provides an explicit upper bound on excess cost, strong convexity complements this estimate with a lower bound capturing the unavoidable approximation error and establishes a geometric convergence rate for the optimization error independent of the feature dimension.

\begin{theorem}[Approximation and optimization errors]
    \label{thm:fb-two-sided}
    In the setting of Corollary~\ref{cor:fb-orthonormal}, allow constant relaxation $\lambda^{(i)}=\theta\in(0,1]$ and suppose that $h$ is $p$-strongly convex, for some $p>0$. Set $q:=1-\theta p/M\in[0,1)$ and define $D_n(c):=\frac{c}{2}R_n+\frac{c(T+1)\varepsilon_n}{c+2(T+1)\varepsilon_n}S_n$, for $c>0$. Then, the optimal penalized excess cost $\Delta_n:=\min_{a\in\mathcal{A}_n^{\mathrm{sta}}}\mathcal{J}_n(a)-V_{\mathfrak{X}}$ and the optimization error $\Gamma_n^{(I)}:=\mathcal{J}_n(a^{(I)})-V_{\mathfrak{X}}-\Delta_n$ satisfy
    \begin{align}
        D_n(p)&\leq\Delta_n\:\leq D_n(M),
        \label{eq:fb-level}\\
        0&\leq\Gamma_n^{(I)}\leq q_n^I(B-\Delta_n),
        \label{eq:fb-geometric}
    \end{align}
    where $q_n:=1-\theta\frac{p+2(T+1)\varepsilon_n}{M+2(T+1)\varepsilon_n}\leq q$.
    In particular, if $\varepsilon_n=0$, then
    \begin{equation}
        \label{eq:fb-tail}
        \frac{p}{2}R_n
        \leq\mathcal{J}\big(\Xi_n(a^{(I)})\big)-V_{\mathfrak{X}}
        \leq\frac{M}{2}R_n+Bq^I,
    \end{equation}
    with the lower bound holding for every $a\in\mathcal{A}_n^{\mathrm{sta}}$.
\end{theorem}
\begin{proof}
    Since $\nabla h(u^\star)=0$, strong convexity and $M$-smoothness yield
    \begin{equation}
        \label{eq:fb-rate-sandwich}
        \frac{p}{2}\Vert u-u^\star\Vert_U^2
        \leq h(u)-V_{\mathfrak{X}}
        \leq\frac{M}{2}\Vert u-u^\star\Vert_U^2.
    \end{equation}
    Writing $\Pi_n u^\star=A_n\Phi^n$, orthonormality yields
    $\Vert a\Phi^n-u^\star\Vert_U^2=R_n+\Vert a-A_n\Vert_{\Frob}^2$ and $\Vert A_n\Vert_{\Frob}^2=S_n$. Adding the penalty to \eqref{eq:fb-rate-sandwich} and minimizing the resulting quadratic bounds gives \eqref{eq:fb-level}, since
    \[
        \min_a\left\{
        \frac{c}{2}\bigl(R_n+\Vert a-A_n\Vert_{\Frob}^2\bigr)
        +(T+1)\varepsilon_n\Vert a\Vert_{\Frob}^2
        \right\}=D_n(c).
    \]
    In Frobenius coordinates, $\mathcal{J}_n$ is $\ell_-$-strongly convex and $\ell_+$-smooth, with $\ell_-:=p+2(T+1)\varepsilon_n$ and $\ell_+:=M+2(T+1)\varepsilon_n$, and hence admits a unique minimizer. With $\gamma_n=(T+1)/M$, the quadratic proximal map transforms the relaxed forward-backward step into a gradient step of size $\theta/\ell_+$. The standard descent estimate thus yields
    $\Gamma_n^{(i+1)}\leq(1-\theta\ell_-/\ell_+)\Gamma_n^{(i)}=q_n\Gamma_n^{(i)}$.
    Since $\Gamma_n^{(0)}=B-\Delta_n$, iteration gives \eqref{eq:fb-geometric}. Finally, setting $\varepsilon_n=0$ in \eqref{eq:fb-level}--\eqref{eq:fb-geometric} yields \eqref{eq:fb-tail}, whose lower bound follows from \eqref{eq:fb-rate-sandwich}.
\end{proof}

The strong convexity assumption on $h$ holds, in particular, if $\mathcal{J}$ is $p$-strongly convex on $\mathfrak{X}$, since $\Vert \mathcal{G}u\Vert_{\Htwo}\geq\Vert u\Vert_U$. Crucially, the geometric factor $q$ is independent of the feature dimension $m_n$. If $R_n+\varepsilon_n=\mathcal{O}(m_n^{-2s})$ for some $s>0$ and $m_n\to\infty$, then $\Delta_n=\mathcal{O}(m_n^{-2s})$. For $0<q<1$, choosing $I_n\geq 2s\log(m_n)/(-\log q)$ ensures that $\Gamma_n^{(I_n)}=\mathcal{O}(m_n^{-2s})$, thus preserving the approximation order with a logarithmic iteration budget. For $q=0$, one iteration suffices. These bounds concern exact gradients and exclude sampling, regression and time discretization errors.

\subsection{Regularized solutions and strong convergence}
\label{sec:fb-consistency}

We now study asymptotic optimality for nonnegative coercive penalties and establish weak subsequential compactness of the synthesized states, as well as strong convergence under strong convexity.

\begin{theorem}[Asymptotic optimality of regularized controls]
    \label{thm:regularized_asymptotic_optimality}
    Let Assumptions~\ref{ass:contr_proc}, \ref{ass:agent_energy}, \ref{ass:agent_energy_coercivity}, \ref{ass:assumption__GoodFeatureProcesses} and~\ref{ass:control_coerc} hold, with $c_n\geq0$ and $\dom(P_n)\neq\emptyset$. Suppose that a minimizer $X^\star$ of $\mathcal{J}$ on $\mathfrak{X}$ admits a recovery sequence $(\beta_n)_{n\in\mathbb{N}}$, with $\beta_n\in\mathcal{A}_n$, satisfying
    \begin{equation}
        \label{eq:thm:regularized_asymptotic_optimality}
        \Xi_n\beta_n \quad \overset{n \rightarrow \infty}{\longrightarrow} \quad X^\star\quad\text{in }\Htwo, \qquad \text{and} \qquad P_n(\beta_n) \quad \overset{n \rightarrow \infty}{\longrightarrow} \quad 0.
    \end{equation}
    Then, the following holds:
    \begin{enumerate}[label=(\roman*)]
        \item\label{thm:regularized_asymptotic_optimality1} The regularized optimal values satisfy
        \[
            V_n:=\min_{\alpha\in\mathcal{A}_n}\mathcal{J}_n(\alpha) \quad \overset{n \rightarrow \infty}{\longrightarrow} \quad V_{\mathfrak{X}}.
        \]

        \item\label{thm:regularized_asymptotic_optimality2} For any sequence $\alpha_n\in\mathcal{A}_n$ satisfying $\mathcal{J}_n(\alpha_n)-V_n \rightarrow 0$, we have
        \[
            \mathcal{J}_n(\alpha_n) \quad \overset{n \rightarrow \infty}{\longrightarrow} \quad V_{\mathfrak{X}} \qquad \text{and} \qquad P_n(\alpha_n) \quad \overset{n \rightarrow \infty}{\longrightarrow} \quad 0.
        \]
        Moreover, $(\Xi_n\alpha_n)_{n\in\mathbb{N}}$ admits a weakly convergent subsequence, and every weak subsequential limit minimizes $\mathcal{J}$ on $\mathfrak{X}$.

        \item\label{thm:regularized_asymptotic_optimality3} If $\mathcal{J}$ is $p$-strongly convex on $\mathfrak{X}$ for some $p>0$, then $X^\star$ is unique and every sequence $(\alpha_n)_n$ with $\mathcal{J}_n(\alpha_n)-V_n \rightarrow 0$ satisfies
        \[
            \Vert\Xi_n\alpha_n-X^\star\Vert_{\Htwo}^2 \leq \frac{2}{p}\bigl(\mathcal{J}_n(\alpha_n)-V_{\mathfrak{X}}\bigr) \quad \overset{n \rightarrow \infty}{\longrightarrow} \quad 0.
        \]
    \end{enumerate}
\end{theorem}
\begin{proof}
    Proposition~\ref{prop:existence} ensures attainment of $V_n$. By continuity of $\mathcal{J}$ and the recovery condition, we have
    \[
        V_{\mathfrak{X}}\leq V_n \leq \mathcal{J}_n(\beta_n) \quad \overset{n \rightarrow \infty}{\longrightarrow} \quad V_{\mathfrak{X}}.
    \]
    Hence, for any sequence satisfying $\mathcal{J}_n(\alpha_n)-V_n \rightarrow 0$, it follows that
    \[
        0 \leq P_n(\alpha_n) \leq \mathcal{J}_n(\alpha_n)-V_{\mathfrak{X}} \quad \overset{n \rightarrow \infty}{\longrightarrow} \quad 0.
    \]
    Thus, $\mathcal{J}(\Xi_n\alpha_n)\to V_{\mathfrak{X}}$. Coercivity yields boundedness of the synthesized states, while weak lower semicontinuity of $\mathcal{J}$ and weak closedness of $\mathfrak{X}$ imply optimality of every weak subsequential limit. Finally, strong convexity and optimality of $X^\star$ on $\mathfrak{X}$ imply that
    \[
        \frac{p}{2}\Vert\Xi_n\alpha_n-X^\star\Vert_{\Htwo}^2
        \leq\mathcal{J}(\Xi_n\alpha_n)-V_{\mathfrak{X}}
        \leq\mathcal{J}_n(\alpha_n)-V_{\mathfrak{X}},
    \]
    which completes the proof.
\end{proof}

The strong convergence estimate also applies directly to the states synthesized from the iterates in Corollary~\ref{cor:fb-budget} whenever $\mathcal{J}$ is strongly convex on $\mathfrak{X}$, even in the absence of regularization.

\begin{remark}
    \label{rem:regularized_asymptotic_optimality}
    For the quadratic penalties and coefficient extensions of Corollary~\ref{cor:fb-budget}, the condition $\varepsilon_n C^{2n}\to0$ ensures the recovery condition \eqref{eq:thm:regularized_asymptotic_optimality}. Indeed, the extension argument in the proof of Corollary~\ref{cor:fb-budget} yields
    \[
        \inf_{\beta\in\mathcal{A}_n}\left\{
        \Vert\Xi_n\beta-X^\star\Vert_{\Htwo}^2+P_n(\beta)
        \right\} \quad \overset{n \rightarrow \infty}{\longrightarrow} \quad 0.
    \]
    A sequence of $1/n$-minimizers therefore provides the desired recovery sequence.
\end{remark}

\begin{remark}
    \label{rem::remark10}
    In the setting of Theorem~\ref{thm:regularized_asymptotic_optimality} and Remark~\ref{rem:regularized_asymptotic_optimality}, let $\varepsilon_n>0$ and Assumption~\ref{ass:splitting} hold. For FB iterates $(\alpha^{(i)}_n)_i$ initialized at zero, with $\gamma^{(i)}=\gamma_n\in(0,1/L_n]$ and $0<\underline{\lambda}_n\leq\lambda^{(i)}\leq1$, Theorem~\ref{thm:geometric-convergence} yields
    \[
        0\leq\mathcal{J}_n(\alpha_n^{(I_n)})-V_n
        \leq B\left(1-\frac{2\underline{\lambda}_n\gamma_n\varepsilon_n}
        {1+2\gamma_n\varepsilon_n}\right)^{I_n}.
    \]
    Thus, $\mathcal{J}_n(\alpha_n^{(I_n)})-V_n \rightarrow 0$ holds whenever the right-hand side vanishes. Corollary~\ref{cor:fb-budget} provides an alternative convergence criterion that also covers zero regularization.
\end{remark}

\section{Numerical examples}
\label{sec:examples}

We consider two stochastic optimal control problems within the path feature control framework and solve them numerically using the forward-backward (FB) splitting method of Section~\ref{sec:algorithms}. We first study a flat linear-quadratic problem with deterministic feature coefficients, which admits an explicit minimizer. We then consider an optimal liquidation problem with temporary and transient price impact, combining signature features with a Volterra-type synthesis map.

\subsection{Flat linear-quadratic problem}
\label{s:LQR__flat}

In the setting of Section~\ref{s:flat}, let $H_n = \mathbb{R}^{d \times m_n}$, let $\mathcal{A}_n = \mathcal{A}_n^{\mathrm{det}}$ consist of deterministic controls and let $Y \in \Htwo$ be an exogenous process. We define the controlled process by
\[
X_t^{n,\alpha} := \Xi_n(\alpha)_t = \alpha_t \Phi_t^n.
\]
For a symmetric positive definite matrix $Q \in \mathbb{R}^{d \times d}$, a target $x^\star \in \mathbb{R}^d$ and $\rho > 0$, we consider the (pointwise) flat linear-quadratic problem
\begin{equation}
    \label{eq:flat_LQR}
    \begin{aligned}
        \mathcal{J}_n(\alpha) & := \mathbb{E}\Bigg[ \int_0^T \big( (X_t^{n,\alpha}+Y_t-x^\star)^\top Q (X_t^{n,\alpha}+Y_t-x^\star) + \rho \|\alpha_t\|_{\Frob}^2 \big)\,\ud t \\
        & \qquad\qquad\qquad + (X_T^{n,\alpha}+Y_T-x^\star)^\top Q (X_T^{n,\alpha}+Y_T-x^\star) + \rho \|\alpha_T\|_{\Frob}^2 \Bigg].
    \end{aligned}
\end{equation}
This has the form \eqref{eq:def:Jn} with $f(x,y)=g(x,y)=(x+y-x^\star)^\top Q(x+y-x^\star)$ and $c_n(a)=\rho\|a\|_{\Frob}^2$.

\begin{proposition}[Explicit solution of the flat linear-quadratic problem]
    \label{prop:flat_LQR}
    For $(\lambda+\delta_T)$-a.e.\ $t\in[0,T]$, define
    \[
    \Sigma_t := \mathbb{E}\left[ \Phi_t^n(\Phi_t^n)^\top \right], \qquad r_t := \mathbb{E}\left[ (x^\star-Y_t)(\Phi_t^n)^\top \right],
    \]
    and suppose $\operatorname*{ess\,sup}_{t\in[0,T]}\mathbb{E}[\Vert\Phi_t^n\Vert^2]<\infty$ with respect to $\lambda+\delta_T$. Then, the unique minimizer of \eqref{eq:flat_LQR} over $\mathcal{A}_n^{\mathrm{det}}$ satisfies
    \begin{equation}
        \label{eq:alpha_star_flat_LQR}
        \operatorname{vec}(\alpha_t^\star) = \left(\Sigma_t\otimes Q + \rho I_{dm_n}\right)^{-1}\operatorname{vec}(Qr_t),
    \end{equation}
    for $(\lambda+\delta_T)$-a.e.\ $t\in[0,T]$, where $\operatorname{vec}:\mathbb{R}^{d\times m_n}\rightarrow\mathbb{R}^{dm_n}$ stacks matrix columns.
\end{proposition}
\begin{proof}
    Since running and terminal costs coincide, $\mathcal{J}_n(\alpha)=\int_{[0,T]}j_t(\alpha_t)(\lambda+\delta_T)(\ud t)$, where
    \[
    j_t(a):= \mathbb{E}\left[(Y_t+a\Phi_t^n-x^\star)^\top Q (Y_t+a\Phi_t^n-x^\star)\right]+\rho\|a\|_{\Frob}^2.
    \]
    Its gradient is $\nabla j_t(a) = 2(Qa\Sigma_t-Qr_t)+2\rho a$, so the unique minimizer satisfies $Qa\Sigma_t+\rho a=Qr_t$. Vectorization gives \eqref{eq:alpha_star_flat_LQR}, since $\Sigma_t\otimes Q+\rho I_{dm_n}$ is positive definite. Measurability and square integrability follow from the moment assumptions and
    \[
    \|\alpha_t^\star\|_{\Frob} \leq \frac{\|Q\|_{\mathrm{op}}}{\rho} \mathbb{E}[\Vert x^\star - Y_t \Vert^2]^{1/2} \mathbb{E}[\Vert\Phi_t^n\Vert^2]^{1/2}.
    \]
\end{proof}

The gradient of the smooth part and the pointwise proximal map on $\mathcal{A}_n^{\mathrm{det}}$ are
\[
\nabla F_n(\alpha)_t = 2Q(\alpha_t\Sigma_t-r_t), \qquad \prox_{\gamma c_n}(a) = \frac{a}{1+2\gamma\rho}.
\]
Hence, the FB iteration is for $(\lambda+\delta_T)$-a.e.\ $t\in[0,T]$ given by
\begin{equation*}
    \begin{aligned}
        \widetilde{\alpha}_t^{(i+1)} &= \frac{\alpha_t^{(i)}-2\gamma Q(\alpha_t^{(i)}\Sigma_t-r_t)}{1+2\gamma\rho},\\
        \alpha_t^{(i+1)} &= (1-\lambda^{(i)})\alpha_t^{(i)}+\lambda^{(i)}\widetilde{\alpha}_t^{(i+1)}.
    \end{aligned}
\end{equation*}
The moments $\Sigma_t$ and $r_t$ can be estimated once from simulated feature and exogenous paths, without pathwise coefficient optimization or dynamic programming.

For the numerical experiment, we choose $T=1$, $d=2$, $m_n=3$, $x^\star=(0.5,0.5)^\top$, $\rho=0.1$, and the fixed positive definite matrix
\[
Q = \begin{pmatrix}
    1 & 1/4\\
    1/4 & 3/4
\end{pmatrix},
\qquad
\|Q\|_{\mathrm{op}} = \frac{7+\sqrt{5}}{8}\approx 1.1545.
\]
The feature coordinates $\Phi^n_t := (\varphi^1_t,\ldots,\varphi^3_t)^\top$ follow independent Jacobi diffusions
\[
\ud\varphi_t^j = 3(0.6-\varphi_t^j)\,\ud t + 0.5\sqrt{\varphi_t^j(1-\varphi_t^j)}\,\ud W_t^j, \qquad \varphi_0^j=0.5, \qquad j=1,2,3.
\]
The exogenous process follows Ornstein--Uhlenbeck dynamics
\[
\ud Y_t = -2Y_t\,\ud t + 0.2\begin{pmatrix}\ud W_t^1\\ \ud W_t^2\end{pmatrix},
\qquad
Y_0 = \begin{pmatrix}0.2\\ -0.1\end{pmatrix}.
\]
Thus, $Y$ and $\Phi^n$ are correlated through common Brownian drivers.

We simulate $M=5000$ joint trajectories with $N=200$ equal time steps, using projected Euler--Maruyama for the Jacobi diffusions to keep values in $[0,1]$. We compute the empirical moments
\[
\widehat\Sigma_t := \frac{1}{M}\sum_{k=1}^M \Phi_t^{n,(k)}(\Phi_t^{n,(k)})^\top,
\qquad
\widehat r_t := \frac{1}{M}\sum_{k=1}^M (x^\star-Y_t^{(k)})(\Phi_t^{n,(k)})^\top,
\]
and the exact sample-average minimizer via \eqref{eq:alpha_star_flat_LQR}, with $(\Sigma_t,r_t)$ replaced by $(\widehat\Sigma_t,\widehat r_t)$. Since $\Phi_t^n\in[0,1]^3$, the smooth-part Lipschitz constant satisfies $L_n\leq 6\|Q\|_{\mathrm{op}}<6.93$, making $\gamma=0.1$ admissible. We use $\lambda^{(i)}=\vartheta=0.8$ and $I=100$ iterations.

\begin{figure}[ht]
	\centering
	\begin{minipage}[t]{0.48\textwidth}
		\centering
		\includegraphics[height=6.0cm, clip]{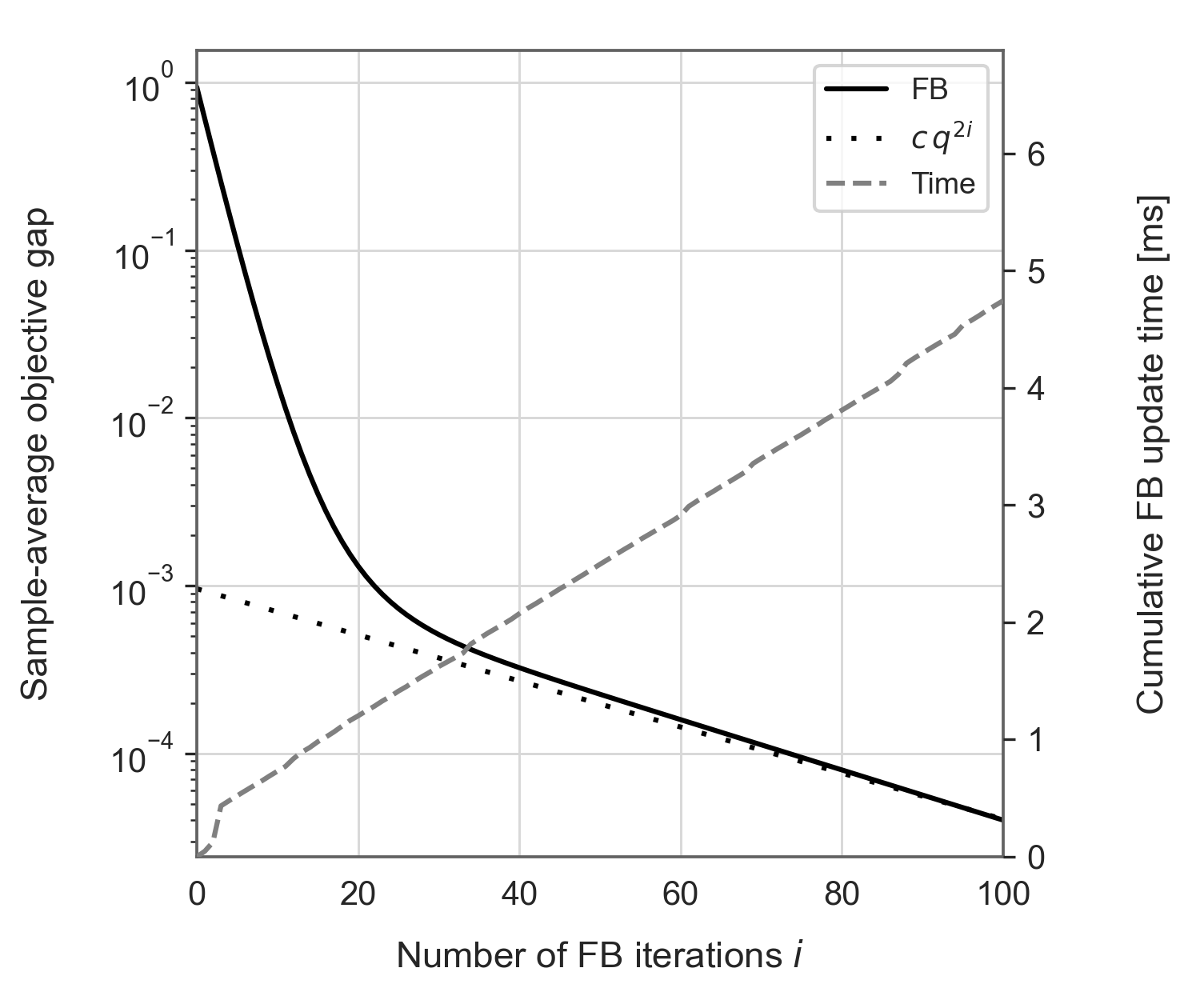}

        \vspace{-0.2cm}
		{\footnotesize {\bf (a)} Convergence rate and running time}
	\end{minipage}
	\hfill
	\begin{minipage}[t]{0.48\textwidth}
		\centering
		\includegraphics[height=6.0cm, clip]{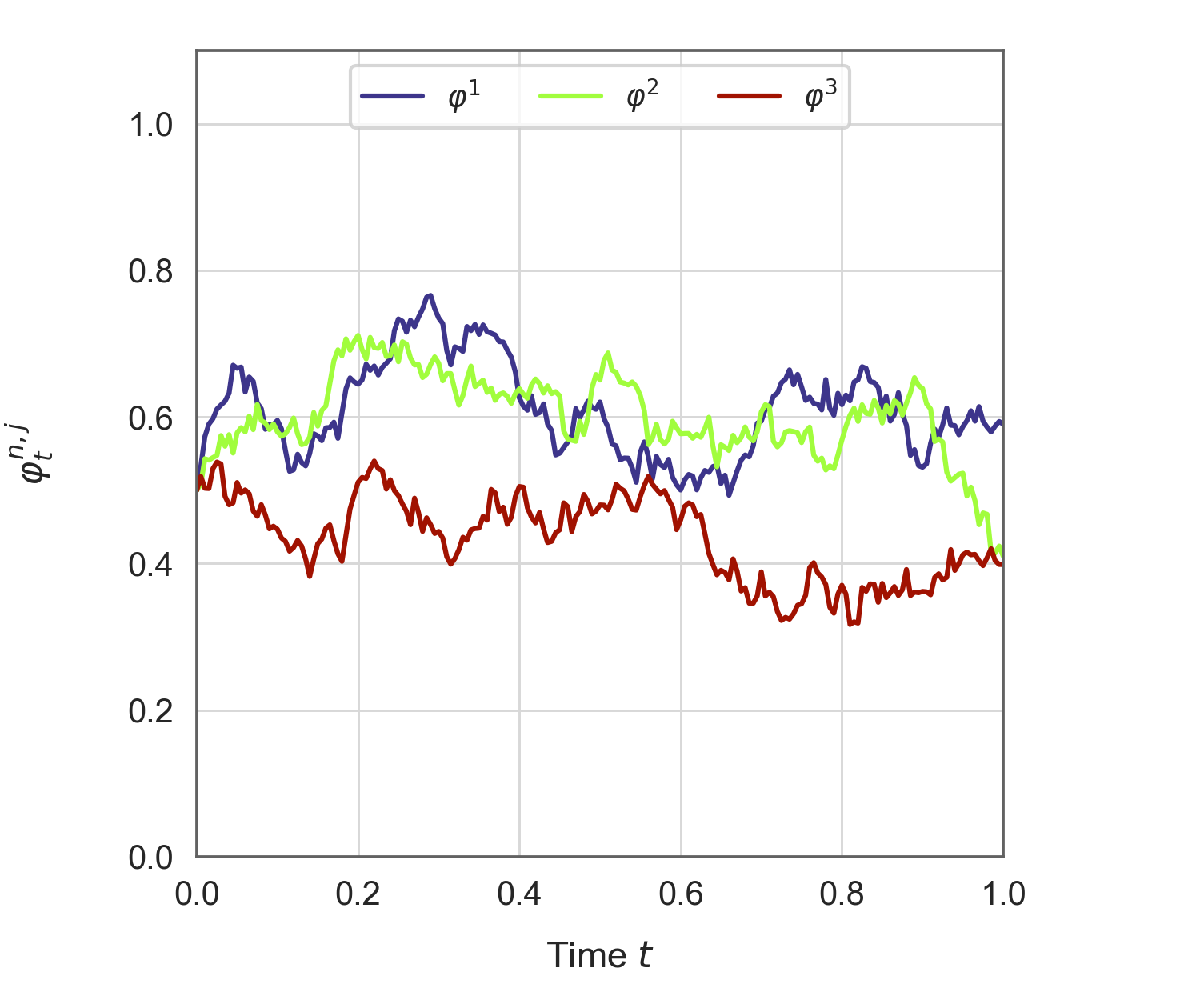}

        \vspace{-0.2cm}
		{\footnotesize {\bf (b)} Feature process $\Phi^n$}
	\end{minipage}
	
	\begin{minipage}[t]{0.48\textwidth}
		\centering
		\includegraphics[height=6.0cm, clip]{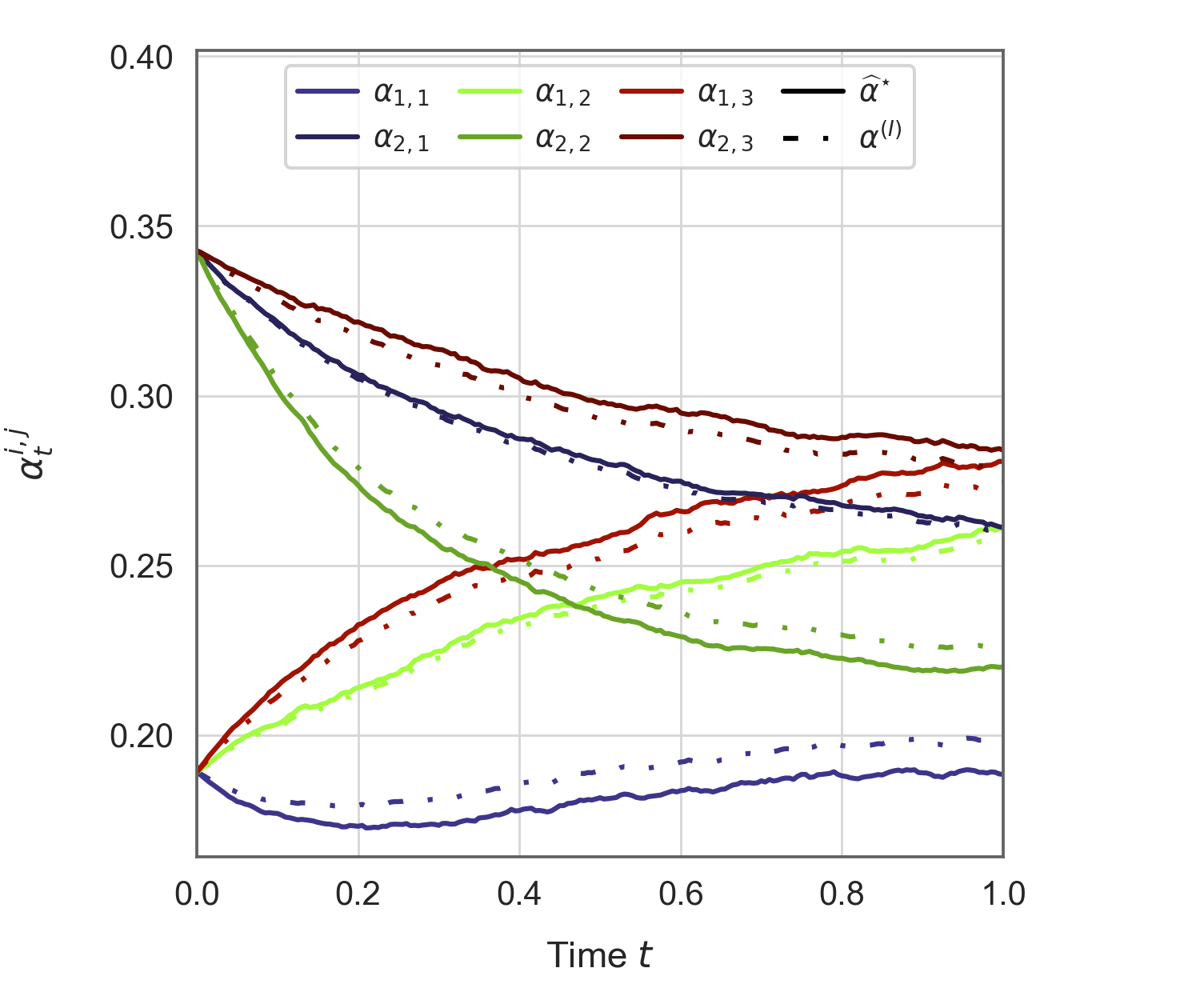}

        \vspace{-0.2cm}
		{\footnotesize {\bf (c)} Deterministic control $\alpha$}

        \vspace{0.2cm}
	\end{minipage}
	\hfill
	\begin{minipage}[t]{0.48\textwidth}
		\centering
		\includegraphics[height=6.0cm, clip]{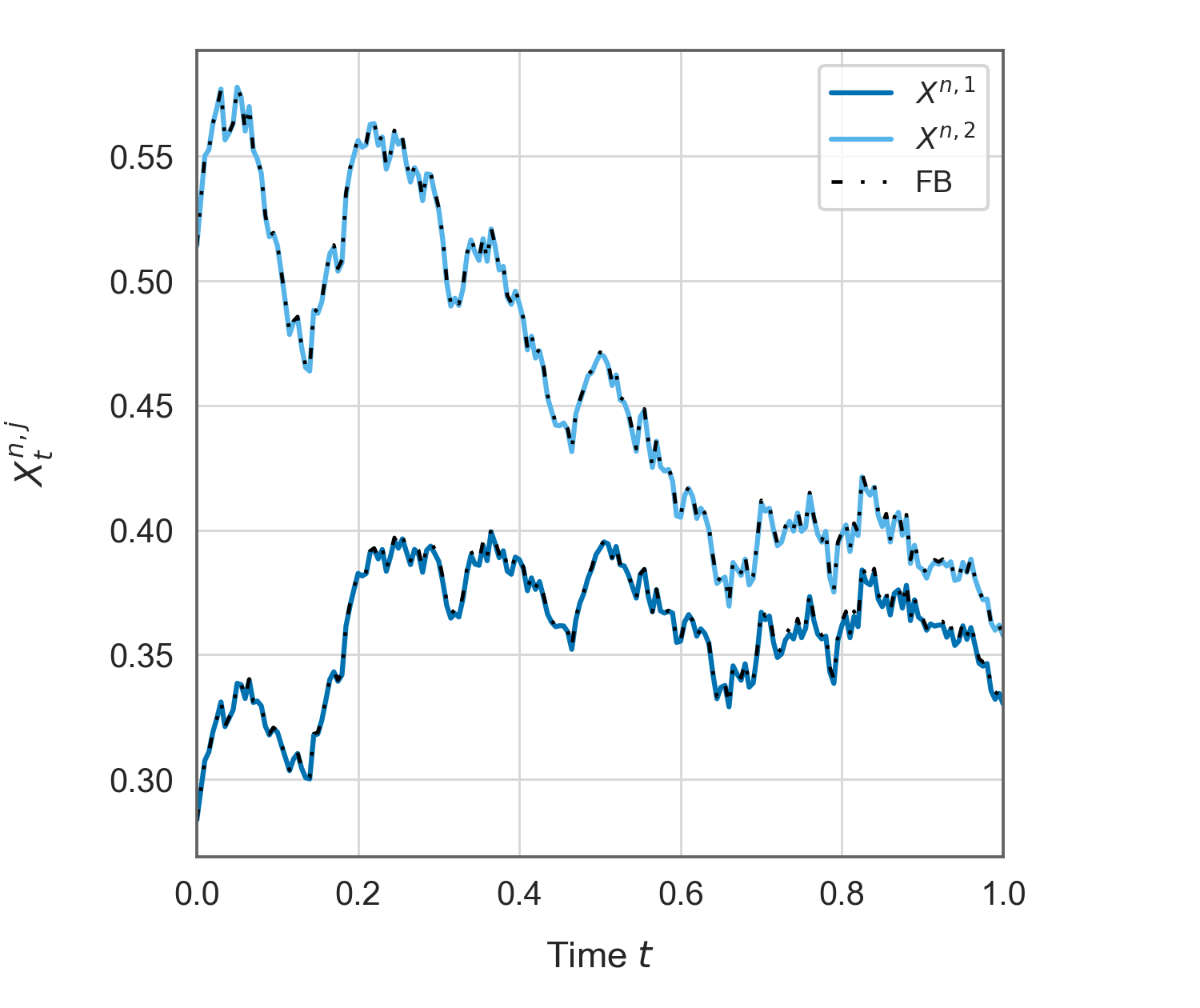}

        \vspace{-0.2cm}
		{\footnotesize {\bf (d)} Controlled process $X^{n,\alpha}$}

        \vspace{0.2cm}
	\end{minipage}

    \vspace{0.2cm}
    
	\caption{Flat linear-quadratic problem: (a) sample-average objective gap of the FB iterations and fitted geometric reference curve $cq^{2i}$, (b) simulated Jacobi feature process, (c) exact sample-average minimizer and FB approximation, and (d) corresponding controlled processes along one simulated trajectory.}
	\label{fig:flat_LQR}
\end{figure}

We plot the sample-average objective gap $\widehat{\mathcal{J}}_n(\alpha^{(i)})-\widehat{\mathcal{J}}_n(\widehat\alpha^\star)$ on semilogarithmic axes. By Theorem~\ref{thm:geometric-convergence} with strong convexity parameter $2\rho$, the iterates contract with factor $q=1-\vartheta+\frac{\vartheta}{1+2\gamma\rho}\approx 0.9843$. Since the sample-average objective is quadratic with Hessian $\widehat H$ in the time-weighted discrete inner product, its gap is bounded by
\[
\widehat{\mathcal{J}}_n(\alpha^{(i)})-\widehat{\mathcal{J}}_n(\widehat\alpha^\star)
\leq \frac{1}{2}\lambda_{\max}(\widehat H)q^{2i}\|\alpha^{(0)}-\widehat\alpha^\star\|_{\mathrm{grid}}^2,
\]
where the grid norm uses the quadrature weights including the unit terminal mass. For the fixed
sample, the iteration error is transformed by the symmetric matrix $I_{\mathrm{grid}} -\vartheta\gamma\widehat{H}/(1+2\gamma\rho)$, where $I_{\mathrm{grid}}$ denotes the identity on the grid space. Its eigenvalues lie in $[1-\vartheta,q]$ by the step bound, so in this quadratic case the initial objective gap times $q^{2i}$ also bounds the gap. The dotted curve in Figure~\ref{fig:flat_LQR}, with $c$ fitted to the final iterates, serves only as a reference for the convergence slope, where $q^{100} \approx 0.206$. The exact solution in the figure
minimizes the same sampled problem used for the updates. The comparison isolates optimization
error and does not measure statistical error.

\subsection{Volterra-extended optimal liquidation}
\label{s:pr_imp}

As a second example, we extend the flat control problem of Section~\ref{s:flat} to account for the effect of past trades on inventory and prices. Both cumulative sales and transient price impact can be expressed as Volterra integrals of the trading rate.

\subsubsection{Volterra synthesis and adjoints}

Let $d:=d_0+d_1$, $H_n:=\mathbb{R}^{d_0\times m_n}$ and $K\in L^2([0,T];\mathbb{R}^{d_1\times d_0})$. For $u\in\Htwo[\mathbb{R}^{d_0}]$, we define the maps
\[
    (\mathcal{K}u)_t:=\int_0^t K(t-s)u_s\,\ud s,\qquad t\in[0,T],
\]
and $\mathcal{G}u:=(u,\mathcal{K}u)$. By the Cauchy--Schwarz inequality, it follows that
\begin{equation}
    \label{eq:volterra_operator_bound}
    \Vert\mathcal{K}u\Vert_{\Htwo[\mathbb{R}^{d_1}]}^2\leq (T+1)\Vert K\Vert_{L^2}^2\Vert u\Vert_{\Htwo[\mathbb{R}^{d_0}]}^2.
\end{equation}
Thus, $\mathcal{K}$ is bounded and its graph $\mathfrak{X}:=\mathcal{G}(\Htwo[\mathbb{R}^{d_0}])$ is a closed linear subspace of $\Htwo[\mathbb{R}^d]$.

Fix $\diamond\in\lbrace\mathrm{sto},\mathrm{det},\mathrm{sta}\rbrace$. Let $\Phi^n$ be a progressively measurable $\mathbb{R}^{m_n}$-valued feature process that is not $\mu$-a.e.~zero and satisfies $C_{\Phi^n}^\diamond<\infty$ as in Table~\ref{tab:ex:flat_ass}. For $\alpha\in\mathcal{A}_n^\diamond$, we set
\begin{equation}
    \label{eq:volterra_synthesis}
    X^{n,\alpha}:=\Xi_n^\diamond(\alpha):=\mathcal{G} u^{n,\alpha}, \qquad \text{with} \qquad u_t^{n,\alpha}:=\alpha_t\Phi_t^n, \quad t \in [0,T].
\end{equation}
Then, Assumption~\ref{ass:contr_proc} holds, and the flat synthesis bound together with \eqref{eq:volterra_operator_bound} implies
\begin{equation}
    \label{eq:volterra_synthesis_bound}
    0<\Vert\Xi_n^\diamond\Vert_{\mathrm{op}}\leq C_{\Phi^n}^\diamond\sqrt{1+(T+1)\Vert K\Vert_{L^2}^2}.
\end{equation}
For $\mathcal{U}_n^\diamond:=\lbrace\alpha\Phi^n:\alpha\in\mathcal{A}_n^\diamond\rbrace$, we use that $\Xi_n^\diamond(\mathcal{A}_n^\diamond)=\mathcal{G}(\mathcal{U}_n^\diamond)$ and that $\mathcal{G}$ is continuous to conclude that Assumption~\ref{ass:assumption__GoodFeatureProcesses} holds whenever the spaces $\mathcal{U}_n^\diamond$ are nested and their union is dense in $\Htwo[\mathbb{R}^{d_0}]$. Under Assumptions~\ref{ass:agent_energy} and~\ref{ass:agent_energy_coercivity}, we furthermore have
\[
    V_{\mathfrak{X}}=\min_{u\in\Htwo[\mathbb{R}^{d_0}]}\mathcal{J}(\mathcal{G}u).
\]
If $\Vert\Phi_t^n\Vert\geq c>0$, $\mu$-a.e., the minimum-norm stochastic control representing $u_t$ is $\alpha_t=\frac{u_t(\Phi_t^n)^\top}{\Vert\Phi_t^n\Vert^2}$. As $\Vert\alpha_t\Vert_\Frob\leq\Vert u_t\Vert/c$, we obtain $\Xi_n^{\mathrm{sto}}(\mathcal{A}_n^{\mathrm{sto}})=\mathfrak{X}$ under the stochastic feature bound.

For $X=(X^1,X^2)\in\Htwo[\mathbb{R}^{d_0}]\oplus\Htwo[\mathbb{R}^{d_1}]$, we define
\[
    \Gamma_t^X:=\begin{cases}
        X_t^1+\int_t^T K(s-t)^\top X_s^2\,\ud s+K(T-t)^\top X_T^2 &\text{if } t<T,\\
        X_T^1 &\text{if } t=T.
    \end{cases}
\]
The term $K(T-t)^\top X_T^2$ accounts for the terminal atom in $\mu$. At $t=T$, only $X_T^1$ contributes since the Volterra integral does not depend on the terminal coordinate $u_T$. Fubini's theorem and the flat adjoint formulas give
\begin{align*}
    \bigl((\Xi_n^{\mathrm{sto}})^*X\bigr)_t&=\mathbb{E}\left[\Gamma_t^X \big\vert \mathcal{F}_t\right](\Phi_t^n)^\top, & \mu\text{-a.e.},\\
    \bigl((\Xi_n^{\mathrm{det}})^*X\bigr)_t&=\mathbb{E}\left[\Gamma_t^X(\Phi_t^n)^\top\right], & (\lambda+\delta_T)\text{-a.e.},\\
    (\Xi_n^{\mathrm{sta}})^*X&=\frac{1}{T+1}\mathbb{E}\left[\int_0^T\Gamma_t^X(\Phi_t^n)^\top\,\ud t+\Gamma_T^X(\Phi_T^n)^\top\right]. & \\
\end{align*}
In the first identity, a progressively measurable version of the conditional expectation is obtained by optional projection \cite[Section VI.2]{DellacherieMeyer1982}.

\subsubsection{Liquidation costs and gradients}

We consider optimal liquidation with temporary and transient price impact \cite{AlmgrenChriss2001,ObizhaevaWang2013,Gatheral2010,GatheralSchiedSlynko2012}. Let $d_0=1$, $d_1=2$ and $K(r):=(1,\kappa e^{-\rho r})^\top$ with $\kappa,\rho>0$. Write $X^{n,\alpha}=(U^{n,\alpha},Z^{n,\alpha},R^{n,\alpha})$ and suppress the superscripts $n,\alpha$ on the state variables. For an initial inventory of $q_0$ shares, the trading rate $U$, cumulative sales $Z$, remaining inventory $Q$ and transient impact $R$ satisfy
\[
    U_t=\alpha_t\Phi_t^n,\qquad Z_t=\int_0^t U_s\,\ud s,\qquad Q_t=q_0-Z_t,\qquad R_t=\kappa\int_0^t e^{-\rho(t-s)}U_s\,\ud s.
\]
The unaffected price $S^0$ and the execution price $S$ are given by
\[
    \ud S_t^0=I_t\,\ud t+\sigma_t\,\ud W_t,\qquad S_t=S_t^0-R_t-\eta U_t,\qquad \eta>0,
\]
where $I$ and $\sigma$ are bounded progressively measurable processes with $0<\underline{\sigma}\leq\sigma_t\leq\overline{\sigma}$. We value the remaining inventory at $S_T^0$. Integration by parts for $QS^0$ then gives the expected execution shortfall
\[
    \mathbb{E}\left[q_0S_0^0-\int_0^T U_tS_t\,\ud t-Q_TS_T^0\right]=\mathbb{E}\left[\int_0^T\left(\eta U_t^2+U_tR_t-I_tQ_t\right)\,\ud t\right].
\]
The stochastic integral has zero mean since $Q$ is square-integrable and $\sigma$ is bounded. Moreover, $\ud R_t=(\kappa U_t-\rho R_t)\,\ud t$ and $R_0=0$ imply
\[
    \int_0^T U_tR_t\,\ud t=\frac{\rho}{\kappa}\int_0^T R_t^2\,\ud t+\frac{R_T^2}{2\kappa}.
\]
We add a running inventory risk penalty, terminal penalties on inventory and trading rate, and quadratic regularization of the coefficients. For $\lambda_{\mathrm{risk}},\chi,\rho_{c,n}>0$, this gives
\begin{equation}
    \label{eq:pr_imp_prob}
    \mathcal{J}_n^\diamond(\alpha):=\mathbb{E}\Bigg[\int_0^T\left(\eta U_t^2+\frac{\rho}{\kappa}R_t^2+\frac{\lambda_{\mathrm{risk}}\sigma_t^2}{2}Q_t^2-I_tQ_t\right)\,\ud t + \eta U_T^2+\frac{\chi}{2}Q_T^2+\frac{R_T^2}{2\kappa}\Bigg]+\rho_{c,n}\Vert\alpha\Vert_{\mathcal{A}_n^\diamond}^2.
\end{equation}
For stochastic and deterministic controls, $\alpha_T$ is a separate coordinate. Its optimal value is zero since neither $Q_T$ nor $R_T$ depends on it. For static controls, the same control $a$ determines the entire trading rate, including $U_T=a\Phi_T^n$.

With $Y_t:=(I_t,\sigma_t)$ and $c_n(a):=\rho_{c,n}\Vert a\Vert_\Frob^2$, the decomposition $\mathcal{J}_n^\diamond=F_n^\diamond+P_n^\diamond$ corresponds to the state costs
\begin{align*}
    f((u,z,r),(\iota,s))&:=\eta u^2+\frac{\rho}{\kappa}r^2+\frac{\lambda_{\mathrm{risk}}\widehat{s}^{\,2}}{2}(q_0-z)^2-\iota(q_0-z),\\
    g((u,z,r),(\iota,s))&:=\eta u^2+\frac{\chi}{2}(q_0-z)^2+\frac{r^2}{2\kappa},
\end{align*}
where $\widehat{s}:=\min\lbrace\max\lbrace s,\underline{\sigma}\rbrace,\overline{\sigma}\rbrace$. Clipping leaves \eqref{eq:pr_imp_prob} unchanged and ensures global quadratic growth and uniform smoothness in the state variable, with
\[
    L_f=\max\lbrace 2\eta,\lambda_{\mathrm{risk}}\overline{\sigma}^2,2\rho/\kappa\rbrace,\qquad L_g=\max\lbrace 2\eta,\chi,1/\kappa\rbrace.
\]
Since both costs contain $\eta u^2$ and the remaining terms are convex in $(z,r)$, $h:=\mathcal{J}\circ \mathcal{G}$ is $2\eta$-strongly convex on $\Htwo[\mathbb{R}]$.

To compute the gradients, we write $\Gamma_t^{D^\alpha}=2\eta U_t+H_t^{n,\alpha}$, where $D^\alpha$ is defined in \eqref{eq:def_grad_proc} and
\[
    H_t^{n,\alpha}:=
    \begin{cases}
        \int_t^T\left(I_s-\lambda_{\mathrm{risk}}\sigma_s^2Q_s+2\rho e^{-\rho(s-t)}R_s\right)\,\ud s-\chi Q_T+e^{-\rho(T-t)}R_T & \text{if } t<T,\\
        0 & \text{if } t=T.
    \end{cases}
\]
Hence, by \eqref{eq:grad_F}, it follows that
\begin{equation}
    \label{eq:liq-gradient-adapted}
    \nabla F_n^{\mathrm{sto}}(\alpha)_t=\left(2\eta U_t+\mathbb{E}\left[H_t^{n,\alpha} \big\vert \mathcal{F}_t\right]\right)(\Phi_t^n)^\top.
\end{equation}
For deterministic and static controls, substituting $X=D^\alpha$ into the corresponding adjoint formulas gives the gradients in terms of ordinary expectations.

For all three control spaces, we have $\prox_{\gamma c_n}(a)=a/(1+2\gamma\rho_{c,n})$. In the static case, the factor $T+1$ in $P_n^{\mathrm{sta}}(a)=(T+1)\rho_{c,n}\Vert a\Vert_\Frob^2$ cancels with the same factor in the squared distance. Thus, \eqref{eq:relaxed-pure-step}--\eqref{eq:relaxed-step} reduce to
\[
    \alpha_n^{(i+1)}=(1-\lambda_n^{(i)})\alpha_n^{(i)}+\frac{\lambda_n^{(i)}}{1+2\gamma_n^{(i)}\rho_{c,n}}\left(\alpha_n^{(i)}-\gamma_n^{(i)}\nabla F_n^\diamond(\alpha_n^{(i)})\right).
\]

\subsubsection{Signature features and numerical results}

We now augment the observed market drivers by time and set
\[
    \zeta_t:=(\varphi_t^{\mathrm{spr}},\varphi_t^{\mathrm{dep}},\varphi_t^{\mathrm{imb}},I_t,\varphi_t^{\mathrm{vol}}),\qquad \overline{\zeta}_t:=(t,\zeta_t)\in\mathbb{R}^6.
\]
For continuous semimartingale drivers, let $\overline{\boldsymbol{\zeta}}$ denote the Stratonovich lift of $\overline{\zeta}$. We use the truncated signature
\[
    \Phi_t^n:=\operatorname{Sig}^{\leq n}\left(\overline{\boldsymbol{\zeta}}_{[0,t]}\right)\in\bigoplus_{k=0}^n(\mathbb{R}^6)^{\otimes k}\cong\mathbb{R}^{m_n},\qquad m_n:=\sum_{k=0}^n6^k.
\]
A static control $a$ can generate a time- and path-dependent trading rate $U_t=a\Phi_t^n$. Since the level-zero coordinate is identically one, stochastic controls can represent every $U\in\Htwo[\mathbb{R}]$ at any level. For fixed $\rho_{c,n}$, additional coordinates can still reduce the penalty for a prescribed rate $v$, as
\[
    \min_{a\in H_n:\,a\Phi_t^n=v}c_n(a)=\rho_{c,n}\frac{v^2}{\Vert\Phi_t^n\Vert^2}.
\]
For a common objective and features satisfying all three bounds in Table~\ref{tab:ex:flat_ass}, we have
\[
    \mathcal{A}_n^{\mathrm{sta}}\subseteq\mathcal{A}_n^{\mathrm{det}}\subseteq\mathcal{A}_n^{\mathrm{sto}}\qquad\Longrightarrow\qquad V_n^{\mathrm{sto}}\leq V_n^{\mathrm{det}}\leq V_n^{\mathrm{sta}}.
\]
For static controls, orthonormalizing the nested signature spans with respect to $\mu$ preserves the representable trading rates. With quadratic regularization in these coordinates, the finite-iteration bounds of Corollary~\ref{cor:fb-orthonormal} and Theorem~\ref{thm:fb-two-sided} apply with
\[
    p=2\eta,\qquad \varepsilon_n=\rho_{c,n},\qquad M=\max\lbrace L_f,L_g\rbrace\left(1+(T+1)\Vert K\Vert_{L^2}^2\right).
\]
For $\gamma_n=(T+1)/M$ and $\lambda_n^{(i)}=\theta\in(0,1]$, the geometric factor $q=1-2\theta\eta/M$ is independent of $m_n$. This bound does not apply directly to the raw signature coordinates used below.

We choose $T=q_0=\kappa=1$, $\eta=0.15$, $\rho=2$, $\lambda_{\mathrm{risk}}=0.2$, $\chi=3$ and $\rho_{c,n}=10^{-5}$. Spread, depth and the volatility driver follow Jacobi-type processes in $[0,1]$. Imbalance and $I$ follow clipped Ornstein--Uhlenbeck processes in $[-1,1]$ and $[-0.5,0.5]$, respectively. We set $\sigma_t:=0.25+0.5\varphi_t^{\mathrm{vol}}\in[0.25,0.75]$ and rescale the drivers to comparable magnitudes before computing the level-two signature, with $m_2=43$.

We use $5\,000$ training paths, $5\,000$ independent test paths and a uniform grid with $N=200$ steps. For each control space, we perform $100$ FB iterations with $\lambda_n^{(i)}=0.8$. To bound the Lipschitz constants for deterministic and static controls, we use \eqref{eq:volterra_synthesis_bound} with
\[
    \Vert K\Vert_{L^2}^2=T+\frac{\kappa^2(1-e^{-2\rho T})}{2\rho}\approx 1.2454,\qquad L_f=4,\qquad L_g=3.
\]
Since raw signatures need not be essentially bounded, we choose the stochastic step size using the empirical maximum $\widehat{C}_{\Phi^n}^{\mathrm{sto}}:=\max_{m,j}\Vert\Phi_{t_j}^{n,(m)}\Vert$ over the training paths and grid points. This does not guarantee the continuous-time bound in Table~\ref{tab:ex:flat_ass}.

We estimate the conditional expectation in \eqref{eq:liq-gradient-adapted} by quadratic ridge regression with parameter $10^{-6}$, using selected current signature coordinates, inventory and transient impact as regressors. For deterministic and static controls, we use sample averages. The bounds for exact gradients do not account for regression, sampling or time discretization errors.

As a common reference, we compute an approximate dynamic programming (ADP) solution by backward regression of quadratic value function coefficients on $15\,000$ paths. Equivalence with the penalized stochastic problem requires the reduced penalty $\rho_{c,n}v^2/\Vert\Phi_t^n\Vert^2$ and the same information, state costs, terminal convention and discretization.

\begin{figure}[ht]
	\centering
	\begin{minipage}[t]{0.48\textwidth}
		\centering
		\includegraphics[height=6.0cm,clip]{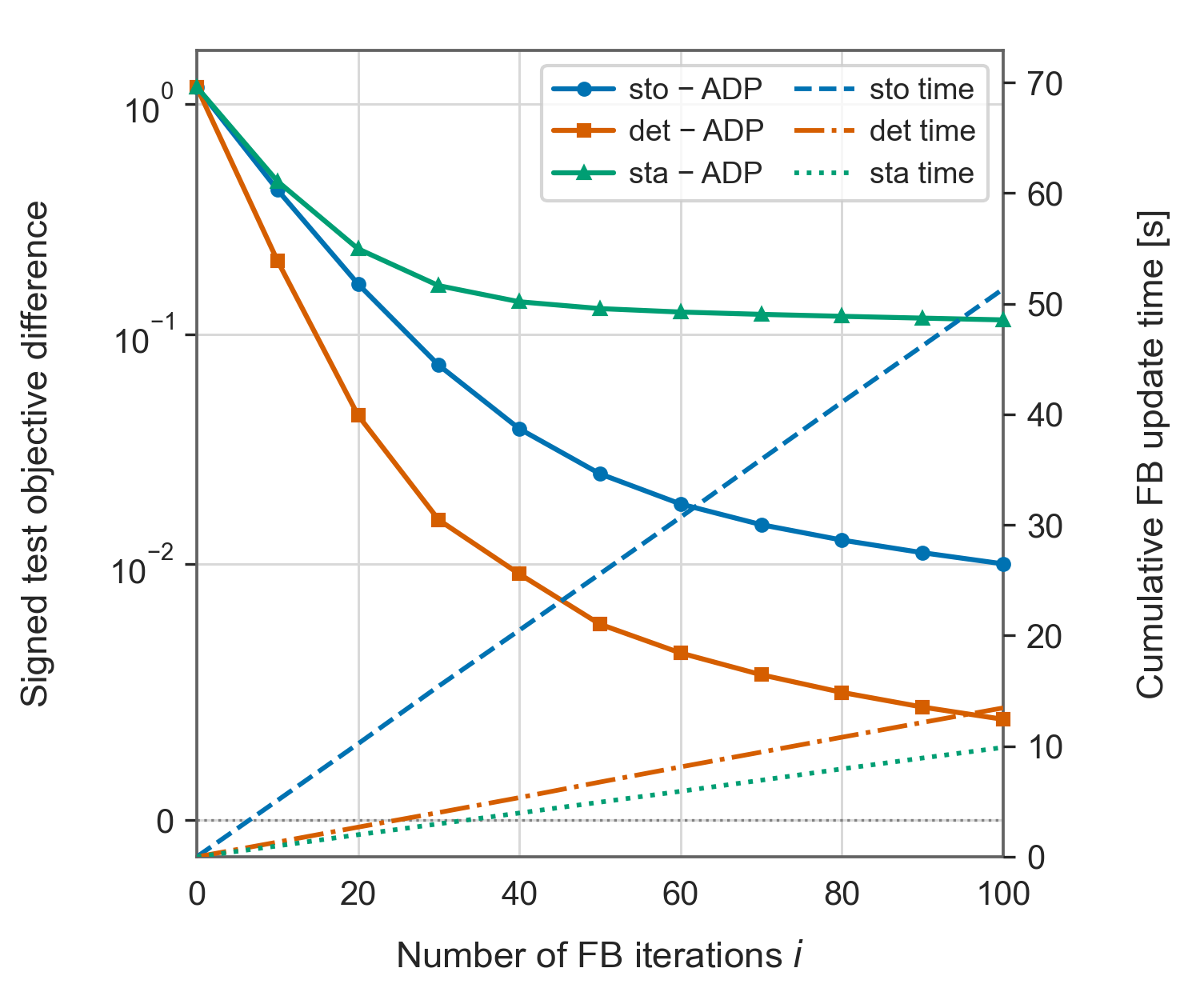}

		\vspace{-0.2cm}

		{\footnotesize {\bf (a)} Convergence rate and running time}
	\end{minipage}
	\hfill
	\begin{minipage}[t]{0.48\textwidth}
		\centering
		\includegraphics[height=6.0cm,clip]{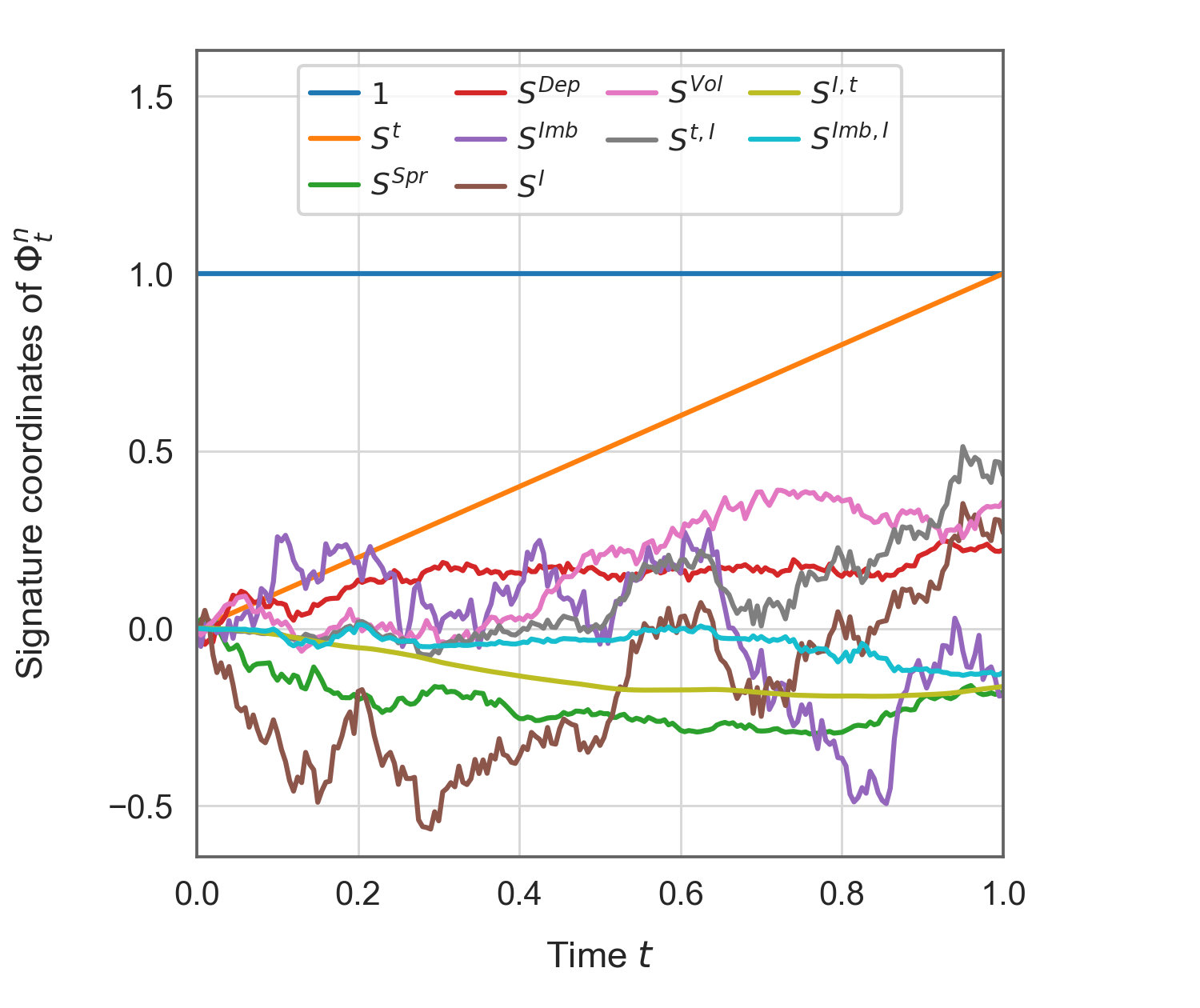}

		\vspace{-0.2cm}

		{\footnotesize {\bf (b)} Selected signature features $\Phi^n$}
	\end{minipage}

	\vspace{0.2cm}

	\begin{minipage}[t]{0.48\textwidth}
		\centering
		\includegraphics[height=6.0cm,clip]{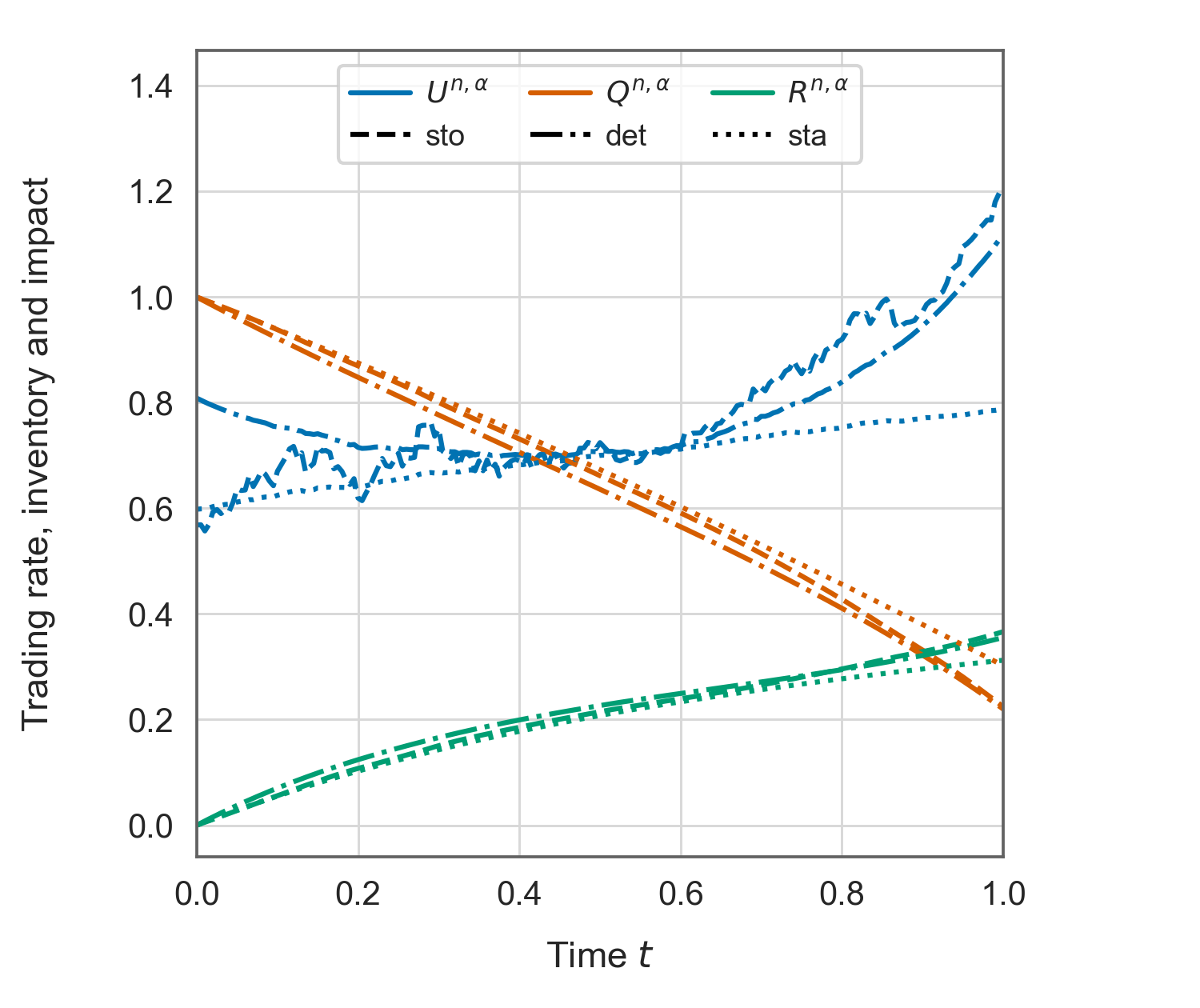}

		\vspace{-0.2cm}

		{\footnotesize {\bf (c)} Trading rate $U^{n,\alpha}$, inventory $Q^{n,\alpha}$ and transient impact $R^{n,\alpha}$}
	\end{minipage}
	\hfill
	\begin{minipage}[t]{0.48\textwidth}
		\centering
		\includegraphics[height=6.0cm,clip]{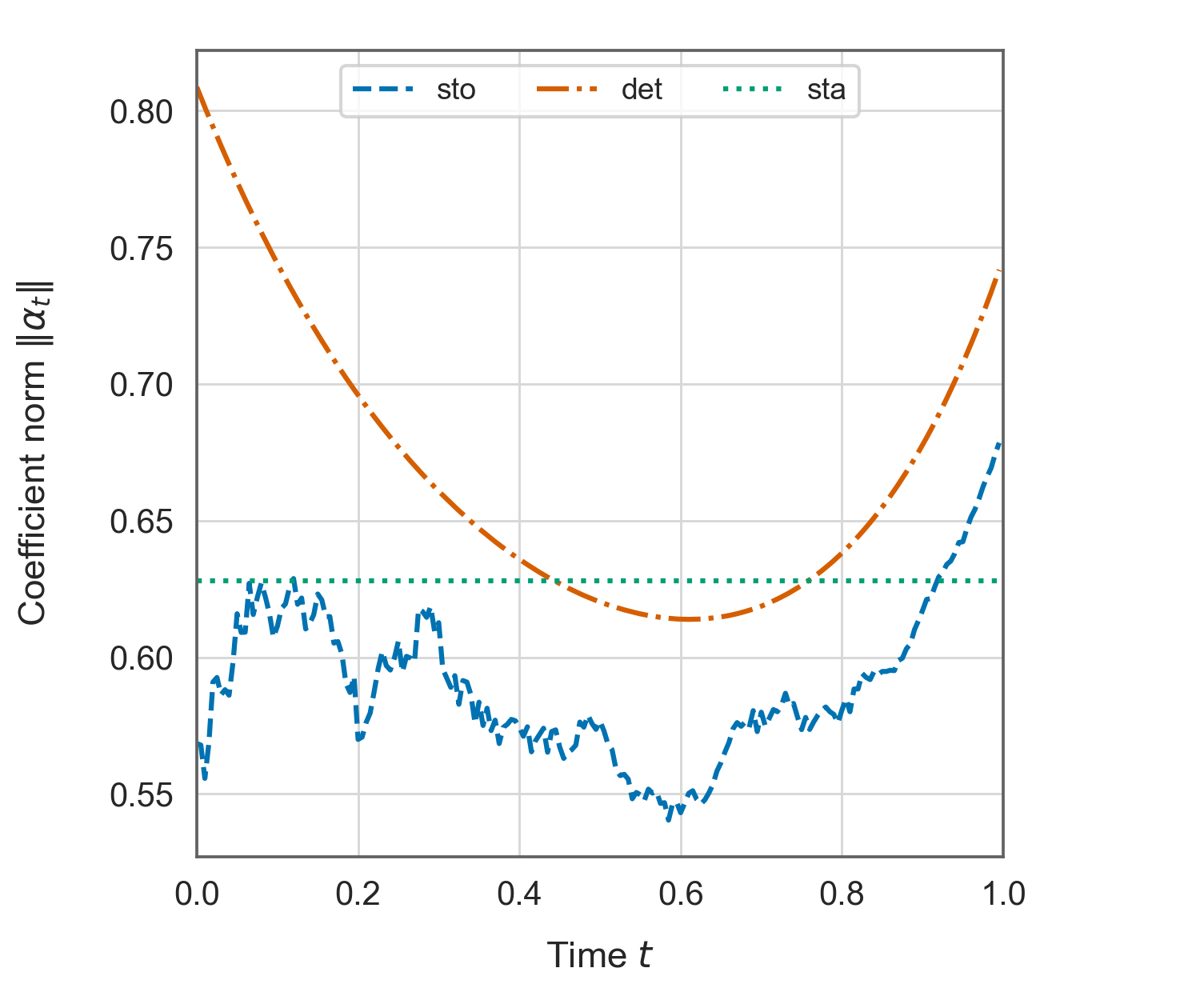}

		\vspace{-0.2cm}

		{\footnotesize {\bf (d)} Coefficient norms}
	\end{minipage}

    \vspace{0.2cm}

	\caption{Volterra-extended optimal liquidation problem with time-extended signature features. Panel~(a) compares stochastic, deterministic and static forward-backward splitting through their signed test-objective differences relative to the common ADP reference and their cumulative update times. Panel~(b) shows selected signature coordinates, while panels~(c) and (d) illustrate the controlled states and coefficient norms along one test path.}
	\label{fig:pr_imp_signature}
\end{figure}

After $100$ iterations, the deterministic and stochastic test objectives are both within about $0.01$ of the ADP reference, while the static objective exceeds it by about $0.12$ (see Figure~\ref{fig:pr_imp_signature}(a)). The deterministic updates take about $10$~s in total, compared with $330$~s for stochastic and $6$~s for static controls. The ordering of the optimal values need not hold for these test objectives. A negative difference could reflect approximation or sampling error.

\section*{Statements and declarations}

\bmhead{Funding}
A.~Kratsios acknowledges financial support from the Natural Sciences and Engineering Research
Council of Canada (NSERC) through Discovery Grants No. RGPIN-2023-04482 and No. DGECR-2023-00230. A.~Kratsios acknowledges support from the project PRIN 2022 "Qnt4Green - Quantitative Approaches for Green Bond Market: Risk Assessment, Agency Problems and Policy Incentives" (code 2022 JRY7EF, CUP E53D23006330006), funded by the European Union - NextGenerationEU (Mission 4, Component 2) through the Italian Ministry of University and Research (MUR). P.~Schmocker is supported by the FinsureTech Hub of ETH Zurich.

\bmhead{Competing interests}
The authors have no relevant financial or non-financial interests to disclose.

\bmhead{Author contributions}
All authors contributed to the conception, analysis and writing of the
manuscript.

\bmhead{Data and code availability}
The examples use simulated data. The authors list \href{https://github.com/psc25/PathFeatControl}{https://github.com/psc25/PathFeatControl} as the code repository for the experiments in Section \ref{sec:examples}.

\bmhead{Use of generative AI}
During the preparation of this work the authors used ChatGPT Pro to optimize some numerical routines. After using this tool/service, the authors reviewed and edited the content as needed and take full responsibility for the content of the published article.

\bmhead{Acknowledgements}
The authors thank \href{https://www.linkedin.com/in/radu-alexe-28054121a/?isSelfProfile=false}{Radu Alexe} and \href{https://www.statistics.utoronto.ca/people/directories/all-faculty/xiaofei-shi}{Xiaofei Shi} for very helpful discussions in the early phases of this project, and are particularly grateful to Radu Alexe for pointing out a subtlety in the definition of the space of policies.

\begin{appendices}

\section{Signature features}\label{sect: sig features}
In this section we will briefly discuss the situation when the universal feature sequence $(\Phi^n)_{n \in \N}$ is constructed by the (time-augmented) signature paths introduced by Terry Lyons \cite{Lyons1998}. We refer readers to the monograph \cite{BayerDosReisHorvathOberhauser2026} for a general and comprehensive introduction to signature theory and its applications in finance and data sciences. The most relevant literature for this section are \cite{FrizVictoir2010,ChevyrevLyons2016,BankBayerHagerRiedelNauen2025,ChevyrevFerrucciLeeLyonsOberhauserTapia2026}.

We consider an $\R^D$-valued continuous geometric $p$-rough path $\mathbf x_t = (x_t, x^{(2)}_t, \ldots, x^{([p])}_t), t \in [0,T]$ for some $p \ge 1$ in the sense of \cite[Definition 9.15]{FrizVictoir2010} (the parameter $p$ means that this path has finite $p$-variation), which takes values in the space $ \R^D \oplus (\R^D)^{\otimes 2} \oplus \ldots \oplus (\R^D)^{\otimes [p]}$. For each $t \in [0,T]$ the space of continuous geometric $p$-rough paths on $[0,t]$ will be denoted by $\cC^{p}_t(\R^D)$ and, for simplicity, here we require all geometric $p$-rough paths to start from zero. By \cite[Section 9.4]{FrizVictoir2010}, every $\mathbf x = (x, x^{(2)}, \ldots, x^{([p])}) \in \cC^p_T(\R^D)$ admits a time-augmented version $\bar{\mathbf x} = (\bar x, \bar{x}^{(2)}, \ldots, \bar{x}^{([p])}) \in \cC^p_T(\R^{1+D})$ with $\bar x_t = (t, x_t)$ for $t \in [0,T]$. Then, by the Lyons extension theorem (see e.g. \cite[Theorem 9.5]{FrizVictoir2010}) the extended path $\bar{\mathbf x}$ admits a unique lift $S(\bar{\mathbf x})$ which takes values in the character group $G(\R^{1+D}) \subset \TT((\R^{1+D})) := \prod_{k=0}^\infty (\R^{1+D})^{\otimes k}$ containing all group-like elements (see \cite[Section~3]{ChevyrevLyons2016}). We call this $G(\R^{1+D})$-valued path $\bar S(\mathbf x)  :=  S(\bar{\mathbf x})$ the \textit{time-augmented signature path} of $\mathbf x$. 

Thanks to the graded algebraic structure of $\TT((\R^{1+D}))$, we can write $\bar S(\mathbf x) = \sum_{k=0}^\infty \bar S(\mathbf x)^k$ with $\bar S(\mathbf x)^k_t \in (\R^{1+D})^{\otimes k}$ for all $k \in \N_0$ and $t \in [0,T]$. For the canonical basis $e_0, \ldots,e_D$ for $\R^{1+D}$, we can further express $\bar S(\mathbf x)^k$ as $\bar S(\mathbf x)^k = \sum_{i_1, \ldots,i_k = 0,\ldots,D} \bar S(\mathbf x)^{i_1\ldots i_k} e_{i_1} \otimes \ldots \otimes e_{i_k}$. For instance, if $\bx = x$ is an $\R^D$-valued continuous path with bounded variation (i.e., $p=1$), then $\bar S(\mathbf x)^{i_1\ldots i_k}_t = \int_{0 < t_1 < \ldots < t_k < t} \ud \bar x^{i_1}_{t_1} \ldots \ud \bar x^{i_k}_{t_k}$ with $\bar x^{0}_t = t$ and $\bar x^i_t = x^i_t$ for $i=1,\ldots,D$; and if $M$ is the sample path of a continuous $\R^D$-valued semimartingale, then we can choose any $p \in (2,3)$ and set $\mathbf M$ to be the Stratonovich lift over $M$ such that $\bar S(\mathbf M)^{i_1\ldots i_k}_t = \int_{0 < t_1 < \ldots < t_k < t} \circ\ud \bar M^{i_1}_{t_1} \ldots \circ\ud \bar M^{i_k}_{t_k}$ with $\bar M^{0}_t = t$ and $\bar M^i_t = M^i_t$ for $i=1,\ldots,D$, where ``$\circ \ud$'' denotes the Stratonovich integral. For the numerical computation of (time-augmented) signature feature $\bar S(\cdot)$, we refer readers to e.g.~\cite{ReizensteinGraham2020,KidgerLyons2021,SalviCassFosterLyonsYang2021,KiralyOberhauser2019} for various approaches.

For every $\ell \in T(\R^{1+D}) = \oplus_{k=0}^\infty (\R^{1+D})^{\otimes k}$, we write $\ell = \sum_{k=0}^m \sum_{i_1, \ldots,i_k = 0,\ldots,D} \ell_{i_1 \ldots i_k} e_{i_1} \otimes \ldots \otimes e_{i_k}$ and define the dual pairing between $\ell$ and $\bar S(\mathbf x)$ by
$$
\langle \ell, \bar S(\mathbf x) \rangle = \sum_{k=0}^m \sum_{i_1, \ldots,i_k = 0,\ldots,D} \ell_{i_1 \ldots i_k} \bar S(\mathbf x)^{i_1\ldots i_k}
$$
which is an $\R$-valued path consisting of a linear combination of coordinates of the time-augmented signature path of $\mathbf x$. 

For any integer $j \ge 1$, let $\so(j)$ denote the Lie algebra of the orthogonal matrix group $O(j)$ of order $j$, namely $\so(j)$ is the space of all anti-symmetric real $j \times j$-matrices. Given a linear operator 
$\cM \in \cL(\R^{1+D}, \so(j))$, we define
\begin{equation}\label{eq: orthogonal development}
	\widetilde \cM(\bar S(\bx))  :=  \sum_{k=0}^\infty \cM^{\otimes k} (\bar S(\bx)^k) = \sum_{k=0}^\infty \sum_{i_1, \ldots,i_k = 0,\ldots,D} \bar S(\mathbf x)^{i_1\ldots i_k} \cM(e_{i_1}) \ldots \cM(e_{i_k}),  
\end{equation}
which is an $O(j)$-valued path, and is usually called the \textit{orthogonal/unitary development} of the time-augmented signature path $\bar S(\bx)$. The readers may consult \cite{ChevyrevLyons2016} or \cite{LiLyuNiTao2024} for more details on this notion.

Following the approach used in \cite{BankBayerHagerRiedelNauen2025}, we define $\Lambda^p_T(\R^D)  :=  \cup_{t \in [0,T]} \cC^p_t(\R^D)$ to be the space of stopped continuous geometric $p$-rough paths. In view of \cite[Section 3.3]{BankBayerHagerRiedelNauen2025}, there exists a metric $\rho$ on $\Lambda^p_T(\R^D)$ which makes it a Polish space. From now on we will equip the stopped rough path space $\Lambda^p_T(\R^D)$ with the Borel $\sigma$-algebra induced by this metric $\rho$. Then, we define
\begin{equation}\label{eq: matrix coefficients set}
	\mathfrak{M} = \{ \bx|_{[0,t]}\in \Lambda^p_T(\R^D) \mapsto \langle u,  \widetilde \cM(\bar S(\bx)_t) v \rangle: \cM \in \cL(\R^{1+D}, \so(j)), \, u,v \in \R^j, \, j \ge 1  \}
\end{equation}
to be the space of matrix coefficients induced by all possible orthogonal developments. Then, using the algebraic and separation properties of \cite[Section 4]{ChevyrevLyons2016} and \cite[Section 5]{LiLyuNiTao2024}, we can follow the same arguments for proving \cite[Proposition 3.3]{BankBayerHagerRiedelNauen2025} to show the following useful lemma:

\begin{lemma}\label{lem: universality of developments}
	The set $\mathfrak{M}$ defined as in \eqref{eq: matrix coefficients set} is an algebra of continuous bounded functions on $\Lambda^p_T(\R^D)$ that separates points and contains constant functions.
\end{lemma}

Now we fix a random $\R^D$-valued continuous geometric $p$-rough path $\M = (M, \bbM^{(2)}, \ldots, \bbM^{([p])})$ (for some $p \ge 1$) defined on a filtered probability space $(\Omega, \mathcal{F},\mathbb{F}, \mathbb{P})$ and a time interval $[0,T]$, where the filtration $\mathbb{F}$ is generated by $\M$ and then modified such that it satisfies the usual conditions. Recall that $\mu = \PP \otimes (\lambda + \delta_T)$. Let $\phi: [0,T] \times \Omega \to \Lambda^p_T(\R^D)$ be the natural mapping such that $\phi(t, \omega)  :=  \M(\omega)|_{[0,t]}$. By \cite[Proposition 4.3]{BankBayerHagerRiedelNauen2025}, every $\R$-valued $\mathbb F$-progressively measurable process $X$ satisfies $X_t(\omega) = \tilde X(\phi(\omega,t))$ for a Borel measurable function $\tilde X$ on $\Lambda_T^p(\R^D)$\footnote{For the raw filtration generated by $\M$ this holds everywhere; for its usual augmentation, modify $X$ on a $\mu$-null set.}. Accordingly, for $X \in \Htwo[\mathbb{R}]$, we see that the corresponding function $\tilde X$ belongs to $L^2(\Lambda^p_T(\R^D), \phi_\sharp\mu; \R)$. As in Section~\ref{subsect:signature}, we set
$\Phi^n  :=  \sum_{k=0}^n \bar S(\M)^k$ which is an $\R^{m_n}$-valued progressively measurable process with $m_n = \sum_{k=0}^n (1+D)^{k}$ and call the sequence $(\Phi^n)_{n=1}^\infty$ the \textit{signature feature} of $\M$. Below we will follow the arguments from \cite[Section 2]{ChevyrevFerrucciLeeLyonsOberhauserTapia2026} to prove that $(\Phi^n)_{n \in \N}$ is a universal feature sequence as in Definition~\ref{def: universal feature}.

\begin{proposition}\label{prop: BAP for sig feature}
	Suppose that $\M$ is a random $\R^D$-valued continuous geometric $p$-rough path satisfying Assumption \ref{ass: infinite ROC}. Then, there exists a sequence
	$(\tilde p_m)_{m \in \N} \subset \TT(\R^{1+D})$ such that the sequence of functions $\bx|_{[0,t]} \mapsto \langle \tilde p_m, \bar S(\bx)_t\rangle,m \in \N$ forms an orthonormal basis of $L^2(\Lambda^p_T(\R^D), \mathcal{B}, \phi_\sharp\mu; \R)$. Consequently, the signature feature $(\Phi^n)_{n \in \N}$ is a universal feature sequence.
\end{proposition}

\begin{proof}
	For each pair $(\ell, \xi) \in \TT(\R^{1+D}) \times \TT(\R^{1+D})$, we define the following bilinear form:
	\begin{align*}
		(\ell, \xi)_{\M} & :=  \int_{\bx|_{[0,t]} \in \Lambda^p_T} \langle \ell, \bar S(\bx)_t  \rangle  \langle \xi, \bar S(\bx)_t  \rangle \phi_\sharp\mu(\ud \bx) \\
		&= \int_0^T \EE\bigg[  \langle \ell, \bar S(\M)_t  \rangle  \langle \xi, \bar S(\M)_t  \rangle         \bigg] \ud t + \EE\bigg[  \langle \ell, \bar S(\M)_T  \rangle  \langle \xi, \bar S(\M)_T  \rangle         \bigg].
	\end{align*}
	For simplicity, here we may assume that this bilinear form is positive definite, otherwise we can turn to the quotient space $\TT(\R^{1+D})/N$ for the kernel space $N$ containing all vectors $\xi$ with $(\xi, \xi)_{\M} = 0$. Then, as in \cite[Section 2]{ChevyrevFerrucciLeeLyonsOberhauserTapia2026}, we can perform a suitable Gram--Schmidt type algorithm to obtain a sequence of vectors $(\tilde p_m)_{m \in \N} \subset \TT(\R^{1+D})$, which is an orthonormal system with respect to the inner product $(\cdot, \cdot)_\M$ such that for any $\ell \in \TT(\R^{1+D})$, one can find an integer $n(\ell) \in \N$ such that $\ell = \sum_{m=1}^{n(\ell)} (\ell, \tilde p_m)_{\M} \tilde p_m$. 
	These vectors $(\tilde p_m)_{m \in \N}$ are called block-orthogonal shuffle polynomials in \cite{ChevyrevFerrucciLeeLyonsOberhauserTapia2026}.
	
	Clearly, to show that the sequence of functions $\bx|_{[0,t]} \mapsto \langle \tilde p_m, \bar S(\bx)_t\rangle,m \in \N$ forms an orthonormal basis of $L^2(\Lambda^p_T(\R^D), \phi_\sharp\mu; \R)$, it remains to prove that the set $\cL_\sig := \{\bx|_{[0,t]} \mapsto \langle \ell, \bar S(\bx)_t\rangle:\ell \in \TT(\R^{1+D}) \}$ is dense in $L^2(\Lambda^p_T(\R^D), \phi_\sharp\mu; \R)$. Towards this aim, we note that by Lemma \ref{lem: universality of developments} and \cite[Lemma 2.6]{ChevyrevFerrucciLeeLyonsOberhauserTapia2026} the set $\mathfrak M$ defined as in \eqref{eq: matrix coefficients set} is dense in $L^2(\Lambda^p_T(\R^D), \phi_\sharp\mu; \R)$, which in turn implies that our task is further reduced to showing that every function in $\mathfrak M$ can be approximated by a sequence of elements from the set $\cL_\sig$ in $L^2(\Lambda^p_T(\R^D), \phi_\sharp\mu; \R)$. Now we take a function $f$ from $\mathfrak M$ of the form $f(\bx|_{[0,t]})= \langle u,  \widetilde \cM(\bar S(\bx)_t) v \rangle$ with some $\cM \in \cL(\R^{1+D}, \so(j))$ and vectors $u,v \in \R^j$ for some $j \ge 1$. In view of \eqref{eq: orthogonal development} we have for all $t \in [0,T]$ that $\widetilde \cM(\bar S(\bx)_t) = \sum_{k=0}^\infty \cM^{\otimes k} (\bar S(\bx)^k_t)$. Since for every $n \ge 1$ the truncated matrix coefficient series $f_n(\bx|_{[0,t]})  :=  \langle u, \sum_{k=0}^n \cM^{\otimes k} (\bar S(\bx)^k_t)v\rangle$ belongs to the set $\cL_\sig$, it suffices to prove that 
	\begin{equation}\label{eq: limit behaviour}
		\lim_{n \to \infty} \sum_{k=n}^\infty \|\cM\|^k \bigg(\bigg(\int_0^T \EE[  \|\bar S(\M)^k_t\|^2 ] \ud t\bigg)^{\frac{1}{2}} + \EE[ \|\bar S(\M)^k_T\|^2]^{\frac{1}{2}}\bigg) = 0,
	\end{equation}
	where $\|\cM\|$ denotes the operator norm of $\cM$ and $\|\bar S(\M)^k_t\| = \|\bar S(\M)^k_t\|_{\pi_k}$ denotes the projective tensor norm of $\bar S(\M)^k_t \in (\R^{1+D})^{\otimes k}$. By Assumption \ref{ass: infinite ROC}, the series in \eqref{eq: limit behaviour} satisfies
    \begin{align*}
       & \sum_{k=n}^\infty \|\cM\|^k \bigg(\bigg(\int_0^T \EE[  \|\bar S(\M)^k_t\|^2 ] \ud t\bigg)^{\frac{1}{2}} + \EE[ \|\bar S(\M)^k_T\|^2]^{\frac{1}{2}}\bigg) \\
       &\le  (\sqrt{T}+1) \sum_{k=n}^\infty  \sup_{t \in [0,T]} \EE[  \|\bar S(\M)^k_t\|^2 ]^{\frac{1}{2}}\|\cM\|^k
    \end{align*}
    which tends to $0$ as $n \to \infty$ as the tail of a convergent series. Hence the sequence of functions $\bx|_{[0,t]} \mapsto \langle \tilde p_m, \bar S(\bx)_t\rangle,m \in \N$ forms an orthonormal basis of $L^2(\Lambda^p_T(\R^D), \phi_\sharp\mu; \R)$, and then by the relation $X = \tilde X \circ \phi$ the processes $\langle \tilde p_m, \bar S(\M)\rangle$ form an orthonormal basis of $\Htwo[\R]$. Since each $\tilde p_m \in \T(\R^{1+D})$ has finite degree, one has $\langle \tilde p_m, \bar S(\M)\rangle = \langle a_m, \Phi^{n}\rangle$ for some $n = n(m)$ and $a_m \in \R^{m_n}$; this gives condition \ref{E3}. Condition~\ref{E1} holds by the construction of $(\Phi^n)_{n \in \N}$. Condition \ref{E2} follows from Assumption~\ref{ass: infinite ROC}, since $\sup_{t \in [0,T]}\EE[\|\Phi^n_t\|^2]^{\frac{1}{2}} \le \sum_{k=0}^n \sup_{t \in [0,T]} \EE[\|\bar S(\M)^k_t\|^2]^{\frac{1}{2}}$.
\end{proof}

\begin{remark}[Robust signature feature]\label{rem: robust sig}
	In the seminal paper \cite{ChevyrevOberhauser2022} the authors introduced a so-called tensor normalization mapping $\Lambda: \TT((\R^{1+D})) \to \TT((\R^{1+D}))$ such that the robust (time-augmented) signature $\bar S^\uR(\bx)  :=  \Lambda \circ \bar S(\bx)$ satisfies $\|\bar S^{\uR}(\bx)^n_t\| \le 1$ for all $n \in \N$ and $t \in [0,T]$ whilst maintaining all essential analytical and algebraic properties of the usual (time-augmented) signature. In particular, following the proof of Proposition \ref{prop: BAP for sig feature} (see also \cite{ChevyrevOberhauser2022} or \cite{ChevyrevFerrucciLeeLyonsOberhauserTapia2026}), the \textit{robust signature feature} $(\widetilde{\Phi}^n)_{n \in \N}$ with $\widetilde{\Phi}^n  := \sum_{k=0}^n \bar S^{\uR}(\M)^k$ (for any given random continuous geometric $p$-rough path $\M$) is bounded and still satisfies the approximation properties. However, note that the normalization $\Lambda$, which is based on the full information of the underlying (time-augmented) signatures, introduces an additional numerical approximation and consequently there may be both a signature truncation error and a normalization error, see \cite[Section 7]{ChevyrevOberhauser2022} for a practical implementation of the robust signature feature $\bar S^\uR$.
\end{remark}

\section{Proofs of the expressivity and energy approximation results}
\label{s:Proofs__ss:Structural}

\subsection{Proof of Theorem~\ref{thrm:GammaLimit}}
\label{s:Proofs__ss:Structural__sss:thrm:GammaLimit}

We use the sequential definition of Mosco convergence (see \cite{Mosco1969,Attouch1984}). A sequence of functionals $J^{(n)}: H \rightarrow (-\infty,\infty]$ on a Hilbert space $H$ converges in this sense to $J: H \rightarrow (-\infty,\infty]$ if (i) $J(x)\leq\liminf_{n\rightarrow\infty}J^{(n)}(x_n)$ whenever $x_n\rightharpoonup x$, and (ii) every $x\in H$ admits a recovery sequence $x_n\rightarrow x$ such that $J(x)\geq\limsup_{n\rightarrow\infty}J^{(n)}(x_n)$. In particular, Mosco convergence implies both strong and sequential weak $\Gamma$-convergence. Together with equi-coercivity, it yields convergence of optimal values and relative weak compactness of asymptotically minimizing sequences.

\begin{proof}[Proof of Theorem~\ref{thrm:GammaLimit}.]
	By Assumption~\ref{ass:agent_energy}, the functional $\mathcal{J}$ is finite and convex. Continuity of $f$ and $g$ and their quadratic growth imply norm-continuity of $\mathcal{J}$ on $\Htwo$ by Vitali's theorem, since $X_k \rightarrow X$ in $\Htwo$ implies $\Vert X_k \Vert^2 \rightarrow \Vert X \Vert^2$ in $L^1(\mu)$. Consequently, $\mathcal{J}$ is weakly lower semicontinuous.

	By Assumption~\ref{ass:assumption__GoodFeatureProcesses}, $\mathfrak{X}$ is the closure of an increasing union of vector subspaces of $\Htwo$. Hence, $\mathfrak{X}$ is a closed vector subspace and, in particular, weakly closed.

	First, we establish Mosco convergence. Let $X^{(n)} \rightharpoonup X$ in $\Htwo$. If $\liminf_{n \rightarrow \infty}\mathcal{J}^{(n)}(X^{(n)}) < \infty$, then along a subsequence realizing this lower limit, $X^{(n)} \in \mathfrak{X}^{(n)} \subseteq \mathfrak{X}$. Since $\mathfrak{X}$ is weakly closed, $X \in \mathfrak{X}$, and weak lower semicontinuity yields
	\begin{equation*}
		(\mathcal{J}+\iota_{\mathfrak{X}})(X) \leq \liminf_{n \rightarrow \infty}\mathcal{J}^{(n)}(X^{(n)}).
	\end{equation*}
    For the recovery condition, fix $X \in \mathfrak{X}$. By Assumption~\ref{ass:assumption__GoodFeatureProcesses}, the spaces $\mathfrak{X}^{(n)}$ are nested with dense union in $\mathfrak{X}$. Thus, we have
	\begin{equation*}
		d_n := \inf_{\widetilde{X} \in \mathfrak{X}^{(n)}}\Vert \widetilde{X}-X\Vert_{\Htwo} \quad \overset{n \rightarrow \infty}{\longrightarrow} \quad 0.
	\end{equation*}
	Choosing $X^{(n)} \in \mathfrak{X}^{(n)}$ with
	\begin{equation*}
		\Vert X^{(n)}-X\Vert_{\Htwo} \leq d_n+n^{-1}
	\end{equation*}
	gives $X^{(n)} \rightarrow X$ strongly and
	\begin{equation*}
		\mathcal{J}^{(n)}(X^{(n)}) = \mathcal{J}(X^{(n)}) \quad \overset{n \rightarrow \infty}{\longrightarrow} \quad \mathcal{J}(X).
	\end{equation*}
	For $X \notin \mathfrak{X}$, the recovery condition is automatic. Hence, $\mathcal{J}^{(n)}$ Mosco-converges to $\mathcal{J}+\iota_{\mathfrak{X}}$ on $\Htwo$, whose restriction to $\mathfrak X$ is exactly $\mathcal J$.

	By~\eqref{eq:J_coerc}, the family $\{\mathcal{J}^{(n)}\}_n$ is  equi-coercive. Moreover, coercivity, weak lower semicontinuity of $\mathcal{J}$ and weak closedness of $\mathfrak{X}$ ensure that $\mathcal{J}$ attains its minimum on $\mathfrak{X}$. Set
	\begin{equation*}
		V := \min_{X \in \mathfrak{X}}\mathcal{J}(X), \qquad V_n := \inf_{X \in \mathfrak{X}^{(n)}}\mathcal{J}(X) = \inf_{X \in \Htwo} \mathcal{J}^{(n)}(X).
	\end{equation*}
	For any minimizer $X^\star \in \mathfrak{X}$, the recovery condition provides $X^{(\star,n)} \in \mathfrak{X}^{(n)}$ with $X^{(\star,n)} \rightarrow X^\star$ strongly and
	\begin{equation*}
		V \leq V_n \leq \mathcal{J}(X^{(\star,n)}) \quad \overset{n \rightarrow \infty}{\longrightarrow} \quad V,
	\end{equation*}
	which proves~\ref{thrm:GammaLimit1}. Moreover, we have
	\begin{equation*}
		0 \leq \mathcal{J}(X^{(\star,n)})-V_n \leq \mathcal{J}(X^{(\star,n)})-V \quad \overset{n \rightarrow \infty}{\longrightarrow} \quad 0,
	\end{equation*}
	which shows~\ref{thrm:GammaLimit2}. Since $X^{(\star,n)} \in \operatorname{ran}(\Xi_n)$, we may choose $\alpha^{(\star,n)} \in \mathcal{A}_n$ with $\Xi_n(\alpha^{(\star,n)})=X^{(\star,n)}$. The strong convergence $X^{(\star,n)} \rightarrow X^\star$ in $\Htwo$ proves~\ref{thrm:GammaLimit3}.

	Finally, if $X^{(n)} \in \mathfrak{X}^{(n)}$ are asymptotically minimizing, then $\mathcal{J}(X^{(n)}) \rightarrow V$. By equi-coercivity, $(X^{(n)})_n$ is bounded in $\Htwo$ and hence weakly precompact. For every weak subsequential limit $X^\star$, the Mosco lower bound applies along the corresponding subsequence, since $X^{(n_k)} \in \mathfrak{X}^{(n_k)} \subseteq \mathfrak{X}$. Thus,
	\begin{equation*}
		V \leq (\mathcal{J}+\iota_{\mathfrak{X}})(X^\star) \leq \liminf_{k \rightarrow \infty}\mathcal{J}(X^{(n_k)}) = V.
	\end{equation*}
	Hence, $X^\star$ minimizes $\mathcal{J}$ on $\mathfrak{X}$, which establishes~\ref{thrm:GammaLimit4}.
\end{proof}

Theorem~\ref{thrm:GammaLimit} shows that the optimal energy levels converge to $V_{\mathfrak X}$ and that asymptotically minimizing sequences have weak cluster points minimizing $\mathcal{J}$ on $\mathfrak{X}$.

\subsection{Proof of Theorem~\ref{thrm:EnergyGap}}
\label{s:Proofs__ss:Structural__sss:thrm:EnergyGap}

\begin{proof}[Proof of Theorem~\ref{thrm:EnergyGap}.]
    Set $\delta:=\|x_0 \!-\! z\|>0$, $K_0:= c_0 \!+\! B_b \!+\! \kappa B_\sigma$ and $C:=\max\lbrace1,\kappa^2 \!+\! 2\ell\rbrace$.
    
    The quadratic costs are nonnegative, convex and satisfy Assumption~\ref{ass:agent_energy_coercivity}. Moreover, by assumption, the constant process $(z)_{t \in [0,T]}$ belongs to $\mathfrak{X}$ and incurs zero cost. Hence, we have
    $0 \leq V_\mathfrak{X} \leq \mathcal{J}\big((z)_{t \in [0,T]}\big) = 0$
    and therefore $V_\mathfrak{X}=0$.
    
    Now fix $(b,\sigma)\in\mathfrak{D}$ and $\alpha\in\Htwo[\mathbb{R}^{d_a}]$, and let $X:=X^{\alpha,b,\sigma}$ be the associated state process. By the linear-growth assumptions and the standard SDE estimates, $X\in\Htwo$, and, writing
    \begin{equation*}
    	u_t:=b(t,\alpha_t,X_t), \qquad v_t:=\sigma(t,\alpha_t,X_t),
    \end{equation*}
    we have $\mathbb{E}\big[ \int_0^T\|u_t\|^2\,\ud t \big]<\infty$ and $\mathbb{E}\big[ \int_0^T\|v_t\|_{\Frob}^2\,\ud t \big]<\infty$. Choose a decomposition supplied by Assumption~\ref{ass:energy_gap_dynamics}. The domination condition~\eqref{eq:energy_gap_domination} and the perturbation bounds imply for every $(t,a,x)$ that
    \begin{equation}
    	\label{eq:energy_gap_total_domination}
    	\begin{aligned}
    		\|b(t,a,x)\|
    		&\leq
    		\|b_\star(t,a,x)\|
    		+
    		\|\widetilde{b}(t,a,x)\| \\
    		&\leq
    		\kappa\|\sigma_\star(t,a,x)\|_{\Frob}
    		+
    		\ell\|x-z\|
    		+
    		c_0+B_b \\
    		&\leq
    		\kappa\|\sigma(t,a,x)\|_{\Frob}
    		+
    		\ell\|x-z\|
    		+
    		K_0.
    	\end{aligned}
    \end{equation}
    Set $\widehat X_t:=X_t-z$, $r_t:=\|\widehat X_t\|$, $q_t:=\|v_t\|_{\Frob}$, $J_{\mathrm{r}}:=\mathbb{E}\big[\int_0^T r_t^2\,\ud t\big]$ and $J_{\mathrm T}:=\mathbb{E}[r_T^2]$. Since $f(x,y)=g(x,y)=\|x-z\|^2$, we have $J:=J_{\mathrm{r}}+J_{\mathrm T}=\mathcal{J}(X)$. Applying It\^{o}'s formula to $t\mapsto\|\widehat X_t\|^2$ and taking expectations gives
    \begin{equation}
    	\label{eq:energy_gap_quadratic_identity}
    	J_{\mathrm T}
    	=
    	\delta^2
    	+
    	\mathbb{E}\left[
    		\int_0^T
    		\left(
    			2\langle\widehat X_t,u_t\rangle
    			+
    			q_t^2
    		\right)
    		\ud t
    	\right].
    \end{equation}
    Indeed, the usual SDE estimates imply $\mathbb{E}\big[ \sup_{0\leq t\leq T}\Vert X_t\Vert^2 \big]<\infty$ and $\mathbb{E}\big[ \int_0^T\Vert v_t\Vert_{\Frob}^2\,\ud t \big]<\infty$. Moreover, by the Cauchy--Schwarz inequality,
    \begin{equation*}
    	\mathbb{E}\left[\left(\int_0^T\Vert v_s^\top\widehat X_s\Vert^2\,\ud s\right)^{1/2}\right]
    	\leq
    	\mathbb{E}\left[\sup_{s\in[0,T]}\Vert\widehat X_s\Vert^2\right]^{1/2}
    	\mathbb{E}\left[\int_0^T\Vert v_s\Vert_{\Frob}^2\,\ud s\right]^{1/2}
    	<
    	\infty.
    \end{equation*}
    Hence, the Burkholder--Davis--Gundy inequality shows that the stochastic integral in It\^{o}'s formula is an integrable martingale with zero expectation.
    
    Now, by \eqref{eq:energy_gap_total_domination} and completing the square we obtain that 
    \begin{equation}
    	\label{eq:energy_gap_square_bound}
    	\begin{aligned}
    		2\langle\widehat X_t,u_t\rangle+q_t^2
    		&\geq
    		q_t^2-2r_t\|u_t\| \\
    		&\geq
    		q_t^2-2r_t(\kappa q_t+\ell r_t+K_0) \\
    		&=
    		(q_t-\kappa r_t)^2
    		-
    		(\kappa^2+2\ell)r_t^2
    		-
    		2K_0r_t \\
    		&\geq
    		-(\kappa^2+2\ell)r_t^2
    		-
    		2K_0r_t.
    	\end{aligned}
    \end{equation}
    Then, substituting~\eqref{eq:energy_gap_square_bound} into~\eqref{eq:energy_gap_quadratic_identity} and applying the Cauchy--Schwarz inequality yields
    \begin{equation}
    	\label{eq:energy_gap_cost_inequality}
    	\begin{aligned}
    		\delta^2
    		&\leq
    		J_{\mathrm T}
    		+
    		(\kappa^2+2\ell)J_{\mathrm{r}}
    		+
    		2K_0\mathbb{E}\int_0^T r_t\,\ud t \\
    		&\leq
    		J_{\mathrm T}
    		+
    		(\kappa^2+2\ell)J_{\mathrm{r}}
    		+
    		2K_0\sqrt{TJ_{\mathrm{r}}} \\
    		&\leq
    		CJ
    		+
    		2K_0\sqrt{TJ}.
    	\end{aligned}
    \end{equation}
    Writing $s:=\sqrt J$, the preceding inequality implies $Cs^2+2K_0\sqrt T\,s-\delta^2\geq0$, and therefore
    \begin{equation*}
    	\sqrt J
    	\geq
    	\frac{\sqrt{K_0^2T+C\delta^2}-K_0\sqrt T}{C}
    	=
    	\frac{\delta^2}{\sqrt{K_0^2T+C\delta^2}+K_0\sqrt T}
    	>
    	0.
    \end{equation*}
    This lower bound is uniform in $(b,\sigma)\in\mathfrak{D}$ and $\alpha\in\Htwo[\mathbb{R}^{d_a}]$. Taking both infima gives
    \begin{equation*}
    	\left( \frac{\sqrt{K_0^2T+C\delta^2}-K_0\sqrt T}{C} \right)^2
    	\leq
    	V_{\operatorname{fam}}(\mathfrak{D};x_0).
    \end{equation*}
    Since $\delta=\|x_0-z\|>0$, the quantitative lower bound is strictly positive. 
    It remains only to verify finiteness. Fix any $(b_0,\sigma_0)\in\mathfrak{D}$ and use the zero control. Standard SDE estimates yield $X^{0,b_0,\sigma_0}\in\Htwo$, and hence
    \begin{equation*}
    	V_{\operatorname{fam}}(\mathfrak{D};x_0)
    	\leq
    	\mathcal{J}(X^{0,b_0,\sigma_0})
    	\leq
    	2\|X^{0,b_0,\sigma_0}\|_{\Htwo}^2
    	+
    	2(T+1)\|z\|^2
    	<
    	\infty.
    \end{equation*}
\end{proof}

\subsection{Proof of Example~\ref{prop:flat_fixed_sde_gap}}
\label{s:Proofs__ss:Structural__sss:prop:flat_fixed_sde_gap}

\begin{proof}[Proof of Example~\ref{prop:flat_fixed_sde_gap}.]
    Since $b_\star(t,a,x)=a_1$ and $\sigma_\star(t,a,x)=|a_1|$, the state equation in~\eqref{eq:flat_sde_comparison_dynamics_example} reads $\ud X_t^\alpha=(\alpha_t)_1\,\ud t+|(\alpha_t)_1|\,\ud W_t$, with $X_0^\alpha=0$. It\^{o}'s formula applied to $(1-X_t^\alpha)^2$, together with $|(\alpha_t)_1|^2=(\alpha_t)_1^2$ and the vanishing expectation of the stochastic integral, gives
    \begin{equation*}
    	\mathcal{J}(X^\alpha)
    	=
    	1+\mathbb{E}\int_0^T\bigl((\alpha_t)_1-(1-X_t^\alpha)\bigr)^2\,\ud t
    	\geq
    	1.
    \end{equation*}
    Equality holds precisely when $(\alpha_t)_1=1-X_t^\alpha$ for $\mathbb P\otimes\lambda$-a.e.\ $(\omega,t)$. The value of $\alpha_T$ is unrestricted. One optimal control is given by
    \begin{equation*}
    	A_t:=\exp(-3t/2-W_t), \qquad \alpha_t^\star:=A_t\mathbf e_1, \qquad X_t^\star:=1-A_t,
    \end{equation*}
    since $\ud A_t=-A_t\,\ud t-A_t\,\ud W_t$ and $A_t>0$, so $X^\star$ solves the state equation. Moreover, $\mathbb{E}[A_t^2]=e^{-t}$, hence $\alpha^\star\in\Htwo[\mathbb{R}^{d_a}]$. Since the constant process $(1)_{t\in[0,T]}$ belongs to $\mathfrak{X}$ by assumption and has zero energy, we have $0=V_{\Htwo}=V_\mathfrak{X}<V_{\operatorname{SDE}}(b_\star,\sigma_\star;0)=1$.
\end{proof}

\section{First-order and algorithmic proofs}
\label{s:Proof_fulldimtheorem}

We use the decomposition $\mathcal{J}_n = F_n + P_n$ from \eqref{eq:def:Jn}.

\subsection{Proximal operator of the non-smooth part}

\begin{lemma}[Pointwise computation of the proximal operator]
	\label{lem:prox}
	Let Assumptions~\ref{ass:contr_proc} and \ref{ass:splitting} hold and suppose that $\dom(P_n) \neq \emptyset$. Then, for every $\gamma > 0$ and every $\alpha \in \mathcal{A}_n$, the proximal map $\prox_{\gamma P_n}(\alpha) \in \mathcal{A}_n$ is well-defined. Moreover, if the process $(\prox_{\gamma c_n}(\alpha_t))_{t \in [0,T]}$ belongs to $\mathcal{A}_n$, then
	\begin{equation}
		\label{eq:prox_simplification}
		\bigl(\prox_{\gamma P_n}(\alpha)\bigr)_t(\omega)
		=
		\prox_{\gamma c_n}\bigl(\alpha_t(\omega)\bigr)
		\qquad \text{for } \mu\text{-a.e. } (\omega,t) \in \Omega \times [0,T].
	\end{equation}
	In particular, \eqref{eq:prox_simplification} holds whenever $\mathcal{A}_n = \mathcal{A}_n^\mathcal{G}$ for a sub-$\sigma$-algebra $\mathcal{G} \subseteq \mathcal{P}$, since $\prox_{\gamma c_n}$ is Borel-measurable and therefore preserves $\mathcal{G}$-measurability.
\end{lemma}
\begin{proof}
	Since $\mathcal{A}_n$ is a closed Hilbert subspace of $\Htwo[H_n]$ and $c_n$ is proper, convex and lower semicontinuous, $P_n$ is convex and lower semicontinuous on $\mathcal{A}_n$. Hence, $\dom(P_n) \neq \emptyset$ implies that $\prox_{\gamma P_n}(\alpha)$ exists uniquely for every $\alpha \in \mathcal{A}_n$.
	
	Now, fix $\alpha \in \mathcal{A}_n$ and define $\beta_t(\omega) := \prox_{\gamma c_n}(\alpha_t(\omega))$. Since $\prox_{\gamma c_n}$ is $1$-Lipschitz (see, e.g., \cite[Proposition~12.28]{BauschkeCombettes2017}), hence Borel measurable, $\beta$ is progressively measurable. Moreover, since $\mu$ is finite and $\Vert \beta_t \Vert_{H_n} \leq \Vert \alpha_t \Vert_{H_n} + \Vert \prox_{\gamma c_n}(0) \Vert_{H_n}$, we have $\beta \in \Htwo[H_n]$.
	
	Suppose additionally that $\beta \in \mathcal{A}_n$. By the definition of the pointwise proximal operator, for every $\eta \in \mathcal{A}_n$, it holds $\mu$-a.e. that
	\[
	\frac{1}{2}\Vert \beta_t-\alpha_t \Vert_{H_n}^2
	+ \gamma c_n(\beta_t)
	\leq
	\frac{1}{2}\Vert \eta_t-\alpha_t \Vert_{H_n}^2
	+ \gamma c_n(\eta_t).
	\]
	Integrating with respect to $\mu$ yields
	\[
	\frac{1}{2}\Vert \beta-\alpha \Vert_{\mathcal{A}_n}^2
	+ \gamma P_n(\beta)
	\leq
	\frac{1}{2}\Vert \eta-\alpha \Vert_{\mathcal{A}_n}^2
	+ \gamma P_n(\eta).
	\]
	Hence, by uniqueness of the minimizer, we have $\beta = \prox_{\gamma P_n}(\alpha)$, which proves \eqref{eq:prox_simplification}. 
	
	Finally, if $\mathcal A_n=\mathcal A_n^\mathcal G$, Borel measurability of $\prox_{\gamma c_n}$ implies $\mathcal G$-measurability of $\beta$, whence $\beta\in\mathcal A_n^\mathcal G$.
\end{proof}

\subsection{Gradient of the smooth part}

\begin{lemma}[Computation of the gradient]
	\label{lem:grad}
	Let Assumptions~\ref{ass:contr_proc}, \ref{ass:agent_energy} and \ref{ass:agent_energy_smooth} hold. Then, $F_n: \mathcal{A}_n \rightarrow \mathbb{R}$ is Fr\'echet differentiable with $D F_n(\alpha)[h] = \langle \nabla F_n(\alpha),h \rangle_{\mathcal{A}_n}$ for all $\alpha,h \in \mathcal{A}_n$, where $\nabla F_n(\alpha) := \Xi_n^* D^\alpha \in \mathcal{A}_n$ and $D^\alpha := (D^\alpha_t)_{t \in [0,T]} \in \Htwo$ is given by
	\begin{equation*}
		D^\alpha_t :=
		\begin{cases}
			\nabla_x f(X^{n,\alpha}_t,Y_t) & \text{if } t < T, \\
			\nabla_x g(X^{n,\alpha}_T,Y_T) & \text{if } t = T.
		\end{cases}
	\end{equation*}
	The same conclusion holds if Assumption~\ref{ass:splitting} holds in place of \ref{ass:agent_energy} and \ref{ass:agent_energy_smooth}. In this case, $\nabla F_n: \mathcal{A}_n \rightarrow \mathcal{A}_n$ is even $L_n$-Lipschitz with $L_n := \Vert \Xi_n \Vert_{\mathrm{op}}^2 \max\lbrace L_f,L_g \rbrace$.
\end{lemma}
\begin{proof}
	First, suppose that Assumptions~\ref{ass:contr_proc}, \ref{ass:agent_energy} and \ref{ass:agent_energy_smooth} hold, and fix $\alpha \in \mathcal{A}_n$. Then, the linear growth of $\nabla_x f$ and $\nabla_x g$ together with $X^{n,\alpha}\in\Htwo[\mathbb R^d]$ and $Y\in\Htwo[\mathbb R^e]$ implies that $D^\alpha \in \Htwo$.
	
	Moreover, the map $\mathcal{A}_n \ni \alpha \mapsto D^\alpha \in \Htwo$ is continuous. Indeed, let $\alpha^k \rightarrow \alpha$ in $\mathcal{A}_n$. By boundedness of $\Xi_n$, we have $X^{n,\alpha^k} \rightarrow X^{n,\alpha}$ in $\Htwo$ and hence in $\mu$-measure. Since $x \mapsto \nabla_x f(x,y)$ and $x \mapsto \nabla_x g(x,y)$ are continuous, it follows that $D^{\alpha^k} \rightarrow D^\alpha$ in $\mu$-measure. Moreover, the linear growth assumption gives a constant $C \geq 0$ such that
	\begin{equation*}
		\Vert D^{\alpha^k} \Vert^2 \leq C \left( 1+\Vert X^{n,\alpha^k} \Vert^2+\Vert Y \Vert^2 \right), \qquad \mu\text{-a.e.}
	\end{equation*}
	Since $X^{n,\alpha^k}\to X^{n,\alpha}$ in $\Htwo$, the Cauchy--Schwarz inequality yields $\|X^{n,\alpha^k}\|^2\to\|X^{n,\alpha}\|^2$ in $L^1(\mu)$. Thus $(\|X^{n,\alpha^k}\|^2)_k$ is uniformly integrable. The growth estimate and $\|Y\|^2\in L^1(\mu)$ now imply that $(\|D^{\alpha^k}-D^\alpha\|^2)_k$ is uniformly integrable. Vitali's theorem therefore gives $\|D^{\alpha^k}-D^\alpha\|_{\Htwo}\to0$.
	
	Now, fix $h \in \mathcal{A}_n$. By linearity of $\Xi_n$, we have $X^{n,\alpha+\theta h}=X^{n,\alpha}+\theta \Xi_n h$ for every $\theta \in [0,1]$. Applying the fundamental theorem of calculus pointwise and then Fubini's theorem yields
	\begin{equation*}
		F_n(\alpha+h)-F_n(\alpha)-\langle D^\alpha,\Xi_n h\rangle_{\Htwo} = \int_0^1 \langle D^{\alpha+\theta h}-D^\alpha,\Xi_n h \rangle_{\Htwo} \,\ud\theta.
	\end{equation*}
	Consequently, it follows that
	\begin{equation*}
		\left\vert F_n(\alpha+h) - F_n(\alpha) - \langle D^\alpha,\Xi_n h \rangle_{\Htwo} \right\vert \leq \Vert \Xi_n h\Vert_{\Htwo} \sup_{\theta\in[0,1]} \Vert D^{\alpha+\theta h}-D^\alpha \Vert_{\Htwo}.
	\end{equation*}
	By continuity of $\alpha \mapsto D^\alpha$, the supremum on the right-hand side converges to zero as $\Vert h \Vert_{\mathcal{A}_n} \rightarrow 0$. Indeed, otherwise there would exist $h_k\rightarrow 0$ and $\theta_k \in [0,1]$ such that $\Vert D^{\alpha+\theta_kh_k}-D^\alpha\Vert_{\Htwo}$ stays bounded away from zero, contradicting $\theta_kh_k\rightarrow0$. Since $\Xi_n$ is bounded, we obtain
	\begin{equation*}
		F_n(\alpha+h)-F_n(\alpha)-\langle D^\alpha,\Xi_n h\rangle_{\Htwo} = o(\Vert h\Vert_{\mathcal{A}_n}).
	\end{equation*}
	Thus, $F_n$ is Fr\'echet differentiable and, by the definition of the adjoint, it follows that
	\begin{equation*}
		D F_n(\alpha)[h] = \langle D^\alpha,\Xi_n h\rangle_{\Htwo} = \langle \Xi_n^*D^\alpha,h\rangle_{\mathcal{A}_n},
	\end{equation*}
	which proves $\nabla F_n(\alpha) = \Xi_n^*D^\alpha$.
	
	In addition, if Assumptions~\ref{ass:contr_proc} and \ref{ass:splitting} hold, the Lipschitz continuity of the gradients gives
	\begin{equation*}
		\Vert \nabla_x f(x,y) \Vert \leq \Vert \nabla_x f(0,y) \Vert + L_f \Vert x \Vert \quad \text{and} \quad \Vert \nabla_x g(x,y) \Vert \leq \Vert \nabla_x g(0,y) \Vert + L_g \Vert x \Vert.
	\end{equation*}
	Hence, the integrability assumption in Assumption~\ref{ass:splitting} together with $X^{n,\alpha} \in \Htwo$ implies $D^\alpha\in\Htwo$. Moreover, the fundamental theorem of calculus and the Lipschitz continuity of the gradients imply
	\begin{equation*}
		\vert f(x,y)\vert \leq \vert f(0,y)\vert + \Vert \nabla_x f(0,y) \Vert \Vert x \Vert + \frac{L_f}{2}\Vert x\Vert^2,
	\end{equation*}
	and analogously for $g$. Thus, $F_n(\alpha)\in\mathbb{R}$ for every $\alpha\in\mathcal{A}_n$. Hence, the standard quadratic remainder estimate for functions with Lipschitz gradient yields for every $\alpha,h \in \mathcal{A}_n$ that
	\begin{equation*}
		\left\vert F_n(\alpha+h)-F_n(\alpha)-\langle D^\alpha,\Xi_n h\rangle_{\Htwo} \right\vert \leq \frac{\max\lbrace L_f,L_g\rbrace}{2} \Vert \Xi_n h \Vert_{\Htwo}^2 \leq \frac{L_n}{2}\Vert h \Vert_{\mathcal{A}_n}^2.
	\end{equation*}
	Thus, $F_n$ is again Fr\'echet differentiable with $\nabla F_n(\alpha) = \Xi_n^*D^\alpha$. Finally, for every $\alpha,\beta\in\mathcal{A}_n$, Assumption~\ref{ass:splitting} gives
	\begin{equation*}
		\begin{aligned}
			\Vert \nabla F_n(\alpha)-\nabla F_n(\beta) \Vert_{\mathcal{A}_n}
			&\leq \Vert \Xi_n^* \Vert_{\mathrm{op}} \Vert D^\alpha-D^\beta \Vert_{\Htwo} \\
			&\leq \Vert \Xi_n \Vert_{\mathrm{op}} \max\lbrace L_f,L_g \rbrace \Vert \Xi_n(\alpha-\beta) \Vert_{\Htwo} \\
			&\leq L_n \Vert \alpha-\beta \Vert_{\mathcal{A}_n},
		\end{aligned}
	\end{equation*}
	where we have used $\Vert \Xi_n^* \Vert_{\mathrm{op}} = \Vert \Xi_n \Vert_{\mathrm{op}}$.
\end{proof}

\subsection{Proof of Theorem~\ref{thm:relaxed-forward-backward}}
\label{app:relaxed-proof}

\begin{proof}[Proof of Theorem~\ref{thm:relaxed-forward-backward}.]
    Write $x_i := \alpha^{(i)}$ and $y_i := \widetilde{\alpha}^{(i+1)} = \prox_{\gamma^{(i)}P_n}\bigl(x_i-\gamma^{(i)}\nabla F_n(x_i)\bigr)$, so that $x_{i+1}=(1-\lambda^{(i)})x_i+\lambda^{(i)}y_i$. Recall that $F_n$ is convex with $L_n$-Lipschitz gradient on $\mathcal{A}_n$ (with $L_n := \Vert \Xi_n \Vert_{\mathrm{op}}^2\max\lbrace L_f,L_g\rbrace$) and that $P_n$ is proper, convex and lower semicontinuous.

    \medskip
    \noindent
    \textbf{Step 1: A one-step inequality.}
    Fix $i\geq0$ and abbreviate $x:= x_i$, $y:= y_i$, and $\gamma:=\gamma^{(i)}$. The proximal optimality condition gives $\gamma^{-1}(x-y)-\nabla F_n(x)\in\partial P_n(y)$. Hence, for any $u\in\dom(P_n)$, we have
    \begin{equation}
        \label{eq:relaxed-proof-P}
        P_n(u)\geq P_n(y)+\ip{\frac{1}{\gamma}(x-y)-\nabla F_n(x)}{u-y}_{\mathcal{A}_n}.
    \end{equation}
    Moreover, convexity and the $L_n$-Lipschitz continuity of $\nabla F_n$ yield
    \begin{equation}
        \label{eq:relaxed-proof-F}
        \begin{aligned}
            F_n(u)&\geq F_n(x)+\ip{\nabla F_n(x)}{u-x}_{\mathcal{A}_n},\\
            F_n(y)&\leq F_n(x)+\ip{\nabla F_n(x)}{y-x}_{\mathcal{A}_n}+\frac{L_n}{2}\norm{x-y}_{\mathcal{A}_n}^2.
        \end{aligned}
    \end{equation}
    Combining \eqref{eq:relaxed-proof-P}--\eqref{eq:relaxed-proof-F} and using $2\ip{x-y}{y-u}=\norm{x-u}^2-\norm{y-u}^2-\norm{x-y}^2$, we obtain
    \begin{equation}
        \label{eq:relaxed-fundamental-ineq}
        \mathcal{J}_n(y)-\mathcal{J}_n(u)
        \leq \frac{1}{2\gamma}\left(
        \norm{x-u}_{\mathcal{A}_n}^2
        -\norm{y-u}_{\mathcal{A}_n}^2
        -(1-\gamma L_n)\norm{x-y}_{\mathcal{A}_n}^2
        \right).
    \end{equation}
    
    \medskip
    \noindent
    \textbf{Step 2: Descent and Fej\'er monotonicity of the unrelaxed step.} Setting $u=x$ in \eqref{eq:relaxed-fundamental-ineq} gives
    \begin{equation}
        \label{eq:relaxed-pure-descent}
        \mathcal{J}_n(y)-\mathcal{J}_n(x)
        \leq -\frac{2-\gamma L_n}{2\gamma}\norm{x-y}_{\mathcal{A}_n}^2
        \leq0,
    \end{equation}
    since $\gamma\leq1/L_n$. Next, let $\alpha^\star$ be any minimizer of $\mathcal{J}_n$. Since $\mathcal{J}_n(y)\geq\mathcal{J}_n(\alpha^\star)$ and $1-\gamma L_n\geq0$, choosing $u=\alpha^\star$ in \eqref{eq:relaxed-fundamental-ineq} yields
    \begin{equation}
        \label{eq:relaxed-pure-fejer}
        \norm{y-\alpha^\star}_{\mathcal{A}_n}
        \leq\norm{x-\alpha^\star}_{\mathcal{A}_n}.
    \end{equation}
    
    \medskip
    \noindent
    \textbf{Step 3: Descent and Fej\'er monotonicity of the relaxed iterates.}
    The convex-combination identity gives
    \begin{equation}
        \label{eq:relaxed-convex-combination}
        \norm{x_{i+1}-\alpha^\star}_{\mathcal{A}_n}^2 = (1-\lambda^{(i)})\norm{x_i-\alpha^\star}_{\mathcal{A}_n}^2 +\lambda^{(i)}\norm{y_i-\alpha^\star}_{\mathcal{A}_n}^2-\lambda^{(i)}(1-\lambda^{(i)})\norm{x_i-y_i}_{\mathcal{A}_n}^2.
    \end{equation}
    Together with \eqref{eq:relaxed-pure-fejer}, this proves \eqref{eq:relaxed-fejer}. Moreover, convexity of $\mathcal{J}_n$ and \eqref{eq:relaxed-pure-descent} imply
    \begin{equation}
        \label{eq:relaxed-descent}
        \mathcal{J}_n(x_{i+1})
        \leq(1-\lambda^{(i)})\mathcal{J}_n(x_i)
        +\lambda^{(i)}\mathcal{J}_n(y_i)
        \leq\mathcal{J}_n(x_i).
    \end{equation}
    
    \medskip
    \noindent
    \textbf{Step 4: A weighted error estimate.}
    Define $a_i:=\mathcal{J}_n(x_i)-\mathcal{J}_n(\alpha^\star)$ and $D_i:=\norm{x_i-\alpha^\star}_{\mathcal{A}_n}^2$. By convexity of $\mathcal{J}_n$, we have
    \begin{equation}
        \label{eq:relaxed-a-recursion-start}
        a_{i+1}\leq(1-\lambda^{(i)})a_i
        +\lambda^{(i)}\bigl(\mathcal{J}_n(y_i)-\mathcal{J}_n(\alpha^\star)\bigr).
    \end{equation}
    Applying \eqref{eq:relaxed-fundamental-ineq} with $u=\alpha^\star$ and discarding the nonpositive last term yields
    \begin{equation}
        \label{eq:relaxed_objective1}
        \mathcal{J}_n(y_i)-\mathcal{J}_n(\alpha^\star) \leq \frac{D_i-\norm{y_i-\alpha^\star}_{\mathcal{A}_n}^2}{2\gamma^{(i)}}.
    \end{equation}
    Moreover, \eqref{eq:relaxed-convex-combination} implies
    \begin{equation}
        \label{eq:relaxed_objective2}
        D_i-D_{i+1}\geq\lambda^{(i)}
    \left(D_i-\norm{y_i-\alpha^\star}_{\mathcal{A}_n}^2\right).
    \end{equation}
    Combining \eqref{eq:relaxed_objective1}--\eqref{eq:relaxed_objective2} gives
    \begin{equation*}
        a_{i+1}\leq(1-\lambda^{(i)})a_i
        +\frac{D_i-D_{i+1}}{2\gamma^{(i)}}.
    \end{equation*}
    Rearranging yields
    \begin{equation*}
        \lambda^{(i)}a_i
        \leq a_i-a_{i+1}
        +\frac{D_i-D_{i+1}}{2\gamma^{(i)}}.
    \end{equation*}
    Summing from $i=0$ to $I-1$ proves that
    \begin{equation}
        \label{eq:relaxed-weighted-estimate2}
        \sum_{i=0}^{I-1}\lambda^{(i)}a_i
        \leq a_0-a_I
        +\sum_{i=0}^{I-1}\frac{D_i-D_{i+1}}{2\gamma^{(i)}}.
    \end{equation}
    
    \medskip
    \noindent
    \textbf{Step 5: The $\mathcal{O}(I^{-1})$ rate.}
    Suppose that $\underline{\gamma}:=\inf_{i\geq0}\gamma^{(i)}>0$ and $\underline{\lambda}:=\inf_{i\geq0}\lambda^{(i)}>0$. By \eqref{eq:relaxed-fejer}, $(D_i)_{i\geq0}$ is nonincreasing, whence
    \[
        \sum_{i=0}^{I-1}\frac{D_i-D_{i+1}}{2\gamma^{(i)}}
        \leq\frac{D_0-D_I}{2\underline{\gamma}}
        \leq\frac{D_0}{2\underline{\gamma}}.
    \]
    Thus, \eqref{eq:relaxed-weighted-estimate2} gives $\sum_{i=0}^{I-1}\lambda^{(i)}a_i\leq a_0+D_0/(2\underline{\gamma})$. Since $(a_i)_{i\geq0}$ is nonincreasing by \eqref{eq:relaxed-descent}, we have $a_i\geq a_I$ for $i<I$. Using $\sum_{i=0}^{I-1}\lambda^{(i)}\geq\underline{\lambda}I$, we conclude that
    \[
        \mathcal{J}_n(\alpha^{(I)})-\mathcal{J}_n(\alpha^\star)
        \leq\frac{1}{\underline{\lambda}I}
        \left(
        \mathcal{J}_n(\alpha^{(0)})-\mathcal{J}_n(\alpha^\star)
        +\frac{1}{2\underline{\gamma}}
        \norm{\alpha^{(0)}-\alpha^\star}_{\mathcal{A}_n}^2
        \right).
    \]
    This proves \eqref{eq:relaxed-rate} and completes the proof.
\end{proof}

\subsection{Proof of Theorem~\ref{thm:geometric-convergence}}
\label{app:geometric-proof}

\begin{proof}[Proof of Theorem~\ref{thm:geometric-convergence}.]
    Write $x_i := \alpha^{(i)}$, $y_i := \widetilde{\alpha}^{(i+1)}$, and let $\alpha^\star$ denote the unique minimizer of $\mathcal{J}_n$. Since $c_n$ is $p_n$-strongly convex, so is $P_n$ on $\mathcal{A}_n$, and hence $\mathcal{J}_n$ is $p_n$-strongly convex.

    \medskip
    \noindent
    \textbf{Step 1: Geometric convergence of the iterates.}
    By strong convexity of $P_n$, its proximal operator $\prox_{\gamma P_n}$ is $(1+\gamma p_n)^{-1}$-Lipschitz for any $\gamma>0$. Moreover, convexity and $L_n$-smoothness of $F_n$ imply that $\operatorname{id}-\gamma\nabla F_n$ is nonexpansive for $\gamma\in(0,1/L_n]$. Since $\alpha^\star = \prox_{\gamma P_n}(\alpha^\star-\gamma\nabla F_n(\alpha^\star))$, we obtain
    \begin{equation*}
    	\norm{y_i-\alpha^\star}_{\mathcal{A}_n}
    	\leq \frac{1}{1+\gamma^{(i)}p_n}\norm{x_i-\alpha^\star}_{\mathcal{A}_n}.
    \end{equation*}
    Consequently, the relaxed iteration satisfies
    \begin{equation*}
    	\norm{x_{i+1}-\alpha^\star}_{\mathcal{A}_n} \leq (1-\lambda^{(i)})\norm{x_i-\alpha^\star}_{\mathcal{A}_n} +\lambda^{(i)}\norm{y_i-\alpha^\star}_{\mathcal{A}_n} \leq \left(1-\frac{\lambda^{(i)}\gamma^{(i)}p_n}{1+\gamma^{(i)}p_n}\right)\norm{x_i-\alpha^\star}_{\mathcal{A}_n}.
    \end{equation*}
    Writing $\rho^{(i)}_n := 1-\lambda^{(i)}\gamma^{(i)}p_n/(1+\gamma^{(i)}p_n)$ and iterating yields
    \[
    	\norm{\alpha^{(I)}-\alpha^\star}_{\mathcal{A}_n}
    	\leq \prod_{i=0}^{I-1}\rho^{(i)}_n\norm{\alpha^{(0)}-\alpha^\star}_{\mathcal{A}_n}.
    \]
    
    \medskip
    \noindent
    \textbf{Step 2: Geometric convergence of the objective values.}
    Fix $i\geq0$ and abbreviate $x:= x_i$, $y:= y_i$, $\gamma:=\gamma^{(i)}$, and $\lambda:=\lambda^{(i)}$. By $L_n$-smoothness of $F_n$, the defining property of the proximal operator, and $\gamma\leq1/L_n$, we have, for every $u\in\dom(P_n)$,
    \begin{equation*}
    	\mathcal{J}_n(y)
    	\leq F_n(x)+\ip{\nabla F_n(x)}{u-x}_{\mathcal{A}_n}
    	+\frac{1}{2\gamma}\norm{u-x}_{\mathcal{A}_n}^2+P_n(u).
    \end{equation*}
    Set $\theta:=\gamma p_n/(1+\gamma p_n)\in(0,1)$ and choose $u:=(1-\theta)x+\theta\alpha^\star$. By convexity of $F_n$ and $p_n$-strong convexity of $P_n$, we obtain
    \begin{equation*}
    	\begin{aligned}
    		\mathcal{J}_n(y)
    		&\leq (1-\theta)\mathcal{J}_n(x)+\theta\mathcal{J}_n(\alpha^\star)+\frac{\theta^2-\gamma p_n\theta(1-\theta)}{2\gamma}
    		\norm{x-\alpha^\star}_{\mathcal{A}_n}^2\\
    		&=(1-\theta)\mathcal{J}_n(x)+\theta\mathcal{J}_n(\alpha^\star),
    	\end{aligned}
    \end{equation*}
    where the last equality follows from the choice of $\theta$. Hence, convexity of $\mathcal{J}_n$ and $x_{i+1}=(1-\lambda)x+\lambda y$ imply
    \begin{equation*}
    	\begin{aligned}
    		\mathcal{J}_n(x_{i+1})-\mathcal{J}_n(\alpha^\star)
    		&\leq (1-\lambda)\bigl(\mathcal{J}_n(x)-\mathcal{J}_n(\alpha^\star)\bigr)
    		+\lambda\bigl(\mathcal{J}_n(y)-\mathcal{J}_n(\alpha^\star)\bigr)\\
    		&\leq \left(1-\frac{\lambda\gamma p_n}{1+\gamma p_n}\right)
    		\bigl(\mathcal{J}_n(x)-\mathcal{J}_n(\alpha^\star)\bigr).
    	\end{aligned}
    \end{equation*}
    Iterating yields
    \[
    	\mathcal{J}_n(\alpha^{(I)})-\mathcal{J}_n(\alpha^\star)
    	\leq \prod_{i=0}^{I-1}\rho^{(i)}_n
    	\bigl(\mathcal{J}_n(\alpha^{(0)})-\mathcal{J}_n(\alpha^\star)\bigr).
    \]
    
    \medskip
    \noindent
    \textbf{Step 3: Uniform geometric rate.}
    If $\underline{\gamma}:=\inf_{i\geq0}\gamma^{(i)}>0$ and $\underline{\lambda}:=\inf_{i\geq0}\lambda^{(i)}>0$, then
    \[
    	\rho^{(i)}_n
    	\leq 1-\frac{\underline{\lambda}\,\underline{\gamma}\,p_n}{1+\underline{\gamma}\,p_n}
    	:= \rho_n<1.
    \]
    Thus, both the iterates and the objective values converge geometrically with rate $\rho_n^I$.
\end{proof}

\subsection{Proof of Theorem~\ref{thm:fb-comparison}}
\label{app:fb-comparison}

\begin{proof}[Proof of Theorem~\ref{thm:fb-comparison}.]
    Fix $n\in\mathbb{N}$ and write $x_i:=\alpha^{(i)}$ and $y_i:=\widetilde{\alpha}^{(i+1)}$, as in Appendix~\ref{app:relaxed-proof}.

    \medskip
    \noindent
    \textbf{Step 1: Comparison with an arbitrary representable policy.}
    Fix $\beta\in\dom(P_n)$ and define $b_i:=\mathcal{J}_n(x_i)-\mathcal{J}_n(\beta)$ and $d_i:=\norm{x_i-\beta}_{\mathcal{A}_n}^2$. By convexity of $\mathcal{J}_n$ and \eqref{eq:relaxed-fundamental-ineq} with $u=\beta$, we obtain
    \begin{align*}
        b_{i+1}
        &\leq (1-\lambda_n^{(i)})b_i+\lambda_n^{(i)}\bigl(\mathcal{J}_n(y_i)-\mathcal{J}_n(\beta)\bigr)\\
        &\leq (1-\lambda_n^{(i)})b_i+\frac{\lambda_n^{(i)}}{2\gamma_n}\left(d_i-\norm{y_i-\beta}_{\mathcal{A}_n}^2\right)\\
        &\leq (1-\lambda_n^{(i)})b_i+\frac{d_i-d_{i+1}}{2\gamma_n},
    \end{align*}
    where the last inequality follows from the convex-combination identity, as in \eqref{eq:relaxed-convex-combination}. Summing over $i=0,\ldots,I-1$ yields
    \[
        b_I+\sum_{i=1}^{I-1}\lambda_n^{(i)}b_i
        \leq (1-\lambda_n^{(0)})b_0+\frac{d_0-d_I}{2\gamma_n}.
    \]
    Since $(b_i)_{i\geq0}$ is nonincreasing by \eqref{eq:relaxed-descent}, and since $x_0=0$, we conclude that
    \begin{equation}
        \label{eq:fb-comparison-intermediate}
        W_{n,I}b_I
        \leq (1-\lambda_n^{(0)})B+\frac{\norm{\beta}_{\mathcal{A}_n}^2}{2\gamma_n},
    \end{equation}
    where we used $b_0=\mathcal{J}(0)-\mathcal{J}_n(\beta)\leq \mathcal{J}(0)-V_{\mathfrak{X}}=B$.
    
    \medskip
    \noindent
    \textbf{Step 2: Comparison with the structural minimum.}
    Since $X^\star$ minimizes $\mathcal{J}$ over the closed linear space $\mathfrak{X}$, we have $\nabla\mathcal{J}(X^\star)\perp\mathfrak{X}$. Moreover, $\mathcal{J}$ has $L$-Lipschitz gradient on $\Htwo$. Hence, using $\Xi_n\beta-X^\star\in\mathfrak{X}$, we have
    \[
        \mathcal{J}(\Xi_n\beta)-V_{\mathfrak{X}}
        \leq \ip{\nabla\mathcal{J}(X^\star)}{\Xi_n\beta-X^\star}_{\Htwo}+\frac{L}{2}\norm{\Xi_n\beta-X^\star}_{\Htwo}^2
        =\frac{L}{2}\norm{\Xi_n\beta-X^\star}_{\Htwo}^2.
    \]
    Combining this estimate with \eqref{eq:fb-comparison-intermediate} yields
    \[
        0\leq \mathcal{J}_n(\alpha^{(I)})-V_{\mathfrak{X}}
        \leq \frac{(1-\lambda_n^{(0)})B}{W_{n,I}}+\frac{L}{2}\norm{\Xi_n\beta-X^\star}_{\Htwo}^2+P_n(\beta)+\frac{\norm{\beta}_{\mathcal{A}_n}^2}{2\gamma_n W_{n,I}}.
    \]
    Taking the infimum over $\beta\in\dom(P_n)$ proves \eqref{eq:fb-comparison}.
\end{proof}

\end{appendices}

\bibliography{Bookeaping/References.bib}

\end{document}